\documentclass[11pt,a4paper]{article}
\usepackage[margin=25mm]{geometry}
\usepackage{amsmath,amssymb,amsthm,mathtools,xcolor}
\usepackage[colorlinks=true,linkcolor=teal,citecolor=teal,urlcolor=teal]{hyperref}
\definecolor{sea}{HTML}{096963}

\newcommand{\flow}{\Phi_t^\xi}
\newcommand{\R}{\mathbb R}
\newtheorem{thm}{Theorem}[section]\newtheorem{lem}[thm]{Lemma}\newtheorem{cor}[thm]{Corollary}
\theoremstyle{remark}\newtheorem{remark}[thm]{Remark}\theoremstyle{plain}
\newcommand{\B}{\mathbb B}\newcommand{\C}{\mathbb C}\newcommand{\T}{\mathbb T}\newcommand{\D}{\mathbb D}\newcommand{\LB}{\overline L}\newcommand{\HH}{H_d^2}
\newtheorem*{problem}{Problem}
\DeclareMathOperator{\Div}{div}
\numberwithin{equation}{section}\allowdisplaybreaks\emergencystretch=2em

\title{The Critical Dimension for the Reciprocal Problem in the Drury--Arveson Space}
\author{Cao Guangfu \qquad He Li$^1$\qquad Zhang Shuqing$^1$\\
School of Mathematics and Information Science,\\
Guangzhou University,\\
Guangzhou 510006, China\\
\\[1ex]
}
\date{}
\begin{document}
\maketitle
\footnotetext[1]{Corresponding authors.}

\begin{abstract}
We prove that the Drury--Arveson space $H_d^2$ is closed under taking reciprocals of functions bounded away from zero if and only if $d\le6$. In this range, $|f|\ge c>0$ implies $\|1/f\|_{H_d^2}\le Cc^{-2}\|f\|_{H_d^2}$, where $C$ is an absolute constant independent of $d$. The natural isometric embeddings reduce the proof of the threshold to a positive result in dimension six and a counterexample in dimension seven. In dimension six, we use fifth-order horizontal derivatives on the Heisenberg group to control products of lower-order derivatives that arise when differentiating the reciprocal. At points of energy concentration, rescaling yields zero-free limit polynomials of weighted degree two or four. In each case, a volume estimate bounds the energy near these points by the energy on neighboring sets. In dimension seven, a quadratic form in the transverse variables and a logarithmically corrected power series give a counterexample. Appendices A and B give direct proofs in dimensions four and five. The dimension-five proof yields a nonlinear derivative estimate for zero-free functions without a uniform lower bound on their modulus.
\end{abstract}

\tableofcontents
\section{Introduction}

Let $\mathbb B_d$ denote the open unit ball in $\mathbb C^d$ and $d\sigma_d$ the rotation-invariant probability measure on $\partial\mathbb B_d$. The Drury--Arveson space $\HH$ is the reproducing kernel Hilbert space with kernel $K(z,w)=(1-\langle z,w\rangle)^{-1}$. Its role in the multivariable von Neumann inequality and in the model theory of commuting tuples goes back to Drury \cite{Drury} and Arveson \cite{Arveson}. For background on symmetric Fock space, multipliers, and quotient spaces, see Hartz and Shalit \cite{Shalit} and Hartz \cite{Hartz}. Expanding the kernel in monomials and grouping terms by degree gives
\begin{equation}\label{norm}
 \|h\|_{\HH}^2=\sum_\alpha |h_\alpha|^2\frac{\alpha!}{|\alpha|!}
 =\sum_{m\ge0}\binom{m+d-1}{d-1}\|h^{[m]}\|_{L^2(\sigma_d)}^2,
\end{equation}
where $h_\alpha$ are the Taylor coefficients of $h$ at the origin and $h^{[m]}$ is its homogeneous component of degree $m$. We allow both sides to take the value $+\infty$.

In a June 2017 lecture at the Multivariable Operator Theory Workshop at the Technion, Fang posed the following problem after discussing the corona theorem for the multiplier algebra \cite{Fang}.
\begin{problem}
\smallskip\noindent Let $d\ge1$ and $f\in\HH$. Suppose that for some $c>0$,
\[
 |f(z)|\ge c\qquad(z\in\B_d).
\]
Must $1/f\in\HH$? For which dimensions is the answer affirmative?
\end{problem}

On the unit disc, $H_1^2=H^2(\mathbb D)$ and $1/f\in H^\infty(\mathbb D)$. For $d=2,3$, Richter reported an affirmative answer in a lecture on joint work with Sundberg \cite{Richter2012}. Richter and Sunkes gave a proof in \cite{RichterSunkes}. Our main result settles the question in all remaining dimensions.

\begin{thm}\label{thm:critical}
\textup{(i)} There is an absolute constant $C>0$ such that for every $1\le d\le6$ and every $f\in H_d^2$ satisfying $|f|\ge c>0$ for some $c>0$ on $\mathbb B_d$, we have $1/f\in H_d^2$ and
\[
 \|1/f\|_{H_d^2}\le Cc^{-2}\|f\|_{H_d^2}.
\]
\noindent\textup{(ii)} For every $d\ge7$, there exists $f\in H_d^2$ such that $|f|\ge1/\sqrt2$ on $\mathbb B_d$ but $1/f\notin H_d^2$.
\end{thm}

The proof of Theorem~\ref{thm:critical} reduces to two consecutive dimensions, six and seven. Indeed, for $d\le D$, define $(\iota_d^D h)(z)=h(z_1,\ldots,z_d)$ for $z\in\mathbb B_D$. By \eqref{norm},
\begin{equation}\label{eq:embedding}
 \|\iota_d^D h\|_{H_D^2}^2
 =\sum_\alpha |h_\alpha|^2\frac{(\alpha,0,\ldots,0)!}{|\alpha|!}
 =\|h\|_{H_d^2}^2.
\end{equation}
This identity holds for every holomorphic function $h$ on $\mathbb B_d$, even when both sides are infinite. Since the projection onto the first $d$ coordinates maps $\mathbb B_D$ onto $\mathbb B_d$, the embedding preserves the infimum of the modulus. It also commutes with taking reciprocals.

For $1\le d\le6$, let $f$ satisfy the hypotheses of part~\textup{(i)} and set $F=\iota_d^6 f$. Theorem~\ref{positive-six} and \eqref{eq:embedding} give
\[
 \|1/f\|_{H_d^2}=\|1/F\|_{H_6^2}
 \le Cc^{-2}\|F\|_{H_6^2}=Cc^{-2}\|f\|_{H_d^2}.
\]
This proves part~\textup{(i)} with the same constant in all six dimensions. For $d\ge7$, take $f$ from Theorem~\ref{thm:seven} and set $F_d=\iota_7^d f$. Then $|F_d|\ge1/\sqrt2$, and applying \eqref{eq:embedding} to $f$ and $1/f$ gives $F_d\in H_d^2$ but $1/F_d\notin H_d^2$, proving part~\textup{(ii)}.

It remains to establish the reciprocal estimate in dimension six and to construct a counterexample in dimension seven. We briefly describe the main ideas behind these two arguments.

The weight of the homogeneous component of degree $m$ in \eqref{norm} grows like $m^{d-1}$. In dimension six, two radial derivatives in the boundary Hardy norm account for only $m^4$ of the required $m^5$. In Section~\ref{sec:six} we recover the full weight using fifth-order horizontal derivatives on the Heisenberg group. The difficulty is to control products of lower-order derivatives without an upper bound on $|f|$.

We argue by contradiction and rescale near points where the energy concentrates. The resulting zero-free polynomials have weighted degree two or four. For a dilation factor $\kappa$, the estimates in Lemma~\ref{six:energy} give the following gains in the two cases,
\[
 \kappa^{-7}\cdot\kappa^6=\kappa^{-1},\qquad
 \kappa^{-5}\cdot\kappa^2=\kappa^{-3}.
\]
In each product the first factor bounds the relative volume up to a constant, and the second accounts for the cost of comparing energy densities. In dimension seven the corresponding quadratic scaling gives $\kappa^{-8}\cdot\kappa^8=1$. This calculation explains why the comparison ceases to give decay. To prove failure of the reciprocal property, we construct an explicit example in Section~\ref{sec:seven}. A logarithmic correction to a power series in a transverse quadratic form makes the series defining the squared norm converge for $f$ and diverge for $1/f$.

The threshold also clarifies the distinction between taking reciprocals and cyclicity. For multipliers, the reciprocal problem is the one-generator case of the corona theorem. If $f$ is a multiplier of $\HH$, then $M_f^*K_w=\overline{f(w)}K_w$, so $f$ is bounded. If also $|f|\ge c>0$, the corona theorem of Costea, Sawyer, and Wick \cite{CSW} implies that $1/f$ is a multiplier. The spectral characterization of multiplication operators on Hardy--Sobolev spaces due to Cao, He, and Zhu \cite[Theorem~8]{CaoHeZhu} gives another proof. The spectrum of the multiplication operator is the closure of the range of its symbol and hence excludes zero.

A general $f\in\HH$, however, need not be bounded. For example, the $m$-th Taylor coefficient of $(1-z_1)^{-a}$ is $\Gamma(m+a)/(\Gamma(a)\Gamma(m+1))\asymp(m+1)^{a-1}$. By \eqref{norm}, this function belongs to $\HH$ in every dimension whenever $0<a<1/2$. Although its modulus has a positive lower bound, the function is unbounded and hence cannot be a multiplier.

The reciprocal problem is also related to cyclicity for the tuple $M_z=(M_{z_1},\ldots,M_{z_d})$ of coordinate multipliers. Let $\mathcal P=\mathbb C[z_1,\ldots,z_d]$ and write
\[
 [f]=\overline{\{pf:p\in\mathcal P\}}^{\,\HH}.
\]
Thus $[f]$ is the smallest closed subspace containing $f$ and invariant under all coordinate multipliers. If $[f]=\HH$, we call $f$ cyclic for $M_z$. Since the polynomials are dense and each coordinate multiplier is bounded, $f$ is cyclic precisely when $1\in[f]$, or equivalently, when there are polynomials $p_n$ such that $\|p_nf-1\|_{\HH}\to0$.

In a March 2012 lecture on joint work with Sundberg, Richter asked whether every $f\in\HH$ whose modulus has a positive lower bound on the ball is cyclic. He also reported an affirmative answer for $d\le3$ \cite{Richter2012}. In their study of Hankel operators and invariant subspaces of $M_z$, Richter and Sunkes showed that if $f,1/f\in\HH$, then $f$ is cyclic \cite{RichterSunkes}. For $d\le3$, they deduced the reciprocal property from an estimate for the first radial derivative. Under an additional Bloch space hypothesis, they established both the reciprocal property and cyclicity in arbitrary dimension \cite{RichterSunkes}.

To distinguish the two questions, fix $f\in\HH$ and consider multiplication by $f$ on its natural domain
\[
 \mathcal D(M_f)=\{g\in\HH:fg\in\HH\},\qquad M_fg=fg.
\]
All polynomials are multipliers, so $\mathcal P\subseteq\mathcal D(M_f)$ and $M_f$ is densely defined. By continuity of point evaluations, $M_f$ is closed. For the domains of densely defined multiplication operators and their adjoints on complete Pick spaces, see Jury and Martin \cite{JM}. By the product theorem of Richter and Sunkes \cite{RichterSunkes}, if $f,g,fg\in\HH$, then $fg\in[f]\cap[g]$. Hence
\[
 \{pf:p\in\mathcal P\}\subseteq\operatorname{Ran}M_f\subseteq[f],
 \qquad \overline{\operatorname{Ran}M_f}=[f].
\]
When $f$ is zero-free in the ball, the unique holomorphic solution of $fg=1$ is $g=1/f$. Thus
\[
 \begin{aligned}
  1/f\in\HH &\quad\Longleftrightarrow\quad 1\in\operatorname{Ran}M_f,\\
  f\text{ is cyclic} &\quad\Longleftrightarrow\quad 1\in\overline{\operatorname{Ran}M_f}.
 \end{aligned}
\]

Aleman, Perfekt, Richter, Sundberg, and Sunkes \cite{APRSS} proved that in every dimension $d$, if $f\in\HH$ and $\inf_{\mathbb B_d}|f|>0$, then $f$ is cyclic. Thus the range of $M_f$ is dense under our hypotheses. The reciprocal problem asks whether this range contains $1$ itself.

The distinction also has a formulation in terms of quotients of multipliers. The Pick--Smirnov class $N^+(\HH)$ consists of quotients $\varphi/\psi$ of multipliers $\varphi,\psi$ of $\HH$ with cyclic denominator $\psi$. The factorization theorem of Aleman, Hartz, McCarthy, and Richter \cite{AHMR} gives $\HH\subseteq N^+(\HH)$. For zero-free $f\in\HH$, Aleman et al.\ \cite{Logs} proved that
\[
 [f]=\HH\quad\Longleftrightarrow\quad 1/f\in N^+(\HH).
\]
Thus, under our lower bound on the modulus, cyclicity gives $1/f\in N^+(\HH)$. The question is whether $1/f$ belongs to the smaller space $\HH$.

Theorem~\ref{thm:critical}\textup{(ii)} exhibits the gap between the two conditions. For each $d\ge7$ there exists a cyclic vector $f\in\HH$ bounded away from zero such that $\operatorname{Ran}M_f$ is dense but not closed, and $1\notin\operatorname{Ran}M_f$. For this $f$, every sequence of polynomials $p_n$ satisfying $p_nf\to1$ in $\HH$ satisfies $\|p_n\|_{\HH}\to\infty$. Indeed, a bounded subsequence would have a further subsequence converging weakly to some $g\in\HH$. By continuity of point evaluations, along this subsequence $p_n(z)\to g(z)$ and $p_n(z)f(z)\to1$ for every $z\in\mathbb B_d$, hence $g=1/f$, a contradiction.

In the setting of weighted Bergman spaces, Cao, He, and Zhang \cite{CHZ} obtained a quantitative estimate in $H_3^2$.

Let $R=\sum_{j=1}^d z_j\partial_{z_j}$ denote the radial derivative and let $dV_d$ denote normalized volume measure on $\mathbb B_d$. Following Zhao and Zhu \cite{ZZ}, fix an integer $k\ge1$ with $2k+\alpha>-1$. The generalized weighted Bergman space $A_\alpha^2$ consists of the holomorphic functions $h$ such that $R^kh\in L^2((1-|z|^2)^{2k+\alpha}dV_d)$. For the homogeneous component of degree $m\ge1$, radial integration gives the weight
\[
 d m^{2k}\int_0^1 t^{m+d-1}(1-t)^{2k+\alpha}dt\asymp m^{-1-\alpha}.
\]
Thus $\HH=A_{-d}^2(\mathbb B_d)$ with equivalent norms. In dimension two, the relevant quantity is $\int_{\mathbb B_2}|Rh|^2\,dV_2$, and in dimension three it is $\sup_{0<r<1}\|Rh(r\cdot)\|_{L^2(\sigma_3)}^2$. In both cases the result follows from $R(1/f)=-Rf/f^2$.

The direct proofs in dimensions four and five in the appendices start from a common identity. The formula
\begin{equation}\label{radial}
R^2\left(\frac1f\right)
=2\frac{(Rf)^2}{f^3}-\frac{R^2f}{f^2}.
\end{equation}
holds for every zero-free holomorphic $f$ (see \cite{CHZ} for higher derivatives). In Appendix~\ref{sec:four}, the four-dimensional criterion of \cite{CHZ} reduces the problem to estimating $J_R(f)=\int_{\mathbb B_4}|Rf|^4|f|^{-6}\,dV_4$. On two-dimensional complex slices we combine a radial derivative with a complex tangential derivative to recover the weight $m^3$.

In Appendix~\ref{sec:five}, we use the absence of zeros to constrain local Taylor coefficients. For every zero-free $f\in H_5^2$, Theorem~\ref{positive-five} gives
\[
 \left\|\frac{(Rf)^2}{f}\right\|_{H^2(\B_5)}\le C\|f\|_{H_5^2}.
\]
This estimate requires no positive lower bound on $|f|$. It yields the five-dimensional reciprocal estimate in Corollary~\ref{cor:five} and extends to second-order Hardy--Sobolev spaces in dimensions $d\ge5$ (Remark~\ref{rem:five-general}).

Throughout the paper, $A\lesssim B$ means that $A\le CB$ for some constant $C>0$ independent of the function under consideration and the radial dilation parameter. We write $A\gtrsim B$ if $B\lesssim A$, and $A\asymp B$ if both inequalities hold.

\section{The reciprocal problem in dimension six}\label{sec:six}

The main difficulty in dimension six is to control the lower-order derivatives of a zero-free function on the sphere. We first derive estimates uniform over functions $F$ that are holomorphic and zero-free in a neighborhood of the closed ball. We then pass to the limit along radial dilations.
Lemmas~\ref{six:jetslem}--\ref{six:tay} relate the norm to local Taylor coefficients and bound the Taylor remainder. In Lemmas~\ref{six:good}--\ref{six:energy}, we establish the energy estimate for the lower-order derivatives. We argue by contradiction, comparing the energy near points of concentration with that on neighboring sets. Lemma~\ref{six:inverse} then converts this estimate into bounds for the weighted Taylor coefficients of the reciprocal.

\noindent\textit{Notation.} In Siegel coordinates, $u\in\mathbb C^5$ and $w\in\mathbb C$ have weights one and two, respectively, and $t=\operatorname{Im}w$ is the central coordinate on the boundary. We write $J_jF$ for the Taylor part of weighted degree $j$ after translation to the origin. In the energy argument, $s=|F|$, $\lambda$ is the reciprocal local scale determined by $J_1F,\ldots,J_4F$ and $s$, and $E=s^2\lambda^{10}$ is the energy density. The dyadic parameters $L$ and $S_0$ record the sizes of $\lambda$ and $s$, respectively. We use $\kappa$ for the dilation factor and $k\in\{2,4\}$ for the weighted degree of the limiting polynomial.

For background on the Heisenberg group as the boundary of the Siegel upper half-space and on holomorphic function spaces in this setting, see \cite{AMPS}. Arcozzi et al.\ \cite{ACMPS} obtained a Paley--Wiener characterization of the Drury--Arveson space on this domain. Here we work in local coordinates and compare weighted Taylor coefficients directly with horizontal derivatives.

We pass from the ball to the Siegel upper half-space so that we can use the same coordinates at each boundary point of a chart. We translate the point to the origin and then dilate the horizontal and central variables according to their respective weights.
Let $\rho(u,w)=2\operatorname{Re}w-|u|^2$ and take
\[
 \mathcal D=\{(u,w)\in\C^5\times\C:\rho(u,w)>0\},\qquad
 \Phi(u,w)=\left(\frac{1-w}{1+w},\frac{\sqrt2 u}{1+w}\right).
\]
On $\overline{\mathcal D}$ we have $\operatorname{Re}w\ge0$, so the denominator is nonzero. From
\[
\begin{aligned}
 1-|\Phi(u,w)|^2
 &=\frac{|1+w|^2-|1-w|^2-2|u|^2}{|1+w|^2}\\
 &=\frac{2\rho(u,w)}{|1+w|^2}
\end{aligned}
\]
it follows that $\Phi(\mathcal D)\subseteq\mathbb B_6$. Conversely, for $z=(z_1,z')\in\mathbb B_6$, solving $\Phi(u,w)=z$ gives
\[
 \Phi^{-1}(z_1,z')=\left(\frac{\sqrt2 z'}{1+z_1},\frac{1-z_1}{1+z_1}\right).
\]
By the formula above and $1-|z|^2>0$, this inverse image belongs to $\mathcal D$. Hence $\Phi$ maps $\mathcal D$ biholomorphically onto $\mathbb B_6$. Let $e_1=(1,0,\ldots,0)$; then $\Phi(0,0)=e_1$, and the inverse formulas above give a smooth diffeomorphism on the boundary
\[
 \Phi:\partial\mathcal D\longrightarrow\partial\B_6\setminus\{-e_1\}.
\]

Choose compact neighborhoods of the origin in $\partial\mathcal D$ satisfying $K\Subset K'\Subset K''$, where $\Subset$ denotes inclusion in the relative interior. By transitivity of the unitary group, the unitary images of $\Phi(\operatorname{int}K)$ cover the sphere. Compactness gives finitely many unitary maps $U_j$ such that
\[
 \Phi_j=U_j\circ\Phi,\qquad
 \partial\B_6=\bigcup_{j=1}^N\Phi_j(\operatorname{int}K).
\]
In the $j$-th chart we continue to write $F$ for the pullback $F\circ\Phi_j$. Since there are only finitely many charts, all estimates below hold with uniform constants.

Since $\rho=0$, every boundary point can be written uniquely as
\[
 p=\left(v,\frac{|v|^2}{2}+it\right),\qquad v\in\C^5,\quad t\in\R.
\]
We abbreviate this as $p=(v,t)$, thereby identifying $\partial\mathcal D$ with $\mathbb C^5\times\mathbb R$. For fixed $p$, define
\[
 T_p(u,w)=\left(v+u,\frac{|v|^2}{2}+it+w+\bar v\cdot u\right),
 \qquad \bar v\cdot u=\sum_{j=1}^5\bar v_j u_j.
\]
The role of the cross term $\bar v\cdot u$ is visible from the formula
\[
\begin{aligned}
 \rho(T_p(u,w))
 &=|v|^2+2\operatorname{Re}w+2\operatorname{Re}(\bar v\cdot u)-|v+u|^2\\
 &=2\operatorname{Re}w-|u|^2=\rho(u,w).
\end{aligned}
\]
Thus $T_p$ preserves the domain and its boundary. Also $T_p(0,0)=p$ and $T_p^{-1}=T_{(-v,-t)}$, so $T_p$ is a biholomorphic automorphism of $\mathcal D$. In this way, studying $F$ near $p$ is equivalent to studying $F\circ T_p$ near the origin.

For $q=(u,s)\in\partial\mathcal D$, let $pq=T_p(q)$. Since
\[
 \frac{|v|^2+|u|^2}{2}+\bar v\cdot u
 =\frac{|v+u|^2}{2}+i\operatorname{Im}(\bar v\cdot u),
\]
in boundary parameters we have
\[
 (v,t)(u,s)=\bigl(v+u,t+s+\operatorname{Im}(\bar v\cdot u)\bigr).
\]
Direct substitution gives $T_p\circ T_q=T_{pq}$, so the multiplication is associative. The identity is $(0,0)$ and the inverse is $p^{-1}=(-v,-t)$. This gives the boundary the structure of the Heisenberg group, and the restriction of $T_p$ to the boundary is left translation by the group.

For $r>0$, define $\delta_r(u,w)=(ru,r^2w)$. Since
\[
 \rho(\delta_r(u,w))=2r^2\operatorname{Re}w-r^2|u|^2=r^2\rho(u,w),
\]
and $\delta_r^{-1}=\delta_{1/r}$, this map preserves the domain and its boundary. On the boundary,
\[
 \delta_r(v,t)=(rv,r^2t),\qquad \delta_r(pq)=\delta_r(p)\delta_r(q).
\]
Thus $\delta_r$ is a group automorphism. The identity $(ru)^\alpha(r^2w)^k=r^{|\alpha|+2k}u^\alpha w^k$ leads us to group the Taylor monomials by their weighted degree $|\alpha|+2k$.

Take $dp=dv\,dt$, where $dv$ is Lebesgue measure on $\mathbb C^5\cong\mathbb R^{10}$. For fixed $p=(v,t)$, the real Jacobian matrix of the left translation $q\mapsto pq$ in the coordinates $(u,s)$ is
\[
 \begin{pmatrix}I_{10}&0\\ \ell_v&1\end{pmatrix},\qquad
 \ell_v(u)=\operatorname{Im}(\bar v\cdot u).
\]
Its determinant is $1$, so $dp$ is left-translation invariant; that is, for every integrable function $h$,
\[
 \int_{\partial\mathcal D}h(pq)\,dq=\int_{\partial\mathcal D}h(q)\,dq.
\]
Let
\[
 B_r=\{(v,t):|v|<r,\ |t|<r^2\},\qquad pB_r=\{pq:q\in B_r\}.
\]
The dilation $\delta_r$ magnifies each of the ten real horizontal coordinates by $r$ and the central coordinate by $r^2$, so its Jacobian is $r^{10}r^2=r^{12}$. Combining $B_r=\delta_r(B_1)$ with translation invariance gives
\[
 |pB_r|=|B_r|=r^{12}|B_1|,\qquad |B_{4r}|=4^{12}|B_r|.
\]
The boundary has real dimension $11$ and homogeneous dimension $12$ under these dilations. By compactness and continuity of the group law, there is a uniform $r_0>0$ such that for $0<r<r_0$,
\[
 p\in K\ \Longrightarrow\ pB_r\subset K',\qquad
 p\in K'\ \Longrightarrow\ pB_r\subset K''.
\]
These inclusions explain our choice of three nested compact sets.

Since $\Phi_j$ is a smooth diffeomorphism on the boundary, the pullback of spherical measure can be written as $\Phi_j^*(d\sigma_6)=a_j(p)\,dp$, where $a_j$ is smooth and strictly positive. By compactness of $K''$ and finiteness of the charts, there exist uniform constants $0<c<C$ such that for every chart and every measurable set $E\subset K''$,
\[
 c|E|\le \sigma_6(\Phi_j(E))=\int_E a_j(p)\,dp\le C|E|.
\]
Hence on the compact sets used above, integrals with respect to spherical measure and integrals of the corresponding pullback functions with respect to $dp$ are comparable for nonnegative functions.

Fix a boundary point $p$, let $H_p=F\circ T_p$, and expand it at
the origin in a Taylor series:
\[
H_p(u,w)=\sum_{\alpha\in\mathbb N^5}
\sum_{k\geq0}c_{\alpha,k}(p)u^\alpha w^k.
\]
Since under the dilation $\delta_r(u,w)=(ru,r^2w)$ we have
\[
(ru)^\alpha(r^2w)^k
=r^{|\alpha|+2k}u^\alpha w^k,
\]
we assign weight one to each component of $u$ and weight two to $w$;
that is, the monomial $u^\alpha w^k$ is assigned weighted degree
$|\alpha|+2k$. Define the weighted homogeneous Taylor part of $F\circ T_p$ at the origin of
weighted degree $j$ by
\[
J_jF(p)(u,w)
=\sum_{|\alpha|+2k=j}
c_{\alpha,k}(p)u^\alpha w^k.
\]
Clearly,
\[
J_jF(p)(ru,r^2w)=r^jJ_jF(p)(u,w).
\]
Below we take the maximum modulus of its coefficients as the norm, namely
\[
\|J_jF(p)\|
=\max_{|\alpha|+2k=j}|c_{\alpha,k}(p)|.
\]
Take ten real orthonormal coordinate directions in $\mathbb C^5$:
\[
\mathcal E=\{e_1,\ldots,e_5,ie_1,\ldots,ie_5\}.
\]
For any $a\in\mathcal E$, define the horizontal real vector field
\[
X_a h(p)=\left.\frac{d}{dr}h\bigl(p(ra,0)\bigr)
\right|_{r=0}.
\]
For any ordered index tuple
$I=(a_1,\ldots,a_j)\in\mathcal E^j$, write
\[
X_I=X_{a_1}\cdots X_{a_j},\qquad |I|=j,
\]
where the product denotes composition of differential operators, namely
\[
X_Ih=X_{a_1}\bigl(X_{a_2}(\cdots(X_{a_j}h)\cdots)\bigr).
\]
For $j=0$, we agree that $X_I$ is the identity operator.
Since these horizontal vector fields do not commute in general, all sums below run over
all ordered index tuples of the given length, allowing repetitions.

\begin{lem}\label{six:jetslem}
For $F$ holomorphic in a neighborhood of the closed ball,
\begin{equation}\label{six:jets}
 \|J_jF(p)\|\asymp\sum_{|I|=j}|X_IF(p)|\quad(0\le j\le5).
\end{equation}
On the overlap of two compact coordinate patches, the norm of the coefficient of order $j$ in either chart is bounded by a uniform constant times the sum of the coefficient norms through order $j$ in the other chart.
\end{lem}
\begin{proof}
Write $p=(v,t)$ and $q=(u,s)$. By the definition of $T_p$,
\[
 pq=(v+u,t+s+\operatorname{Im}(\bar v\cdot u)),\quad
 1-|\Phi(u,w)|^2=\frac{2(2\operatorname{Re}w-|u|^2)}{|1+w|^2}.
\]
Hence the boundary volume is multiplied by $r^{10+2}$ under $\delta_r$. Writing $v_j=x_j+iy_j$ gives
\[
 X_{e_j}=\partial_{x_j}-y_j\partial_t,\quad X_{ie_j}=\partial_{y_j}+x_j\partial_t,\quad [X_{e_j},X_{ie_j}]=2\partial_t.
\]
For holomorphic functions, $\partial_t=i\partial_w$. In general, however, $X_aF$ need no longer be holomorphic. We therefore cannot simply iterate the first-order formula for holomorphic functions. Throughout the proof we treat horizontal vector fields as
real differential operators on the boundary and interpret ordered products as compositions.
First note that these vector fields are left-translation invariant.
Indeed, for any smooth function $H$ and boundary points $p,q$,
associativity of the group law gives
\[
\begin{aligned}
 X_a(H\circ T_p)(q)
 &=\left.\frac{d}{dr}
 H\bigl(p(q(ra,0))\bigr)\right|_{r=0}\\
 &=\left.\frac{d}{dr}
 H\bigl((pq)(ra,0)\bigr)\right|_{r=0}\\
 &=(X_aH)(pq)\\
 &=((X_aH)\circ T_p)(q).
\end{aligned}
\]
Applying the identity above repeatedly, for every ordered index tuple $I$ we have
\[
 X_I(H\circ T_p)=(X_IH)\circ T_p.
\]
In particular, since $T_p(0)=p$, we obtain
\[
 X_IF(p)=X_I(F\circ T_p)(0).
\]
On the other hand, $J_jF(p)$ is precisely the weighted homogeneous Taylor part of $F\circ T_p$ at the origin of
weighted degree $j$. Hence it suffices to prove the mutual control of the two sides
at the origin. Below we continue to denote the translated function by $F$.

In boundary coordinates, let $u_k=x_k+iy_k$; then
\[
 w=\frac{|u|^2}{2}+it.
\]
Give $x_k,y_k$ weight one and $t$ weight two.
Since
\[
 w=\frac12\sum_{k=1}^5(x_k^2+y_k^2)+it
\]
is a weighted homogeneous polynomial of degree two, the holomorphic monomial
$u^\alpha w^\ell$, when restricted to the boundary, is still homogeneous of weighted degree
$|\alpha|+2\ell$. Indeed,
\[
\begin{aligned}
 &(ru)^\alpha\left(\frac{|ru|^2}{2}+ir^2t\right)^\ell\\
 &\quad=r^{|\alpha|+2\ell}u^\alpha
 \left(\frac{|u|^2}{2}+it\right)^\ell.
\end{aligned}
\]

Now consider the boundary monomial $x^\alpha y^\beta t^\ell$,
whose weighted degree is $|\alpha|+|\beta|+2\ell$.
Clearly $\partial_{x_k}$ and $\partial_{y_k}$
both lower the weighted degree by one, $\partial_t$ lowers it
by two, and multiplication by $x_k$ or $y_k$ raises it
by one. From
\[
 X_{e_k}=\partial_{x_k}-y_k\partial_t,
 \qquad
 X_{ie_k}=\partial_{y_k}+x_k\partial_t,
\]
we see that each horizontal vector field lowers the weighted degree by one.
Hence, if $P_m$ is a weighted homogeneous polynomial of degree $m$,
then for every $|I|=j$, $X_IP_m$ is either zero
or a weighted homogeneous polynomial of degree $m-j$.

Expand $F$ at the origin in a Taylor series by weighted degree, writing
\[
 F(u,w)=\sum_{m\geq0}P_m(u,w),
 \qquad P_m=J_mF(0).
\]
Below we denote $P_m$ and its restriction to the boundary by the same symbol.
When $m<j$, we have $X_IP_m\equiv0$;
when $m>j$, $X_IP_m$, if not identically zero,
is a homogeneous polynomial of positive weighted degree and hence vanishes at the origin.
Thus only the term $m=j$ can contribute a nonzero value, namely
\[
 X_IF(0)=\sum_{m\geq0}(X_IP_m)(0)
 =(X_IP_j)(0).
\]
Write
\[
 P_j(u,w)=\sum_{|\alpha|+2\ell=j}
 c_{\alpha,\ell}u^\alpha w^\ell.
\]
By linearity of differential operators,
\[
 X_IF(0)=\sum_{|\alpha|+2\ell=j}
 c_{\alpha,\ell}C_{I,\alpha,\ell},
\]
where
\[
 C_{I,\alpha,\ell}
 =\left.X_I\left[u^\alpha
 \left(\frac{|u|^2}{2}+it\right)^\ell\right]
 \right|_{(u,t)=0}.
\]
The constants above are independent of $F$ and of the original base point $p$.
Since there are only finitely many monomials of a given weighted degree and only finitely many ordered index tuples of a given length,
we have
\[
\begin{aligned}
 \sum_{|I|=j}|X_IF(0)|
 &\leq C_j\max_{|\alpha|+2\ell=j}
 |c_{\alpha,\ell}|\\
 &=C_j\|J_jF(0)\|.
\end{aligned}
\]
Using left-translation invariance again, we obtain
\[
 \sum_{|I|=j}|X_IF(p)|
 \lesssim\|J_jF(p)\|.
\]

Conversely, we work at the origin and write
\[
 N_j(F)=\sum_{|I|=j}|X_IF(0)|.
\]
For any $a=(a_1,\ldots,a_5)\in\mathbb C^5$, define
\[
 \partial_a=\sum_{k=1}^5a_k\partial_{u_k}.
\]
For nonnegative integers $m,\ell$ with $m+2\ell=j$, we first show that
\begin{equation}\label{six:directional-jet}
 \sup_{|a|=1}
 |\partial_a^m\partial_w^\ell F(0)|
 \lesssim N_j(F).
\end{equation}

Indeed, let $H=\partial_w^\ell F$.
Note that the integral curve starting at the origin along the horizontal vector field $X_a$ is
in boundary coordinates $(ta,0)$, and in the complex coordinates of the Siegel domain
\[
 \gamma_a(t)=\left(ta,\frac{t^2|a|^2}{2}\right).
\]
Therefore
\[
 X_a^mH(0)=
 \left.\frac{d^m}{dt^m}
 H\left(ta,\frac{t^2|a|^2}{2}\right)
 \right|_{t=0}.
\]
Expanding $H(za,w)$ in a Taylor series in $(z,w)$ at the origin gives
\[
 H(za,w)=\sum_{k,h\geq0}
 \frac{z^kw^h}{k!h!}
 \partial_a^k\partial_w^hH(0).
\]
Setting $z=t$ and $w=t^2|a|^2/2$ gives
\[
\begin{aligned}
 &H\left(ta,\frac{t^2|a|^2}{2}\right)\\
 &\quad=\sum_{k,h\geq0}
 \frac{(|a|^2/2)^h}{k!h!}
 t^{k+2h}\partial_a^k\partial_w^hH(0).
\end{aligned}
\]
Comparing the coefficients of $t^m$ in the two expansions and noting
$k+2h=m$, we obtain
\begin{equation}\label{six:jet-coefficient}
\begin{aligned}
 &\frac1{m!}X_a^m\partial_w^\ell F(0)\\
 &\quad=\sum_{h=0}^{\lfloor m/2\rfloor}
 \frac{(|a|^2/2)^h}{h!(m-2h)!}
 \partial_a^{m-2h}\partial_w^{\ell+h}F(0).
\end{aligned}
\end{equation}

We first estimate the left-hand side of the equation. Let $s$ denote the central boundary variable;
then $w=|u|^2/2+is$. By holomorphicity of $F$ and the chain rule,
on the boundary we have
\[
 \partial_s^\ell F=i^\ell\partial_w^\ell F.
\]
Using the commutator identity
\[
 [X_{e_1},X_{ie_1}]=2\partial_s,
\]
gives
\[
\begin{aligned}
 X_a^m\partial_w^\ell F(0)
 &=i^{-\ell}X_a^m\partial_s^\ell F(0)\\
 &=\frac1{(2i)^\ell}X_a^m
 [X_{e_1},X_{ie_1}]^\ell F(0).
\end{aligned}
\]
Each commutator is the difference of two horizontal differential operators of length two,
so after expanding the right-hand side above, every term is an ordered product of horizontal differential operators of length exactly
$m+2\ell=j$.
Also, if $a_k=\alpha_k+i\beta_k$, then
\[
 X_a=\sum_{k=1}^5
 (\alpha_kX_{e_k}+\beta_kX_{ie_k}).
\]
When $|a|=1$, the absolute values of all real coefficients are at most one.
Hence there is a constant $C_j$ depending only on $j$ such that
\begin{equation}\label{six:horizontal-control}
 |X_a^m\partial_w^\ell F(0)|
 \leq C_jN_j(F),\qquad |a|=1.
\end{equation}

Fix the weighted degree $j$ and argue by induction on the order $m$ of horizontal differentiation. Isolating the term with $h=0$ in \eqref{six:jet-coefficient}, we obtain
\[
\begin{aligned}
 &\partial_a^m\partial_w^\ell F(0)\\
 &=X_a^m\partial_w^\ell F(0)\\
 &\quad-\sum_{h=1}^{\lfloor m/2\rfloor}
 \frac{m!(|a|^2/2)^h}{h!(m-2h)!}
 \partial_a^{m-2h}\partial_w^{\ell+h}F(0).
\end{aligned}
\]
When $j$ is even, start the induction at $m=0$;
when $j$ is odd, start at $m=1$.
In both initial cases the sum in the formula above is empty,
so \eqref{six:horizontal-control} gives the desired estimate.

For $h\ge1$, note that
\[
 (m-2h)+2(\ell+h)=j,\qquad m-2h<m.
\]
Hence every term in the sum still has weighted degree $j$,
while its horizontal differentiation order is strictly less than $m$.
By the induction hypothesis and \eqref{six:horizontal-control} we have
\[
\begin{aligned}
 &|\partial_a^m\partial_w^\ell F(0)|\\
 &\leq |X_a^m\partial_w^\ell F(0)|\\
 &\quad+C_j\sum_{h=1}^{\lfloor m/2\rfloor}
 |\partial_a^{m-2h}\partial_w^{\ell+h}F(0)|\\
 &\lesssim N_j(F).
\end{aligned}
\]
The estimate above is uniform in the unit vector $a$,
and thus proves \eqref{six:directional-jet}.

Finally, by the polynomial expansion formula,
\[
 \partial_a^m\partial_w^\ell F(0)
 =\sum_{|\alpha|=m}
 \frac{m!}{\alpha!}a^\alpha
 \partial_u^\alpha\partial_w^\ell F(0).
\]
On the finite-dimensional space of homogeneous polynomials of a fixed degree, the largest absolute value of the coefficients defines a norm equivalent to the supremum norm on the unit sphere. Thus
\[
\begin{aligned}
 &\max_{|\alpha|=m}
 |\partial_u^\alpha\partial_w^\ell F(0)|\\
 &\qquad\lesssim\sup_{|a|=1}
 |\partial_a^m\partial_w^\ell F(0)|
 \lesssim N_j(F).
\end{aligned}
\]
Therefore
\[
\begin{aligned}
 \|J_jF(0)\|
 &=\max_{|\alpha|+2\ell=j}
 \frac{|\partial_u^\alpha\partial_w^\ell F(0)|}
 {\alpha!\ell!}\\
 &\lesssim\sum_{|I|=j}|X_IF(0)|.
\end{aligned}
\]
Using left-translation invariance of the horizontal vector fields again,
we obtain the corresponding estimate at any boundary point $p$.
\end{proof}
Let $S^{11}=\partial\mathbb B_6$, and let $d\sigma_6$ be the spherical probability measure.

\begin{lem}\label{six:normlem}
For $F$ holomorphic in a neighborhood of the closed ball,
\begin{equation}\label{six:norm}
 \|F\|_{H_6^2}^2\asymp\sum_{\rm charts}\int_K\sum_{j=0}^5\|J_jF\|^2dp.
\end{equation}
The statement remains valid after replacing $K$ by $K''$ in each chart on the right.
\end{lem}
\begin{proof}
\textit{Step 1. Comparison of weighted Taylor coefficients.}
Fix a chart $\Phi_i$, a point $q\in K''$, and a unitary frame $(p,V)$ with $p=\Phi_i(q)$. Let $\widetilde J_jF(p,V)$ be the part of weighted degree $j$ in the Taylor expansion of $F((1+\tau)p+Vu)$ at the origin, with weights one for $u$ and two for $\tau$. Use the same coefficient norm as for $J_jF(q)$. Define $(u,\tau)=\Psi(\zeta,w)$ by
\[
 (1+\tau)p+Vu=\Phi_i\circ T_q(\zeta,w).
\]
The map $\Psi$ fixes the origin and is locally biholomorphic. Its differential maps the complex tangent space of one boundary onto that of the other. In these coordinates this gives
\[
 d\Psi(0)(\mathbb C^5\times\{0\})=\mathbb C^5\times\{0\},
 \qquad \partial_{\zeta_a}\tau(0)=0\quad(1\le a\le5).
\]
Thus every term in each $u_a$ has weight at least one, and every term in $\tau$ has weight at least two. Substituting $\Psi$ into $u^\alpha\tau^\ell$ produces only terms of weight at least $|\alpha|+2\ell$. The same argument applies to $\Psi^{-1}$. Comparing coefficients in both directions, we obtain, for $0\le j\le5$,
\[
\begin{aligned}
 \|J_jF(q)\|&\lesssim\sum_{\ell=0}^j\|\widetilde J_\ell F(p,V)\|,\\
 \|\widetilde J_jF(p,V)\|&\lesssim\sum_{\ell=0}^j\|J_\ell F(q)\|.
\end{aligned}
\]
The constants depend only on bounds for the derivatives of $\Psi$ and $\Psi^{-1}$ at the origin through order five. These derivatives depend continuously on $q$ and the frame. Compactness of the sets $K''$ and of $\mathcal U(6)$, together with the finiteness of the atlas, gives uniform bounds. Squaring and summing yields
\[
 \sum_{j=0}^5\|J_jF(q)\|^2\asymp
 \sum_{j=0}^5\|\widetilde J_jF(p,V)\|^2.
\]

\noindent\textit{Step 2. Upper bound for the local integrals.}
At each $p$, we may therefore average the right-hand side over all unitary completions $V$ of $p$ before integrating over the sphere.

Let $d\mu(U)$ be normalized
Haar measure on the unitary group $\mathcal U(6)$. Partition an arbitrary unitary matrix $U$ into columns and write
\[
 U=(p,V),
\]
where $p\in S^{11}=\partial\mathbb B_6$ is the first column
and $V:\mathbb C^5\to p^\perp$ is the unitary isomorphism determined by the remaining five columns.
Below, $\mathbb E$ denotes the average with respect to the unitary-invariant probability measure above;
that is, for any integrable function $H$, define
\[
 \mathbb E[H(p,V)]
 =\int_{\mathcal U(6)}H(p,V)\,d\mu(U).
\]
Equivalently, if $d\nu_p(V)$ denotes, for fixed $p$, the
natural invariant probability measure on the space of all unitary isomorphisms
from $\mathbb C^5$ to $p^\perp$, then
\[
 \mathbb E[H(p,V)]
 =\int_{S^{11}}\int H(p,V)\,d\nu_p(V)\,d\sigma_6(p).
\]
We now compute the mean square of the coefficients of each order. For a homogeneous polynomial $P$ of degree $m$, the coefficient of $\tau^k u^\alpha$ is the coefficient of $u^\alpha$ multiplied by $\binom{m-|\alpha|}{k}$. Averaging over the frame with respect to Haar measure and using unitary invariance gives
\[
 \mathbb E[P(p+Vu)\overline{P(p+Vv)}]=(1+u\cdot\bar v)^m\|P\|_{L^2(S^{11})}^2.
\]
To see this, let $x=(1,u)$, $y=(1,v)$, and decompose $y$ orthogonally with respect to $x$, namely
\[
 y=\gamma x+y_\perp,\qquad
 \langle y_\perp,x\rangle=0,
\]
where $\gamma x$ is the orthogonal projection of $y$ onto the subspace spanned by $x$
and $y_\perp$ is its orthogonal component.
Here $\gamma=\langle y,x\rangle/|x|^2$. Fix $x$ and average over the unitary transformations that multiply $y_\perp$ by a unimodular scalar. By right invariance of Haar measure, all terms of positive degree in $y_\perp$ integrate to zero. The remaining average is
\[
 \bar\gamma^m\mathbb E|P(Ux)|^2=\bar\gamma^m|x|^{2m}\|P\|_2^2
 =\langle x,y\rangle^m\|P\|_2^2,\qquad U=(p,V).
\]
Comparing coefficients, the mean square of the coefficient of $u^\alpha$ is $m!\|P\|_2^2/((m-|\alpha|)!\alpha!)$, taken as zero when the exponent is exceeded. Thus, when $m\ge|\alpha|+k$,
\[
 \mathbb E\left|[\tau^k u^\alpha]P((1+\tau)p+Vu)\right|^2
 =\binom{m-|\alpha|}{k}^{\!2}\frac{m!}{(m-|\alpha|)!\alpha!}\|P\|_2^2.
\]
The coefficient on the right is bounded by $C(1+m)^{2k+|\alpha|}$. Multiplying the entire frame by $e^{i\theta}$ multiplies each coefficient of the homogeneous component of degree $m$ by $e^{im\theta}$. Distinct degrees are thus orthogonal, and the mean square at weight $j$ is bounded by $C\sum_m(1+m)^j\|F^{[m]}\|_2^2$.
For $0\le j\le5$, we have
\[
 (1+m)^j\leq(1+m)^5\asymp\binom{m+5}{5}.
\]
Combining this bound with the comparison of coefficients in local coordinates and in a unitary frame on the sphere, and using the Drury--Arveson norm formula, we obtain
\[
\begin{aligned}
 &\sum_{\rm charts}\int_K
 \sum_{j=0}^5\|J_jF(p)\|^2\,dp\\
 &\quad\lesssim\sum_{j=0}^5\sum_{m\geq0}
 (1+m)^j\|F^{[m]}\|_{L^2(S^{11})}^2\\
 &\quad\lesssim\sum_{m\geq0}
 \binom{m+5}{5}\|F^{[m]}\|_{L^2(S^{11})}^2\\
 &\quad=\|F\|_{H_6^2}^2.
\end{aligned}
\]

\noindent\textit{Step 3. Lower bound for the local integrals.} At a point $p$ of the sphere, take a unitary frame
$(p,V)$ and write
\[
 C_F(p,V)=[\tau^2u_1]F((1+\tau)p+Vu).
\]
If $p=\Phi_i(q)$, then $C_F(p,V)$ is a coefficient of $\widetilde J_5F(p,V)$ since $\tau^2u_1$ has weight five. Step 1 therefore gives
\[
 |C_F(p,V)|^2
 \lesssim\sum_{j=0}^5\|J_jF(q)\|^2.
\]
The estimate above is uniform in the unitary frame $V$. Hence, averaging first over $V$,
then integrating over the sphere, and using the finite cover and
comparability of the local coordinate measure with spherical measure, we obtain
\[
\begin{aligned}
 \mathbb E|C_F|^2
 &=\int_{S^{11}}\int |C_F(p,V)|^2
 \,d\nu_p(V)\,d\sigma_6(p)\\
 &\lesssim\sum_{\rm charts}\int_K
 \sum_{j=0}^5\|J_jF(q)\|^2\,dq.
\end{aligned}
\]

On the other hand, in the mean-square formula for the coefficients above, take
$k=2$ and $\alpha=e_1=(1,0,0,0,0)$.
For any homogeneous holomorphic polynomial $P$ of degree $m$, when $m\ge3$
we have
\[
\begin{aligned}
 \mathbb E|C_P|^2
 &=\binom{m-1}{2}^{\!2}
 \frac{m!}{(m-1)!}\|P\|_{L^2(S^{11})}^2\\
 &=m\binom{m-1}{2}^{\!2}\|P\|_{L^2(S^{11})}^2.
\end{aligned}
\]
Note that
\[
 m\binom{m-1}{2}^{\!2}
 =\frac14m(m-1)^2(m-2)^2
 \asymp m^5,\qquad m\geq3.
\]
Expand $F$ in homogeneous components, $F=\sum_{m\ge0}F^{[m]}$.
Since the ordinary degree of $\tau^2u_1$ is three, for $m<3$
the corresponding Taylor coefficient is zero. Using also the orthogonality of the coefficients
corresponding to different homogeneous degrees under the unitary-frame average, we obtain
\[
\begin{aligned}
 \mathbb E|C_F|^2
 &=\sum_{m\geq3}\mathbb E|C_{F^{[m]}}|^2\\
 &=\sum_{m\geq3}m\binom{m-1}{2}^{\!2}
 \|F^{[m]}\|_{L^2(S^{11})}^2\\
 &\asymp\sum_{m\geq3}m^5
 \|F^{[m]}\|_{L^2(S^{11})}^2.
\end{aligned}
\]

For the low-degree homogeneous parts $m=0,1,2$, since the corresponding
norm weights are bounded and the zero-order Taylor coefficient is the function itself,
we have
\[
\begin{aligned}
 &\sum_{m=0}^2\binom{m+5}{5}
 \|F^{[m]}\|_{L^2(S^{11})}^2\\
 &\quad\leq21\|F\|_{L^2(S^{11})}^2\\
 &\quad\lesssim\sum_{\rm charts}\int_K
 \|J_0F(q)\|^2\,dq.
\end{aligned}
\]
Combining the estimates above and noting that for $m\ge3$
$\binom{m+5}{5}\asymp m^5$, we obtain
\[
\begin{aligned}
 \|F\|_{H_6^2}^2
 &\lesssim\|F\|_{L^2(S^{11})}^2
 +\mathbb E|C_F|^2\\
 &\lesssim\sum_{\rm charts}\int_K
 \sum_{j=0}^5\|J_jF(q)\|^2\,dq.
\end{aligned}
\]
Together with Step 2, this proves \eqref{six:norm}. Enlarging $K$ to $K''$ preserves the lower bound because the integrands are nonnegative. For the upper bound, the coefficient comparison in Step 1 and the comparison of the pullback of spherical measure with $dq$ hold uniformly on $K''$. The images $\Phi_i(K'')$ have overlap bounded by the number of charts. Thus the argument in Step 2 bounds the sum over the enlarged sets by $C\|F\|_{H_6^2}^2$, as required.
\end{proof}

Write $P_p=\sum_{j=0}^4 J_jF(p)$; the same symbol is used for the polynomial on the boundary.

\begin{lem}\label{six:path}
Starting at the identity, follow a horizontal path of twelve segments. Take the first four directions to be $e_1,ie_1,e_1,ie_1$, in that order, and then use the remaining eight coordinate directions. The signed step lengths are $r s_i$, where the $s_i$ are independent and uniformly distributed on $[-12,12]$. Denote the endpoint by $Q_r$. There is a constant $c_1>0$, independent of $r>0$, such that every nonnegative measurable function $H$ satisfies
\[
 \mathbb E H(Q_r)\ge \frac{c_1}{|B_r|}\int_{B_r}H(q)\,dq.
\]
\end{lem}
\begin{proof}
First take $r=1$. Starting from the identity of the group, move first in the four horizontal directions
$e_1,ie_1,e_1,ie_1$,
and denote the corresponding real parameters by $a,b,c,d$.
By the multiplication formula of the Heisenberg group, after the first two steps we have
\[
 (ae_1,0)(ibe_1,0)
 =((a+ib)e_1,ab).
\]
Moving a distance $c$ in the $e_1$ direction gives
\[
\begin{aligned}
 &((a+ib)e_1,ab)(ce_1,0)\\
 &=((a+c+ib)e_1,ab-bc)\\
 &=((a+c+ib)e_1,b(a-c)).
\end{aligned}
\]
At the fourth step, move a distance $d$ in the $ie_1$ direction;
then the first complex coordinate becomes $A+iB$ and the central coordinate becomes
$t_1$, where
\[
 A=a+c,\qquad B=b+d,\qquad
 t_1=b(a-c)+Ad.
\]

Now consider the remaining eight horizontal directions. Denote the target horizontal coordinates by
\[
 v=(A+iB,x_2+iy_2,\ldots,x_5+iy_5).
\]
For each $j=2,\ldots,5$, move successively in the $e_j$ and
$ie_j$ directions by parameters $x_j$ and $y_j$.
Since distinct complex coordinate directions are orthogonal, the other complex coordinates already determined
do not affect the central increment of these two steps.
Again by the group multiplication formula,
\[
 (x_je_j,0)(iy_je_j,0)
 =((x_j+iy_j)e_j,x_jy_j).
\]
Hence these two steps contribute $x_jy_j$ to the central coordinate.
Thus the total contribution of the last eight steps to the central coordinate is
\[
 \Delta t=\sum_{j=2}^5x_jy_j.
\]
Since the absolute values of all horizontal real coordinates are at most one,
\[
 |\Delta t|
 \leq\sum_{j=2}^5|x_jy_j|\leq4.
\]
After all twelve steps, the central coordinate is therefore
\[
 t=b(a-c)+Ad+\sum_{j=2}^5x_jy_j.
\]
Given a target point $(v,t)$, the central increment produced by the last eight steps
is already determined; hence one only needs to realize in the first four steps the central coordinate
\[
 t_1=t-\sum_{j=2}^5x_jy_j.
\]
When $|t|\le1$, we have $|t_1|\le5$.

Take $1\le b\le2$. Then $d=B-b$ and $a-c=(t_1-Ad)/b$; hence when $|t_1|\le5$ all required parameters lie in $[-12,12]$. More precisely, $|d|\le3$, $|a-c|\le8$, and hence $|a|,|c|\le9/2$. The remaining eight output horizontal coordinates are exactly the last eight parameters. Once these parameters are fixed, the central coordinate differs from $t_1$ by a known constant. Fixing $b$, the remaining change of variables satisfies
\[
 \det\frac{\partial(A,B,t_1)}{\partial(a,c,d)}=
 \det\begin{pmatrix}1&1&0\\0&0&1\\ b+d&-b+d&A\end{pmatrix}=2b.
\]
For every endpoint in $B_1$, the inverse transformation above is valid for all $1\le b\le2$.

Let $Q$ denote the random endpoint produced by the twelve horizontal steps above,
and let $\rho$ denote the density of its probability distribution with respect to the translation-invariant measure
$dq=dv\,dt$ on the Heisenberg group; that is, for every
measurable set $E\subseteq\mathbb H^5$,
\[
 \mathbb P(Q\in E)=\int_E\rho(q)\,dq.
\]
Saying that the endpoint density has a uniform positive lower bound on $B_1$
means that there is a constant $c>0$ such that
\[
 \rho(q)\geq c
\]
holds almost everywhere on $B_1$. Equivalently, for every
measurable set $E\subseteq B_1$,
\[
 \mathbb P(Q\in E)\geq c|E|.
\]
Hence, for every nonnegative measurable function $H$,
\[
\begin{aligned}
 \mathbb E[H(Q)]
 &=\int_{\mathbb H^5}H(q)\rho(q)\,dq\\
 &\geq c\int_{B_1}H(q)\,dq.
\end{aligned}
\]
Since the twelve real parameters are chosen independently and uniformly on $[-12,12]$,
their joint probability density is $24^{-12}$.
Fix the remaining eight horizontal coordinates and set
\[
 t_1=t-\sum_{j=2}^5x_jy_j.
\]
For any given endpoint $q\in B_1$, we have
$|A|,|B|\le1$ and $|t_1|\le5$.
Fixing $b\in[1,2]$, from
\[
 A=a+c,\qquad B=b+d,\qquad t_1=b(a-c)+Ad,
\]
we can solve uniquely
\[
 a=A+\frac{t_1-AB}{2b},\qquad
 c=\frac{AB-t_1}{2b},\qquad d=B-b.
\]
Therefore $|a|\le4$, $|c|\le3$, $|d|\le3$,
and the corresponding parameters all lie in the original parameter interval.
On the other hand, fixing $b$ and the other eight horizontal coordinates, from
\[
 A=a+c,\qquad B=b+d,
\]
we obtain
\[
 t=2b(a-A)+AB+\sum_{j=2}^5x_jy_j.
\]
Therefore the Jacobian determinant of the change of variables $(a,c,d)\mapsto(A,B,t)$
satisfies
\[
 \left|\det\frac{\partial(A,B,t)}
 {\partial(a,c,d)}\right|=2b,
 \qquad 1\leq b\leq2.
\]
Hence, by the change-of-variables formula,
\[
 da\,dc\,dd=\frac1{2b}\,dA\,dB\,dt.
\]
Note that the other eight horizontal coordinates remain unchanged under the transformation, so
\[
 da\,db\,dc\,dd\prod_{j=2}^5dx_j\,dy_j
 =\frac1{2b}\,dq\,db.
\]
Thus, for any measurable set $E\subseteq B_1$,
\[
 \mathbb P(Q\in E,\ 1\leq b\leq2)
 =24^{-12}\int_1^2\int_E\frac1{2b}\,dq\,db.
\]
Therefore
\[
\begin{aligned}
 \mathbb P(Q\in E)
 &\geq\mathbb P(Q\in E,\ 1\leq b\leq2)\\
 &=24^{-12}\int_1^2\int_E\frac1{2b}\,dq\,db\\
 &=24^{-12}\left(\int_1^2\frac{db}{2b}\right)|E|.
\end{aligned}
\]
Consequently, the probability density of the endpoint has a uniform positive lower bound with respect to the translation-invariant measure $dq$
almost everywhere on $B_1$:
\[
 c_*=24^{-12}\int_1^2\frac{db}{2b}
 =\frac{\log2}{2\cdot24^{12}}>0.
\]
For general $r$, $Q_r$ has the same distribution as $\delta_r Q_1$, so the lower bound for the density becomes $c_*r^{-12}$. Using $|B_r|=r^{12}|B_1|$ and taking $c_1=c_*|B_1|$ gives the required inequality.
\end{proof}
\begin{lem}\label{six:maximal}
Define $G=\sum_{|I|=5}|X_IF|$ on $K''$ and extend $G$ by zero outside $K''$. For each horizontal coordinate direction $a$, define the one-dimensional centered maximal operator along its flow by
\[
 \mathcal M_a H(p)=\sup_{h>0}\frac1{2h}\int_{-h}^h|H(p(ta,0))|\,dt.
\]
Let $\mathcal V_0=\{e_j,ie_j:1\le j\le5\}$ be the set of horizontal coordinate directions. Set
\[
 M=G+\sum_{\ell=1}^{12}\ \sum_{(a_1,\ldots,a_\ell)\in(\mathcal V_0)^\ell}
 \mathcal M_{a_1}\cdots\mathcal M_{a_\ell}G.
\]
Then $\|M\|_{L^2(dp)}\lesssim\|F\|_{H_6^2}$.
\end{lem}
\begin{proof}
Write $v_j=x_j+iy_j$, and let $z$ denote the remaining four complex coordinates.
To simplify notation, put $x=x_j$, $y=y_j$.
The flow in the $e_j$ direction maps
\[
 (x,y,z,t)\longmapsto(x+s,y,z,t-ys).
\]
Since
\[
 (t-ys)+(x+s)y=t+xy,
\]
the quantity $\tau=t+xy$ is invariant along this flow.
Make the change of variables
\[
 (x,y,z,t)\longmapsto(x,y,z,\tau),
 \qquad \tau=t+xy.
\]
Its Jacobian is $1$, so
\[
 dp=dx\,dy\,dz\,dt
   =dx\,dy\,dz\,d\tau.
\]
Let
\[
 \widetilde H(x,y,z,\tau)
 =H(x,y,z,\tau-xy).
\]
Then
\begin{align*}
 &H(x+s,y,z,t-ys)\\
 &\qquad=H(x+s,y,z,\tau-(x+s)y)\\
 &\qquad=\widetilde H(x+s,y,z,\tau).
\end{align*}
Therefore
\begin{align*}
 &\mathcal M_{e_j}H(x,y,z,\tau-xy)\\
 &\qquad=\sup_{r>0}\frac{1}{2r}
 \int_{-r}^{r}
 |\widetilde H(x+s,y,z,\tau)|\,ds.
\end{align*}
For fixed $y,z,\tau$, the right-hand side is the one-dimensional centered maximal function of $x\mapsto\widetilde H(x,y,z,\tau)$, evaluated at $x$.
By the one-dimensional Hardy--Littlewood maximal theorem,
for almost every $(y,z,\tau)$ we have
\begin{align*}
 &\int_{\mathbb R}
 |\mathcal M_{e_j}H(x,y,z,\tau-xy)|^2\,dx\\
 &\qquad\leq C\int_{\mathbb R}
 |\widetilde H(x,y,z,\tau)|^2\,dx,
\end{align*}
where the constant $C$ is independent of $y,z,\tau$.
Integrating over $y,z,\tau$, Fubini's theorem and the measure-preserving property of the
coordinate transformation above give
\begin{align*}
 \|\mathcal M_{e_j}H\|_2^2
 &=\int\left(\int_{\mathbb R}
 |\mathcal M_{e_j}H(x,y,z,\tau-xy)|^2\,dx
 \right)dy\,dz\,d\tau\\
 &\leq C\int\left(\int_{\mathbb R}
 |\widetilde H(x,y,z,\tau)|^2\,dx
 \right)dy\,dz\,d\tau\\
 &=C\|H\|_2^2.
\end{align*}

Similarly, the flow in the $ie_j$ direction maps
\[
 (x,y,z,t)\longmapsto(x,y+s,z,t+xs).
\]
Since
\[
 (t+xs)-x(y+s)=t-xy,
\]
after the measure-preserving change of variables $\tau=t-xy$,
this flow becomes ordinary translation in $y$.
Applying the one-dimensional centered maximal theorem in $y$,
and then Fubini's theorem, gives
\[
 \|\mathcal M_{ie_j}H\|_2^2\leq C\|H\|_2^2.
\]
Combining these estimates, for every
$a\in\{e_j,ie_j:1\leq j\leq5\}$,
we have
\[
 \|\mathcal M_aH\|_2\leq C\|H\|_2,
\]
where $C$ is independent of $a$ and $H$.

Fix any directions $a_1,\ldots,a_l$; iterating the estimate above gives
\[
 \|\mathcal M_{a_1}\cdots\mathcal M_{a_l}G\|_2\le C^l\|G\|_2.
\]
For each length $l$ there are at most $10^l$ terms, and $l\le12$. Summing over these terms and using Lemma~\ref{six:jetslem} and Lemma~\ref{six:normlem}, we obtain
\[
 \|M\|_2\lesssim\|G\|_2\lesssim\left(\int_{K''}\|J_5F\|^2\,dp\right)^{1/2}\lesssim\|F\|_{H_6^2}.
\]
\end{proof}
\begin{lem}\label{six:tay}
Take $M$ as in Lemma~\ref{six:maximal}. Then there exists $r_0>0$ such that for $p\in K'$, $0<r<r_0$ and $0\le j\le4$,
\begin{equation}\label{six:error}
 \frac{1}{|B_r|}\int_{B_r}\|J_jF(pq)-J_jP_p(q)\|\,dq\le C r^{5-j}M(p).
\end{equation}
\end{lem}
\begin{proof}
Subtracting the weighted Taylor polynomial of $F\circ T_p$ through degree four makes all horizontal derivatives of orders zero through four vanish at the origin. Along the twelve segments of the path in Lemma~\ref{six:path}, we can then bound each derivative in terms of derivatives of the next higher order.

Let $H=F\circ T_p-P_p$ and $D_jH=\sum_{|I|=j}|X_IH|$. Then $D_jH(0)=0$ for $j\le4$. Let $Q_i$ be the endpoint after the $i$-th step from the identity (here the subscript denotes the step number), with $Q_0=0$. The step lengths are independent and uniformly distributed on $[-h,h]$, where $h=12r$, and the directions are fixed in the order listed in Lemma~\ref{six:path}. Choose $r_0$ so that all intermediate points starting from $p\in K'$ lie in $K''$. Set
\[A_j=\max_{0\le i\le12}\mathbb E D_jH(Q_i).\]
Fifth-order horizontal derivatives annihilate $P_p$, so $D_5H(Q_i)=G(pQ_i)$. Define $\mathcal A_{a,h}g(x)=(2h)^{-1}\int_{-h}^h g(x(ta,0))\,dt$. By independence of the step lengths and $G\ge0$,
\[
 \mathbb E G(pQ_i)=(\mathcal A_{a_1,h}\cdots\mathcal A_{a_i,h}G)(p)
 \le(\mathcal M_{a_1}\cdots\mathcal M_{a_i}G)(p).
\]
Here $a_i$ denotes the direction of step $i$. For $i=0$ we interpret the empty product as the identity. The definition of $M$ in Lemma~\ref{six:maximal} gives $A_5\le M(p)$.

For $j\le4$, add the increments of $X_IH$ along the path segment by segment. If the $i$-th step is in direction $a_i$, then, given $Q_{i-1}=q$, for any nonnegative $g$ we have
\begin{align*}
 \frac1{2h}\int_{-h}^h\left|\int_0^s g(q(ta_i,0))\,dt\right|ds
 &=\frac1{2h}\int_{-h}^h(h-|t|)g(q(ta_i,0))\,dt\\
 &\le h\,\mathbb E[g(Q_i)\mid Q_{i-1}=q].
\end{align*}
By the fundamental theorem of calculus, the increment of $X_IH$ in the $i$-th step is
\[
 \int_0^s (X_{a_i}X_IH)(q(ta_i,0))\,dt.
\]
The absolute value of the increment is bounded by the integral of the absolute value of the integrand from $\min(0,s)$ to $\max(0,s)$. Apply the conditional expectation bound with $g=|X_{a_i}X_IH|$. The sum of these functions over $I$ is at most $D_{j+1}H$. Summing over the first $m$ steps gives
\[
 \mathbb E D_jH(Q_m)\le h\sum_{i=1}^{m}\mathbb E D_{j+1}H(Q_i),\qquad A_j\le144r A_{j+1}.
\]
Iterating from $j=4$ down to $j=0$ yields $A_j\le(144r)^{5-j}M(p)$. Combining the density bound in Lemma~\ref{six:path} with Lemma~\ref{six:jetslem} and $T_pT_q=T_{pq}$ gives
\[
 \frac1{|B_r|}\int_{B_r}\|J_jF(pq)-J_jP_p(q)\|\,dq
 \lesssim \mathbb E D_jH(Q_{12})\lesssim r^{5-j}M(p).
\]
\end{proof}

Below, $\kappa\ge1$ denotes the magnification factor. In each chart set
\[
 s=|F|,\qquad \lambda=\max\{1,\max_{1\le j\le4}(\|J_jF\|/s)^{1/j}\},\qquad E=s^2\lambda^{10}.
\]
Write $A(F)=\sum_{\rm charts}\int_K E\,dp$. By Lemma~\ref{six:jetslem} and $\lambda\ge1$, the values of $\lambda$ in different charts are uniformly comparable on overlaps. The interiors of the small charts cover the sphere, hence
\begin{equation}\label{six:charts}
 \sum_{\rm charts}\int_{K'} E\,dp\lesssim A(F).
\end{equation}
To prove $A(F)\lesssim\|F\|_{H_6^2}^2$, first suppose that there is a sequence $F_n$, holomorphic and zero-free in a neighborhood of the closed ball, satisfying
\begin{equation}\label{six:contradiction}
 \epsilon_n:=\frac{\|F_n\|_{H_6^2}^2}{A(F_n)}\longrightarrow0.
\end{equation}
On the disjoint union of the chart sets $K$, set $d\mu_n=E_n\,dp/A(F_n)$. Below we omit the subscript $n$ when no confusion can arise.

\begin{lem}\label{six:good}
Under assumption \eqref{six:contradiction}, there exist measurable sets $G_n$ such that $\mu_n(G_n)\to1$ and
\[
 \inf_{G_n}\lambda_n\longrightarrow\infty,\qquad
 \sup_{G_n}\frac{M_n}{s_n\lambda_n^5}\longrightarrow0.
\]
\end{lem}
\begin{proof}
By Lemma~\ref{six:normlem} and Lemma~\ref{six:maximal},
\[
 \int\left(\lambda^{-10}+\frac{M^2}{s^2\lambda^{10}}\right)d\mu_n
 =\frac{1}{A(F_n)}\sum_{\rm charts}\int_K(s^2+M^2)\,dp\lesssim\epsilon_n.
\]
Here the factor $E=s^2\lambda^{10}$ is used precisely to cancel the denominators.

Let $G_n$ be the set of points where the quantity in parentheses is at most $\sqrt{\epsilon_n}$. By Markov's inequality, the complement has probability at most $C\sqrt{\epsilon_n}$; on $G_n$ the two nonnegative terms are each at most $\sqrt{\epsilon_n}$, that is,
\[
 \lambda^{-10}\le\sqrt{\epsilon_n},\qquad
 \left(\frac{M}{s\lambda^5}\right)^2\le\sqrt{\epsilon_n}.
\]
Taking the negative one-tenth power and the square root, respectively, gives $\lambda\ge\epsilon_n^{-1/20}$ and $M/(s\lambda^5)\le\epsilon_n^{1/4}$.
\end{proof}

Points in $G_n$ are called good points. By the estimates above,
every good point $p\in G_n$ satisfies
\[
 \lambda(p)\geq\epsilon_n^{-1/20},
 \qquad
 \frac{M(p)}{s(p)\lambda(p)^5}
 \leq\epsilon_n^{1/4}.
\]
For each such point $p$, define the normalized function and its weighted fourth-order
Taylor polynomial by
\[
 U^p=\frac{F\circ T_p\circ\delta_{1/\lambda(p)}}{F(p)},
 \qquad
 P^p=\frac{P_p\circ\delta_{1/\lambda(p)}}{F(p)}.
\]
\begin{lem}\label{six:limit}
Given any sequence $p_n\in G_n$, there is a subsequence along which $P^{p_n}$ converges coefficientwise to a polynomial $P$ of weighted degree at most four. We have $P(0)=1$, and the largest modulus among the nonconstant coefficients is one. Along the same subsequence, $U^{p_n}$ converges locally uniformly in $\mathcal D$ to $P$, and $P$ has no zeros in $\mathcal D$.
\end{lem}
\begin{proof}
By Lemma~\ref{six:good}, we have $\lambda>1$ for all sufficiently large indices. Thus $P^p$ has constant term one, all its nonconstant coefficients have modulus at most one, and at least one of them has modulus one. Compactness in the finite-dimensional coefficient space gives a subsequence converging coefficientwise to a polynomial $P$.

We first prove convergence on the boundary. For any fixed $\kappa>0$, when $n$ is sufficiently large we have $\kappa/\lambda(p)<r_0$. Taking $j=0$ in Lemma~\ref{six:tay} and setting $q'=\delta_{1/\lambda(p)}q$ gives
\begin{align*}
 \frac1{|B_\kappa|}\int_{B_\kappa}|U^p-P^p|\,dq
 &=\frac1{s(p)|B_{\kappa/\lambda(p)}|}\int_{B_{\kappa/\lambda(p)}}|F(pq')-P_p(q')|\,dq'\\
 &\le C\kappa^5\frac{M(p)}{s(p)\lambda(p)^5}\le C\kappa^5\epsilon_n^{1/4}.
\end{align*}
Since coefficient convergence implies that $P^p$ converges uniformly to $P$ on $\overline{B_\kappa}$, it follows that $U^p\to P$ in $L^1(B_\kappa)$.

We next prove uniform convergence on compact subsets of the domain. Let $H_n=U^{p_n}-P$. For any $K_0\Subset\mathcal D$, there exists $a>0$ such that for all $(u,w)\in K_0$ and all $w'$ with $|w'-w|<a$, we have $h'=\operatorname{Re}w'\ge a$ and $|u|/\sqrt{2h'}\le\theta<1$. This follows because $2\operatorname{Re}w-|u|^2$ has a strictly positive minimum on $K_0$.

Let $dA$ denote area measure in the complex plane. Applying the submean inequality to the modulus of the holomorphic function $w'\mapsto H_n(u,w')$ gives
\[
 |H_n(u,w)|\le\frac1{\pi a^2}\int_{|w'-w|<a}|H_n(u,w')|\,dA(w').
\]
Fix $w'=h'+it'$ as above. The corresponding slice of $\mathcal D$ is the ball $|v|<\sqrt{2h'}$. The function $v\mapsto H_n(v,w')$ is holomorphic on this ball and continuous on its closure. Let $d\sigma$ denote normalized surface measure on the unit sphere $S^9$. Since $|u|/\sqrt{2h'}\le\theta<1$, rescaling to the unit ball bounds the Poisson kernel at $u/\sqrt{2h'}$ by a constant depending only on $\theta$. The Poisson integral formula and the triangle inequality give
\[
 |H_n(u,w')|\le C_\theta\int_{S^9}
 |H_n(\sqrt{2h'}\omega,w')|\,d\sigma(\omega).
\]
Substituting this into the submean inequality and using $dA(w')=dh'\,dt'$ gives
\[
 |H_n(u,w)|\le C_{K_0}\int_{|w'-w|<a}\int_{S^9}
 |H_n(\sqrt{2h'}\omega,w')|\,d\sigma(\omega)\,dh'\,dt'.
\]
Let $v=\rho\omega$, where $\rho=\sqrt{2h'}$; then $\rho\,d\rho=dh'$. By the polar coordinates formula in $\mathbb C^5\simeq\mathbb R^{10}$,
\[
 dv=C\rho^9\,d\rho\,d\sigma(\omega)
   =C(2h')^4\,dh'\,d\sigma(\omega).
\]
Since $h'\ge a$, we have $dh'\,d\sigma(\omega)\,dt'\le C_a\,dv\,dt'$. Also $w'=|v|^2/2+it'$, so $(v,w')$ is precisely the boundary point represented by $q=(v,t')$, and $dq=dv\,dt'$. By compactness of $K_0$, one can choose $\kappa$ depending only on $K_0$ so that all these points $q$ lie in $B_\kappa$. Hence, by the boundary $L^1$ convergence already proved,
\[
 \sup_{(u,w)\in K_0}|H_n(u,w)|
 \le C'_{K_0}\int_{B_\kappa}|H_n(q)|\,dq\longrightarrow0.
\]
This proves that $U^{p_n}$ converges locally uniformly to $P$ in $\mathcal D$.

Finally we prove that $P$ is zero-free in $\mathcal D$. Convergence of the constant term gives $P(0)=1$. Although $0\in\partial\mathcal D$, this equality still shows that $P$ is not the zero polynomial. Suppose there is $z_0\in\mathcal D$ with $P(z_0)=0$, and set $z(\zeta)=(1-\zeta)z_0$. Then the one-variable polynomial $g(\zeta)=P(z(\zeta))$ satisfies $g(0)=0$ and $g(1)=1$, so it is not identically zero. Take $r>0$ sufficiently small that $z(\zeta)\in\mathcal D$ for $|\zeta|<r$. On this disc, the function $\zeta\mapsto U^{p_n}(z(\zeta))$ is holomorphic and zero-free, and converges locally uniformly to $g$. By the one-variable Hurwitz theorem, $g$ is zero-free on this disc, contradicting $g(0)=0$.
\end{proof}
\begin{lem}\label{six:class}
Suppose that $P$ satisfies the normalization in Lemma~\ref{six:limit} and has no zeros in $\mathcal D$. Then exactly one of the following alternatives holds.
\begin{enumerate}
\item $P=c_4w^2+wB(u)+C(u)$, where $c_4\ne0$, $\deg B\le2$ and $\deg C\le4$.
\item $P=aw+C(u)$, where $a\ne0$ and $\deg C\le2$.
\end{enumerate}
We call them the quartic type and the quadratic type, respectively.
\end{lem}
\begin{proof}
By the weighted degree bounds, $P=c_4w^2+wB(u)+C(u)$ with $\deg B\le2$ and $\deg C\le4$. If $c_4\ne0$, we are in the first case. Assume $c_4=0$. For any $T>0$, when $|u|^2<2T$,
since $(u,T)\in\mathcal D$, we have
\[
 B(u)+\frac{C(u)}{T}
 =\frac{P(u,T)}{T}\neq0.
\]
We next prove that $B$ either vanishes identically or is nowhere zero in $\mathbb C^5$.

Indeed, suppose $B\not\equiv0$ and there is
$u_0\in\mathbb C^5$ with $B(u_0)=0$.
Then we can choose $u_1\in\mathbb C^5$ with $B(u_1)\ne0$.
Consider the complex line through $u_0,u_1$:
\[
 u(\zeta)=u_0+\zeta(u_1-u_0),
 \qquad \zeta\in\mathbb C.
\]
Set
\[
 g(\zeta)=B(u(\zeta)),\qquad
 g_T(\zeta)=B(u(\zeta))
 +\frac{C(u(\zeta))}{T}.
\]
Then $g$ is a one-variable polynomial and
\[
 g(0)=0,\qquad g(1)\neq0.
\]
For $|\zeta|\le2$ we have
\[
 |u(\zeta)|
 \leq |u_0|+2|u_1-u_0|.
\]
Hence, for sufficiently large $T$, for all $|\zeta|\le2$,
we have $|u(\zeta)|^2<2T$, and therefore
\[
 g_T(\zeta)
 =\frac{P(u(\zeta),T)}{T}\neq0.
\]
On the other hand,
\[
 \sup_{|\zeta|\leq2}|g_T(\zeta)-g(\zeta)|
 =\frac1T\sup_{|\zeta|\leq2}|C(u(\zeta))|
 \longrightarrow0.
\]
Thus $g_T$ is zero-free on the disc $|\zeta|<2$
and converges uniformly to $g$.
Since $g(1)\ne0$, the one-variable Hurwitz theorem implies that
$g$ is zero-free throughout this disc,
contradicting $g(0)=0$.
Therefore $B$ either vanishes identically or is nowhere zero in $\mathbb C^5$.

If $B=0$, then for any $u$ and any real $T>|u|^2/2$ we get $C(u)=P(u,T)\ne0$. This would force $C$ to be constant, contradicting the condition that the largest modulus among the nonconstant coefficients is one. Hence $B=a\ne0$. For any fixed $u\in\mathbb C^5$, the unique root in $w$ of the linear polynomial
$P(u,w)=aw+C(u)$ is $w=-C(u)/a$.
Since $P$ is zero-free in $\mathcal D$,
\[
 \left(u,-\frac{C(u)}{a}\right)\notin\mathcal D.
\]
From the definition of $\mathcal D$ we obtain
\[
 \operatorname{Re}\frac{C(u)}{a}
 \geq-\frac{|u|^2}{2},
 \qquad u\in\mathbb C^5.
\] Hence
\[
 \operatorname{Re}(-C(u)/a)\le |u|^2/2.
\]
If $m=\deg C>2$, let $C_m$ be the highest-degree homogeneous part. Choose $v$ with $C_m(v)\ne0$, and then multiply $v$ by a suitable phase so that $\operatorname{Re}(-C_m(v)/a)>0$. Substitute $u=tv$ into the inequality above, divide by $t^m$, and let the positive real number $t\to\infty$; the left-hand side tends to a positive number while the right-hand side tends to zero, a contradiction. Hence $\deg C\le2$.
\end{proof}
\begin{lem}\label{six:select}
Assume \eqref{six:contradiction}. After passage to a subsequence, there are fixed parameters $k\in\{2,4\}$ and $\eta,\delta>0$ and measurable sets $D_n\subset G_n$ with $\mu_n(D_n)\ge\delta$. For every $p\in D_n$ there is a polynomial $P$ of weighted degree $k$ with all coefficients of modulus at most one and with the coefficient of $w^{k/2}$ of modulus at least $\eta$. The polynomials can be chosen so that the coefficients of $P-P^p$ tend to zero uniformly over the selected centers.
\end{lem}
\begin{proof}
Write $c_4(P^p)$ for the coefficient of $w^2$ in $P^p$. Its distribution on $G_n$ determines which of the following cases occurs.

\smallskip\noindent\textbf{First case.} Suppose there exists $\eta>0$ such that
\[\limsup_{n\to\infty}\mu_n\{p\in G_n:|c_4(P^p)|\ge\eta\}>0.\]
Let $\delta$ be half this limit superior. Passing to a subsequence, we may assume that the set in the preceding display has $\mu_n$-measure at least $\delta$. Denote this set by $D_n$ and take $k=4$ and $P=P^p$.

\smallskip\noindent\textbf{Second case.} Suppose the above upper limit is zero for every $\eta>0$. Choose a strictly increasing sequence $n_j$ such that
\[
 \mu_{n_j}(G_{n_j})\ge 1-1/j,\qquad
 \mu_{n_j}\{p\in G_{n_j}:|c_4(P^p)|\ge1/j\}\le 1/j.
\]

Set
\[
 D_{n_j}=\left\{p\in G_{n_j}:
 |c_4(P^p)|<\frac1j\right\}.
\]
The two inequalities imply
\begin{align*}
 \mu_{n_j}(D_{n_j})
 &=\mu_{n_j}(G_{n_j})\\
 &\quad-\mu_{n_j}\left\{p\in G_{n_j}:
 |c_4(P^p)|\geq\frac1j\right\}\\
 &\geq 1-\frac2j.
\end{align*}
Hence, for $j\ge4$,
\[
 \mu_{n_j}(D_{n_j})\geq\frac12.
\]
On the other hand, by the definition of $D_{n_j}$,
\[
 \sup_{p\in D_{n_j}}|c_4(P^p)|
 \leq\frac1j\longrightarrow0.
\]
Thus the coefficient of $w^2$ in $P^p$ tends to zero uniformly on $D_{n_j}$.

We claim that all weighted third- and fourth-order coefficients of $P^p$ tend to zero uniformly on $D_{n_j}$, and that the coefficients of the $w$ term have a uniform positive lower bound in modulus. Otherwise, along a subsequence one could choose points for which some third- or fourth-order coefficient stays bounded away from zero in modulus, or for which the $w$ coefficient tends to zero. By Lemma~\ref{six:limit}, passing to a further subsequence gives a zero-free limit polynomial. Its $w^2$ coefficient is zero, so by Lemma~\ref{six:class} it must be $aw+C(u)$, where $a\ne0$ and $\deg C\le2$.
Decompose $P^p$ by weighted degree as
\[
 P^p=\sum_{m=0}^4 P_m^p,
\]
where $P_m^p$ is the homogeneous part of weighted degree $m$,
and let $a_p$ be the coefficient of $w$ in $P^p$.
We next prove that
\[
 \sup_{p\in D_{n_j}}
 \bigl(\|P_3^p\|+\|P_4^p\|\bigr)
 \longrightarrow0,
\]
and that there exists $\eta>0$ such that for sufficiently large $j$,
\[
 |a_p|\geq\eta,\qquad p\in D_{n_j}.
\]

If the first assertion were false, then there would exist $\varepsilon_0>0$
such that, after passing to a subsequence, one can choose $p_j\in D_{n_j}$ with
\[
 \|P_3^{p_j}\|+\|P_4^{p_j}\|
 \geq\varepsilon_0.
\]
Since $D_{n_j}\subset G_{n_j}$,
Lemma~\ref{six:limit}, after passing to a further subsequence, gives
that $P^{p_j}$ converges coefficientwise to a polynomial $P_\infty$
that is zero-free in $\mathcal D$.
Moreover, since
\[
 |c_4(P^{p_j})|<\frac1j,
\]
the coefficient of $w^2$ in $P_\infty$ is zero.
By Lemma~\ref{six:class}, necessarily
\[
 P_\infty(u,w)=aw+C(u),
 \qquad a\neq0,\quad \deg C\leq2.
\]
Hence the weighted third- and fourth-order parts of $P_\infty$ both vanish.
Coefficient convergence gives
\[
 \|P_3^{p_j}\|+\|P_4^{p_j}\|
 \longrightarrow0,
\]
contradicting the inequality above.

If the second assertion were false, then after passing to a subsequence one could choose
$p_j\in D_{n_j}$ such that
\[
 |a_{p_j}|\longrightarrow0.
\]
Similarly, after passing to a further subsequence, $P^{p_j}$ converges coefficientwise to
\[
 P_\infty(u,w)=aw+C(u),
 \qquad a\neq0,\quad\deg C\leq2.
\]
But coefficient convergence gives
\[
 a=\lim_{j\to\infty}a_{p_j}=0,
\]
a contradiction. Hence both assertions hold.

Now, for each $p\in D_{n_j}$, set
\[
 P=P_0^p+P_1^p+P_2^p.
\]
Since the coefficient of the $w$ term in $P$ satisfies $|a_p|\ge\eta$,
the weighted degree of $P$ is exactly two.
Moreover, since the coefficients of $P$ are taken from $P^p$,
their moduli are at most one. On the other hand,
\[
 P-P^p=-P_3^p-P_4^p,
\]
and hence
\begin{align*}
 \sup_{p\in D_{n_j}}\|P-P^p\|
 &\leq\sup_{p\in D_{n_j}}
 \bigl(\|P_3^p\|+\|P_4^p\|\bigr)\\
 &\longrightarrow0.
\end{align*}
Combining this with $\mu_{n_j}(D_{n_j})\ge1/2$,
and taking $k=2$, $\delta=1/2$ gives the desired conclusion.
\end{proof}

Retain the subsequence and the data $D_n,k,\eta,\delta$ from Lemma~\ref{six:select}. In each chart we group the points according to two dyadic parameters $L,S_0\in2^{\mathbb Z}$ by setting
\[
 D_n(L,S_0)=\{p\in D_n\cap K:L\le\lambda(p)<2L,\ S_0\le s(p)<2S_0\},\qquad r=\kappa/L.
\]
We first fix $\kappa$ sufficiently large and then choose $n$ sufficiently large depending on that choice. By Lemma~\ref{six:good}, the radii $r$ tend to zero uniformly over all nonempty classes. Unless otherwise stated, the implicit constants may depend on $\eta$ and the fixed family of charts, but are independent of $\kappa,n,L,S_0$.

\begin{lem}\label{six:scaled}
For each $p\in D_n(L,S_0)$, let $P$ be the polynomial chosen in Lemma~\ref{six:select}. Outside a single exceptional set of relative volume at most $\kappa^{-8}$, every $q\in B_{10\kappa}$ satisfies the following estimate simultaneously for $0\le j\le4$.
\begin{equation}\label{six:compare}
 \left\|\frac{J_j F(p\,\delta_{1/\lambda(p)}q)}{F(p)\lambda(p)^j}-J_jP(q)\right\|\le \min(1,\eta/2)\kappa^{-4},\qquad 0\le j\le4.
\end{equation}
\end{lem}
\begin{proof}
From $\delta_a\circ T_q=T_{\delta_a q}\circ\delta_a$, we have
\[
 J_jP^p(q)=\frac{J_jP_p(\delta_{1/\lambda(p)}q)}{F(p)\lambda(p)^j}.
\]
Replace $P$ by $P^p$ in \eqref{six:compare}. Taking radius $10\kappa/\lambda(p)$ in Lemma~\ref{six:tay} and rescaling variables, the average over $B_{10\kappa}$ of the left-hand side is at most
\[
 C(10\kappa)^{5-j}\frac{M(p)}{s(p)\lambda(p)^5}.
\]
Lemma~\ref{six:good} bounds this average by $C\kappa^{5-j}\epsilon_n^{1/4}$. It remains to estimate the error incurred in replacing $P^p$ by $P$. Let $d_n$ be the largest modulus of a coefficient of $P-P^p$, with the supremum taken over all selected centers. Lemma~\ref{six:select} gives $d_n\to0$. For $q=(v,t)\in B_{10\kappa}$ we have $|v|\le10\kappa$ and $\big||v|^2/2+it\big|\le150\kappa^2$. Substitute $v+u$ and $w_q+w+\bar v\cdot u$ for the horizontal and vertical variables, respectively. In the resulting expansion of a monomial of weighted degree $m$, the coefficients of weighted degree $j$ are bounded by $C\kappa^{m-j}$. Since $m\le4$, we obtain
\[
 \sup_{q\in B_{10\kappa}}\|J_j(P-P^p)(q)\|\le C \kappa^{4-j}d_n.
\]
For $0\le j\le4$, let $\mathcal E_j$ be the set of points in $B_{10\kappa}$ where the left-hand side of \eqref{six:compare} exceeds $\min(1,\eta/2)\kappa^{-4}$. Combining the two error bounds and applying Markov's inequality to each order, we obtain
\[
 \frac{|\bigcup_{j=0}^4\mathcal E_j|}{|B_{10\kappa}|}
 \le C_\eta\sum_{j=0}^4 (\kappa^{9-j}\epsilon_n^{1/4}+\kappa^{8-j}d_n)
 \le C'_\eta(\kappa^9\epsilon_n^{1/4}+\kappa^8d_n).
\]
For each fixed $\kappa\ge1$, the right-hand side tends to zero uniformly. Hence we may choose $n_0(\kappa)$ such that for $n\ge n_0(\kappa)$ this ratio is at most $\kappa^{-8}$, and all centers satisfy $10\kappa/\lambda(p)<r_0$.
\end{proof}
\begin{lem}\label{six:rank}
Let $U(v)=Av+b\bar v$, where $A$ is a $5\times5$ complex matrix, $b\in\mathbb C$, $|b|\ge\eta>0$, and $\|A\|+|b|\le C_1$. Then the real rank of $U$ is at least five. For any $d\in\mathbb C^5$, $\kappa\ge1$ and fixed $C_2>0$, we have
\[
 \big|\{v\in\C^5:|v|<10\kappa,\ |U(v)+d|\le C_2\}\big|\le C \kappa^5,
\]
where $C$ depends only on $\eta,C_1,C_2$.
\end{lem}
\begin{proof}
For $U(v)=Av+b\bar v$, let its real singular values in decreasing order be $s_1,\ldots,s_{10}$. View $\mathbb C^5$ as a ten-dimensional real Euclidean space.
By the singular value decomposition of the real-linear map $U$, there exist two
real orthonormal bases $\{v_j\}_{j=1}^{10}$ and
$\{q_j\}_{j=1}^{10}$ such that
\[
 U(v_j)=s_jq_j,\qquad 1\leq j\leq10,
\]
where
\[
 s_1\geq s_2\geq\cdots\geq s_{10}\geq0
\]
are the real singular values of $U$.

We first prove $s_5\ge|b|$.
Let
\[
 W=\operatorname{span}_{\mathbb R}
 \{v_5,v_6,\ldots,v_{10}\}.
\]
Then $\dim_{\mathbb R}W=6$.
For any $v=\sum_{j=5}^{10}\xi_jv_j\in W$,
orthonormality of the two bases above gives
\begin{align*}
 |U(v)|^2
 &=\sum_{j=5}^{10}s_j^2\xi_j^2\\
 &\leq s_5^2\sum_{j=5}^{10}\xi_j^2\\
 &=s_5^2|v|^2.
\end{align*}
Since also $\dim_{\mathbb R}iW=6$, we have
\begin{align*}
 \dim_{\mathbb R}(W\cap iW)
 &=\dim_{\mathbb R}W+\dim_{\mathbb R}iW
   -\dim_{\mathbb R}(W+iW)\\
 &\geq6+6-10=2.
\end{align*}
Take a unit vector $v\in W\cap iW$;
then $v,iv\in W$, so
\[
 |U(v)|\leq s_5,\qquad |U(iv)|\leq s_5.
\]
On the other hand, from $U(v)=Av+b\bar v$ we have
\[
 U(iv)=iAv-ib\bar v,
\]
hence
\[
 U(v)+iU(iv)=2b\bar v.
\]
Thus
\begin{align*}
 2|b|
 &=|U(v)+iU(iv)|\\
 &\leq |U(v)|+|U(iv)|\\
 &\leq2s_5.
\end{align*}
Hence $s_5\ge|b|$.

Use orthogonal coordinates given by a real singular value decomposition. Write $v$ and $d$ in the input and output bases as $\xi$ and $d'$, respectively. The inequality $|U(v)+d|\le C_2$ implies $|s_j\xi_j+d'_j|\le C_2$. Since $s_j\ge|b|\ge\eta$ for $1\le j\le5$, each of the first five coordinates lies in an interval of length at most $2C_2/\eta$. Each remaining coordinate ranges over an interval of length at most $20\kappa$. These bounds are independent of the translation vector. Multiplying the ten lengths proves the volume estimate.
\end{proof}
\begin{lem}\label{six:thinlem}
For any $p\in D_n(L,S_0)$ one has
\begin{equation}\label{six:thin}
 \frac{|D_n(L,S_0)\cap pB_{4r}|}{|B_{4r}|}\le C \kappa^{-\beta_k},\qquad \beta_4=5,\quad\beta_2=7.
\end{equation}
\end{lem}
\begin{proof}
Let $x=p\,\delta_{1/\lambda(p)}q$, $q=(v,t)$. If $x\in pB_{4r}$, then $q\in B_{4r\lambda(p)}\subset B_{10\kappa}$.
Let $\mathcal E_p$ be the exceptional set in Lemma~\ref{six:scaled}
corresponding to the center $p$.
If $q\notin\mathcal E_p$ and $x$ belongs to the same class as $p$, then $s(x)/s(p)\le2$ and $\lambda(x)/\lambda(p)\le2$; from $\|J_jF(x)\|\le s(x)\lambda(x)^j$ we get
\[\frac{\|J_jF(x)\|}{s(p)\lambda(p)^j}\le 2^{j+1}.\]
Together with \eqref{six:compare} this gives $|P(q)|\le3$ and $\|J_jP(q)\|\le1+2^{j+1}$.

We now consider the two types of polynomials. Let $w_q=|v|^2/2+it$. For the quartic type, write $B=B_0+B_1+B_2$ for its homogeneous parts. After translation,
\[
 P\circ T_q=c_4(w_q+w+\bar v\cdot u)^2+(w_q+w+\bar v\cdot u)B(v+u)+C(v+u).
\]
We collect the terms that are linear in $u$ and of degree one in $w$. The first term contributes $2c_4w\bar v\cdot u$, the second contributes $w\,dB(v)[u]$, and the third contributes nothing. Hence the linear form in $u$ corresponding to the $wu$ term of $J_3P(q)$ is
\[B_1(u)+dB_2(v)[u]+2c_4\bar v\cdot u.\]
For the quadratic type, write $C=C_0+C_1+C_2$, extract the weight-one terms from $P\circ T_q=a(w_q+w+\bar v\cdot u)+C(v+u)$, and obtain $J_1P(q)$ as
\[C_1(u)+dC_2(v)[u]+a\bar v\cdot u.\]
In each case, the coefficient vector of the linear form in $u$ depends affinely on $v$ over $\mathbb R$. Its real-linear part has the form $Av+b\bar v$ with $|b|\ge\eta$. In the two cases, $b=2c_4$ and $b=a$, respectively, while the matrix $A$ is determined only by the coefficients of the quadratic polynomial $B_2$ or $C_2$, so its norm is uniformly bounded. To simplify notation, set
\[
 \rho=4r\lambda(p).
\]
Since $r=\kappa/L$ and $L\le\lambda(p)<2L$, we have
\[
 4\kappa\leq\rho<8\kappa.
\]
Write
\[
 \Omega_p=
 \left\{q\in B_\rho:
 p\,\delta_{1/\lambda(p)}q\in D_n(L,S_0)\right\},
 \qquad
 \Omega_p^*=\Omega_p\setminus\mathcal E_p.
\]
We first estimate the volume of $\Omega_p^*$.

By the estimate for real affine maps of $v$ above,
for every $(v,t)\in\Omega_p^*$ we have
\[
 |v|<10\kappa,\qquad
 |Av+b\bar v+d|\leq C_2,
\]
where $|b|\ge\eta$ and the norm of the matrix $A$ is uniformly bounded.
Let
\[
 V_p=\left\{v\in\mathbb C^5:
 |v|<10\kappa,\quad
 |Av+b\bar v+d|\leq C_2\right\}.
\]
By Lemma~\ref{six:rank},
\[
 |V_p|\leq C\kappa^5.
\]
For each fixed $v\in V_p$, let
\[
 I_v=\{t\in\mathbb R:(v,t)\in\Omega_p^*\}.
\]
Since $dq=dv\,dt$, Fubini's theorem gives
\[
 |\Omega_p^*|=\int_{V_p}|I_v|\,dv.
\]

When $k=4$, since
$\Omega_p^*\subset B_\rho\subset B_{10\kappa}$,
for every $t\in I_v$ we have
\[
 |t|<(10\kappa)^2=100\kappa^2.
\]
Hence $|I_v|\le200\kappa^2$, and therefore
\[
 |\Omega_p^*|
 \leq200\kappa^2|V_p|
 \leq C\kappa^7.
\]

When $k=2$, using
\[
 P(q)=a\left(\frac{|v|^2}{2}+it\right)+C(v),
 \qquad |a|\geq\eta,
\]
and $|P(q)|\le3$, we can further restrict
the range of $t$.
Indeed, fix $v$ and take any $t_1,t_2\in I_v$;
then
\begin{align*}
 |a||t_1-t_2|
 &=|P(v,t_1)-P(v,t_2)|\\
 &\leq |P(v,t_1)|+|P(v,t_2)|\\
 &\leq6.
\end{align*}
Hence
\[
 |I_v|\leq\operatorname{diam}(I_v)
 \leq\frac6{|a|}\leq\frac6\eta.
\]
Integrating over $v$ gives
\[
 |\Omega_p^*|
 \leq\frac6\eta|V_p|
 \leq C\kappa^5.
\]

We now estimate the contribution of the exceptional set.
By Lemma~\ref{six:scaled},
\[
 |\mathcal E_p|
 \leq\kappa^{-8}|B_{10\kappa}|.
\]
Since $\rho\ge4\kappa$,
using $|B_s|=s^{12}|B_1|$ gives
\begin{align*}
 \frac{|\mathcal E_p\cap B_\rho|}{|B_\rho|}
 &\leq\kappa^{-8}
 \frac{|B_{10\kappa}|}{|B_{4\kappa}|}\\
 &=\left(\frac{10}{4}\right)^{12}
 \kappa^{-8}.
\end{align*}

On the other hand, since left translation preserves measure,
under the change of variables $x=p\,\delta_{1/\lambda(p)}q$
we have $dx=\lambda(p)^{-12}dq$. Therefore
\begin{align*}
 |D_n(L,S_0)\cap pB_{4r}|
 &=\lambda(p)^{-12}|\Omega_p|,\\
 |B_{4r}|
 &=\lambda(p)^{-12}|B_\rho|.
\end{align*}
Combining $4\kappa\le\rho<8\kappa$, we obtain
\[
 |B_\rho|=\rho^{12}|B_1|
 \asymp\kappa^{12}.
\]
Hence
\begin{align*}
 \frac{|D_n(L,S_0)\cap pB_{4r}|}{|B_{4r}|}
 &=\frac{|\Omega_p|}{|B_\rho|}\\
 &\leq\frac{|\Omega_p^*|}{|B_\rho|}
 +\frac{|\mathcal E_p\cap B_\rho|}{|B_\rho|}.
\end{align*}
When $k=4$, the right-hand side is at most
\[
 C(\kappa^{7-12}+\kappa^{-8})
 \leq C'\kappa^{-5}.
\]
When $k=2$, the right-hand side is at most
\[
 C(\kappa^{5-12}+\kappa^{-8})
 \leq C'\kappa^{-7}.
\]
Taking $\beta_4=5$ and $\beta_2=7$, respectively,
gives \eqref{six:thin}.
\end{proof}
\begin{lem}\label{six:mass}
There exist $c_2,c_3>0$ such that every $P$ from Lemma~\ref{six:select} satisfies, for every $\kappa\ge1$,
\[
 |\{q\in B_\kappa:|P(q)|\ge c_2\kappa^k\}|\ge c_3|B_\kappa|.
\]
On $B_\kappa$ we also have $\|J_jP(q)\|\le C\kappa^{k-j}$ for $0\le j\le k$, $\|J_kP(q)\|\ge\eta$, and $J_jP(q)=0$ for $j>k$.
\end{lem}
\begin{proof}
Let $H=\kappa^{-k}P\circ\delta_\kappa$. Its coefficients have modulus at most one, and the coefficient of $w^{k/2}$ has modulus at least $\eta$. The restriction map to the boundary patch $B_1$ is injective. Indeed, if the $L^2$ norm of the restriction vanishes, continuity implies that the polynomial vanishes everywhere on $B_1$. Fix $|v|<1$; the polynomial in $w$ vanishes on the whole segment $|v|^2/2+it$ ($|t|<1$), so all its coefficients vanish. Since these coefficients are polynomials in $v$, the original polynomial is identically zero. The $L^2$ norm of the restriction thus defines a norm on the polynomial space. By equivalence of norms in finite dimensions, there exist $m_0,M_0>0$ such that
\[
 m_0\le |B_1|^{-1}\int_{B_1}|H|^2\,dq,\qquad \sup_{B_1}|H|\le M_0.
\]
Take $c_2=\sqrt{m_0/2}$. Let $V=\{q\in B_1:|H(q)|\ge c_2\}$. Splitting the integral into the parts over $V$ and its complement gives
\[
 m_0\le c_2^2+M_0^2\frac{|V|}{|B_1|}=\frac{m_0}{2}+M_0^2\frac{|V|}{|B_1|}.
\]
Rearranging the inequality above gives
\[
 \frac{|V|}{|B_1|}
 \geq\frac{m_0}{2M_0^2}.
\]
Set $c_3=m_0/(2M_0^2)>0$.
Make the change of variables $q=\delta_\kappa q'$.
Since $\delta_\kappa B_1=B_\kappa$ and
\[
 H(q')=\kappa^{-k}P(\delta_\kappa q')
       =\kappa^{-k}P(q),
\]
we have
\[
 \delta_\kappa V
 =\{q\in B_\kappa:|P(q)|\geq c_2\kappa^k\}.
\]
Using the fact that the Jacobian of the dilation $\delta_\kappa$
is $\kappa^{12}$, we obtain
\begin{align*}
 &|\{q\in B_\kappa:|P(q)|\geq c_2\kappa^k\}|\\
 &\qquad=\kappa^{12}|V|\\
 &\qquad\geq c_3\kappa^{12}|B_1|\\
 &\qquad=c_3|B_\kappa|.
\end{align*}
This proves the first inequality.

We next estimate the weighted Taylor coefficients of $P$ of each order.
Take any $q\in B_\kappa$ and set
$q'=\delta_{1/\kappa}q\in B_1$.
By the relation between dilations and translations
\[
 \delta_\kappa\circ T_{q'}
 =T_{\delta_\kappa q'}\circ\delta_\kappa,
\]
we have
\begin{align*}
 H\circ T_{q'}
 &=\kappa^{-k}P\circ\delta_\kappa\circ T_{q'}\\
 &=\kappa^{-k}P\circ T_{\delta_\kappa q'}
   \circ\delta_\kappa.
\end{align*}
Note that for any monomial satisfying $|\alpha|+2\ell=j$,
we have
\[
 (\kappa u)^\alpha(\kappa^2w)^\ell
 =\kappa^j u^\alpha w^\ell.
\]
Therefore
\[
 H\circ T_{q'}
 =\sum_{j=0}^k
 \kappa^{j-k}J_jP(\delta_\kappa q').
\]
Comparing the homogeneous parts of weighted degree $j$ on both sides gives
\[
 J_jH(q')
 =\kappa^{j-k}J_jP(\delta_\kappa q'),
\]
that is,
\[
 J_jP(q)=\kappa^{k-j}J_jH(q').
\]

The polynomial $H$ has weighted degree at most four, and each coefficient has modulus at most one. For $q'= (v',t')\in B_1$, we have
\[
 |v'|\leq1,\qquad
 |w_{q'}|
 =\left|\frac{|v'|^2}{2}+it'\right|
 \leq\frac32.
\]
It follows that substituting
\[
 T_{q'}(u,w)
 =(v'+u,w_{q'}+w+\overline{v'}\cdot u)
\]
into $H$ gives a polynomial whose coefficients are uniformly bounded for $q'\in B_1$. Hence
\[
 \sup_{q'\in B_1}\|J_jH(q')\|\leq C,
 \qquad 0\leq j\leq k,
\]
and hence
\[
 \|J_jP(q)\|
 =\kappa^{k-j}\|J_jH(q')\|
 \leq C\kappa^{k-j},
 \qquad 0\leq j\leq k.
\]

Finally we prove the lower bound for the highest-order coefficient.
Let $P_k$ be the weighted homogeneous part of $P$ of degree $k$.
For any monomial $u^\alpha w^\ell$,
after translation by $T_q$ it becomes
\[
 (v+u)^\alpha
 (w_q+w+\bar v\cdot u)^\ell,
 \qquad w_q=\frac{|v|^2}{2}+it.
\]
Since $v,w_q$ have weight zero,
$\bar v\cdot u$ has weight one, and $w$ has weight two,
after expanding the product above, the weighted degree is at most
$|\alpha|+2\ell$, and the part of weighted degree equal to
$|\alpha|+2\ell$ is precisely
$u^\alpha w^\ell$.
Hence translation does not change the highest weighted homogeneous part of a polynomial,
namely
\[
 J_kP(q)=P_k.
\]
By Lemma~\ref{six:select}, the coefficient of $w^{k/2}$ in $P_k$
has modulus at least $\eta$, hence
\[
 \|J_kP(q)\|=\|P_k\|\geq\eta.
\]
Since translation does not increase the weighted degree of a polynomial,
for every $j>k$ we have
\[
 J_jP(q)=0.
\]
\end{proof}
\begin{lem}\label{six:targetlem}
For each $p\in D_n(L,S_0)$ there exists a measurable set $T_p^*\subset pB_r$ of volume at least $c_4'|B_r|$, where $c_4'>0$ is independent of $\kappa,n,L,S_0$. Every $x\in T_p^*$ satisfies
\begin{equation}\label{six:target}
 s(x)\asymp S_0\kappa^k,\qquad \lambda(x)\asymp L/\kappa,\qquad E(x)\asymp S_0^2 L^{10}\kappa^{2k-10}.
\end{equation}
\end{lem}
\begin{proof}
Fix $p\in D_n(L,S_0)$ and take the corresponding comparison polynomial $P$.
Write
\[
 \mathcal V_p=
 \{q\in B_\kappa:|P(q)|\geq c_2\kappa^k\}.
\]
By Lemma~\ref{six:mass},
\[
 |\mathcal V_p|\geq c_3|B_\kappa|.
\]
Let $\mathcal E_p$ be the exceptional set in Lemma~\ref{six:scaled}
corresponding to the center $p$, and set
\[
 \mathcal W_p=\mathcal V_p\setminus\mathcal E_p.
\]
Since
\begin{align*}
 |\mathcal E_p|
 &\leq\kappa^{-8}|B_{10\kappa}|\\
 &=10^{12}\kappa^{-8}|B_\kappa|,
\end{align*}
we have
\begin{align*}
 |\mathcal W_p|
 &\geq|\mathcal V_p|-|\mathcal E_p|\\
 &\geq(c_3-10^{12}\kappa^{-8})|B_\kappa|.
\end{align*}
Take $\kappa$ sufficiently large so that
$10^{12}\kappa^{-8}\le c_3/2$; then
\[
 |\mathcal W_p|\geq\frac{c_3}{2}|B_\kappa|.
\]
Set
\[
 T_p^*=
 \left\{p\,\delta_{1/\lambda(p)}q:
 q\in\mathcal W_p\right\}.
\]
Since $\kappa/\lambda(p)\in[r/2,r]$, this image is contained in $pB_r$ and has proportion at least $2^{-13}c_3$.

Let $b_*=\min(1,\eta/2)$. For $x=p\,\delta_{1/\lambda(p)}q\in T_p^*$, the zero-order case of \eqref{six:compare} gives
\[
 c_2\kappa^k-b_*\kappa^{-4}\le \frac{s(x)}{s(p)}\le C\kappa^k+b_*\kappa^{-4}.
\]
The left-hand side is at least $c_2\kappa^k/2$ for sufficiently large $\kappa$, so $s(x)\asymp s(p)\kappa^k$. For $1\le j\le4$, Lemma~\ref{six:mass} again gives
\begin{align*}
 \|J_jF(x)\|&\le s(p)\lambda(p)^j\big(\|J_jP(q)\|+b_*\kappa^{-4}\big)\le C S_0L^j\kappa^{k-j},\\
 \|J_kF(x)\|&\ge s(p)\lambda(p)^k(\eta-b_*\kappa^{-4})\ge (\eta/2)S_0L^k.
\end{align*}
When $k=2$ and $j\in\{3,4\}$, we have $J_jP(q)=0$ because $P$ has weighted degree two. Moreover, $\kappa^{-4}\leq\kappa^{k-j}$, so the same upper bound holds in these cases. Dividing both estimates by $s(x)$, we obtain
\[
 \frac{\|J_jF(x)\|}{s(x)}\lesssim (L/\kappa)^j,\qquad
 \frac{\|J_kF(x)\|}{s(x)}\gtrsim (L/\kappa)^k.
\]
The second estimate follows from $\|J_kP(q)\|\ge\eta$ and the error bound $\eta/2$. Take the $j$-th root in the upper bound and the $k$-th root in the lower bound. Since $L/\kappa\ge1$ for all sufficiently large $n$, the upper bound also controls the constant term in the maximum defining $\lambda(x)$. Thus $\lambda(x)\asymp L/\kappa$, and consequently
\[E(x)=s(x)^2\lambda(x)^{10}\asymp (S_0\kappa^k)^2(L/\kappa)^{10}=S_0^2L^{10}\kappa^{2k-10}.\]
\end{proof}
\begin{lem}\label{six:cover}
Fix a chart and dyadic parameters $L,S_0\in2^{\mathbb Z}$ such that
\[
 D_n(L,S_0)\neq\varnothing.
\]
Set $r=\kappa/L$. Then there exist finitely many centers
\[
 p_1,\ldots,p_N\in D_n(L,S_0),
\]
such that
\[
 p_iB_r\cap p_jB_r=\varnothing,
 \qquad i\neq j,
\]
and
\[
 D_n(L,S_0)\subset
 \bigcup_{i=1}^N p_iB_{4r}.
\]
For each $k\in\{2,4\}$, there exists a constant $N_0$ independent of $\kappa$ and $n$ with the following property. For every sufficiently large $\kappa$ and all sufficiently large $n$ (depending on $\kappa$), each point belongs to at most $N_0$ of the sets $T_p^*$ associated with the selected centers across all nonempty classes in this chart.
\end{lem}
\begin{proof}
Fix any nonempty class $D_n(L,S_0)$
and let $r=\kappa/L$.
Consider the family of balls centered at points of this class with radius $r$:
\[
 \mathcal B=\{pB_r:p\in D_n(L,S_0)\}.
\]
Choose from it a maximal pairwise disjoint subfamily
\[
 \{p_iB_r\}_{i=1}^N,
 \qquad p_i\in D_n(L,S_0).
\]
By maximality, for every $p\in D_n(L,S_0)$
there exists some $1\le i\le N$ such that
\[
 pB_r\cap p_iB_r\neq\varnothing.
\]
Otherwise $pB_r$ could be added to the subfamily,
contradicting maximality.
Since all centers lie in the compact set $K$ and the radius $r$ is fixed,
these balls are all contained in the compact set $K\overline{B_r}$.
Since left translation preserves measure, each ball has volume
$r^{12}|B_1|>0$. By pairwise disjointness,
\[
 N r^{12}|B_1|
 =\left|\bigcup_{i=1}^N p_iB_r\right|
 \leq |K\overline{B_r}|<\infty.
\]
Hence the number of selected balls is finite. If $x$ is any point in the same class, maximality implies that $xB_r$ intersects some selected $pB_r$. Thus there exist $q_1,q_2\in B_r$ with $xq_2=pq_1$, that is, $x=pq_1q_2^{-1}$.

We now use the Heisenberg group multiplication to prove
\[
 B_rB_r^{-1}\subset B_{4r}.
\]
Take any $q_1=(v_1,t_1),q_2=(v_2,t_2)\in B_r$.
Then
\[
 |v_i|<r,\qquad |t_i|<r^2,\qquad i=1,2.
\]
By the multiplication law of the Heisenberg group and
$q_2^{-1}=(-v_2,-t_2)$, we have
\[
 q_1q_2^{-1}
 =\bigl(v_1-v_2,\,
 t_1-t_2-\operatorname{Im}(\bar v_1\cdot v_2)\bigr).
\]
For the horizontal part, the triangle inequality gives
\[
 |v_1-v_2|\leq |v_1|+|v_2|<2r.
\]
For the central part, the triangle inequality and the
Cauchy--Schwarz inequality give
\begin{align*}
 &|t_1-t_2-\operatorname{Im}(\bar v_1\cdot v_2)|\\
 &\qquad\leq |t_1|+|t_2|
       +|\bar v_1\cdot v_2|\\
 &\qquad\leq |t_1|+|t_2|+|v_1||v_2|\\
 &\qquad<r^2+r^2+r^2=3r^2.
\end{align*}
Since $2r<4r$ and $3r^2<(4r)^2$,
we have $q_1q_2^{-1}\in B_{4r}$.
Since $q_1$ and $q_2$ were arbitrary points of $B_r$, we conclude that
\[
 B_rB_r^{-1}\subset B_{4r}.
\]

Now take any $x\in D_n(L,S_0)$.
By maximality of the selected pairwise disjoint family $\{p_iB_r\}_{i=1}^N$,
there exists some $1\le i\le N$
such that
\[
 xB_r\cap p_iB_r\neq\varnothing.
\]
Otherwise, we could add $xB_r$ to the selected subfamily, contradicting maximality.
Thus there exist $q_1,q_2\in B_r$ such that
\[
 p_iq_1=xq_2.
\]
Multiplying both sides on the right by $q_2^{-1}$ gives
\[
 x=p_iq_1q_2^{-1}
 \in p_iB_rB_r^{-1}
 \subset p_iB_{4r}.
\]
Since $x$ was arbitrary, we obtain
\[
 D_n(L,S_0)\subset
 \bigcup_{i=1}^N p_iB_{4r}.
\]
We now consider the target sets belonging to different classes. By Lemma~\ref{six:targetlem}, if $x\in T_p^*$, then
\[
 L\asymp \kappa\lambda(x),\qquad S_0\asymp \kappa^{-k}s(x).
\]
The comparison constants are independent of $\kappa$, and $L,S_0$ are powers of two. For instance, if $c\kappa\lambda(x)\le L\le C\kappa\lambda(x)$, then the interval of admissible base-two logarithms has length $\log_2(C/c)$ and contains the integer $\log_2L$. It contains at most $1+\lfloor\log_2(C/c)\rfloor$ integers. Applying the same argument to $S_0$ shows that for each fixed $x$,
there are only finitely many corresponding parameter pairs $(L,S_0)$,
and their number has a uniform upper bound independent of $x,\kappa,n$.

On the other hand, for each fixed parameter pair $(L,S_0)$,
since the selected balls $pB_r$ within the same class are pairwise disjoint,
and $T_p^*\subset pB_r$, there is at most
one selected center $p$ such that $x\in T_p^*$.
Therefore, the selected centers in all classes within one chart correspond to
sets $T_p^*$ whose overlap multiplicity has a bound independent
of $\kappa,n$.
\end{proof}
\begin{lem}\label{six:energy}
Suppose $F$ is holomorphic and zero-free in a neighborhood of the closed unit ball $\overline{\mathbb B_6}$. Then
\begin{equation}\label{six:goal}
 A(F):=\sum_{\rm charts}\int_K E\,dp\lesssim\|F\|_{H_6^2}^2.
\end{equation}
\end{lem}
\begin{proof}
Suppose that \eqref{six:goal} fails. Choose a sequence satisfying \eqref{six:contradiction}, pass to the subsequence in Lemma~\ref{six:select}, and fix $k,\eta,\delta$. For each center
$p\in D_n(L,S_0)$ selected in Lemma~\ref{six:cover}, first estimate
the integral of $E$ over $D_n(L,S_0)\cap pB_{4r}$.
For every $p'\in D_n(L,S_0)$, we have
\[
 S_0\leq s(p')<2S_0,\qquad
 L\leq\lambda(p')<2L,
\]
and hence
\[
 E(p')=s(p')^2\lambda(p')^{10}
 \leq(2S_0)^2(2L)^{10}
 =2^{12}S_0^2L^{10}.
\]
By \eqref{six:thin} and
$|B_{4r}|=4^{12}|B_r|$, we obtain
\begin{align*}
 &\int_{D_n(L,S_0)\cap pB_{4r}}E(p')\,dp'\\
 &\qquad\leq 2^{12}S_0^2L^{10}
 |D_n(L,S_0)\cap pB_{4r}|\\
 &\qquad\leq C S_0^2L^{10}
 \kappa^{-\beta_k}|B_{4r}|\\
 &\qquad\leq C' S_0^2L^{10}
 \kappa^{-\beta_k}|B_r|.
\end{align*}

On the other hand, by \eqref{six:target},
for every $p'\in T_p^*$ we have
\begin{align*}
 E(p')
 &=s(p')^2\lambda(p')^{10}\\
 &\geq c(S_0\kappa^k)^2
 \left(\frac{L}{\kappa}\right)^{10}\\
 &=cS_0^2L^{10}\kappa^{2k-10}.
\end{align*}
Combining this with $|T_p^*|\ge c_4'|B_r|$ gives
\begin{align*}
 \int_{T_p^*}E(p')\,dp'
 &\geq cS_0^2L^{10}
 \kappa^{2k-10}|T_p^*|\\
 &\geq c_5S_0^2L^{10}
 \kappa^{2k-10}|B_r|,
\end{align*}
where $c_5=cc_4'>0$.
Hence
\[
 S_0^2L^{10}|B_r|
 \leq\frac{1}{c_5}\kappa^{10-2k}
 \int_{T_p^*}E(p')\,dp'.
\]
Substituting this into the preceding upper bound for the integral gives
\begin{align*}
 &\int_{D_n(L,S_0)\cap pB_{4r}}E(p')\,dp'\\
 &\qquad\leq C\kappa^{-\beta_k}
 \bigl(S_0^2L^{10}|B_r|\bigr)\\
 &\qquad\leq C\kappa^{10-2k-\beta_k}
 \int_{T_p^*}E(p')\,dp'.
\end{align*}
The table records the powers that remain after cancellation of common factors. We suppress fixed multiplicative constants.
\begin{center}
\begin{tabular}{cccc}\hline
Type & Upper bound within the class & Target energy lower bound & Ratio \\\hline
$k=2$ & $\kappa^{-7}$ & $\kappa^{-6}$ & $\kappa^{-1}$\\
$k=4$ & $\kappa^{-5}$ & $\kappa^{-2}$ & $\kappa^{-3}$\\\hline
\end{tabular}
\end{center}
Fix a chart and denote by $\mathcal P(L,S_0)$
the set of centers selected in Lemma~\ref{six:cover} from the nonempty class $D_n(L,S_0)$.

By the covering property of that lemma,
\[
 D_n(L,S_0)\subset
 \bigcup_{p\in\mathcal P(L,S_0)}pB_{4r}.
\]
Since $E\ge0$, combining with the preceding integral estimate gives
\begin{align*}
 &\int_{D_n(L,S_0)}E\,dp'\\
 &\quad\leq
 \sum_{p\in\mathcal P(L,S_0)}
 \int_{D_n(L,S_0)\cap pB_{4r}}E\,dp'\\
 &\quad\leq C\kappa^{10-2k-\beta_k}
 \sum_{p\in\mathcal P(L,S_0)}
 \int_{T_p^*}E\,dp'.
\end{align*}

Since the dyadic intervals $[2^m,2^{m+1})$,
$m\in\mathbb Z$, are pairwise disjoint and cover $(0,+\infty)$,
the classes $D_n(L,S_0)$ are pairwise disjoint, and
\[
 D_n\cap K
 =\bigsqcup_{L,S_0\in2^{\mathbb Z}}D_n(L,S_0).
\]
Therefore, summing over all nonempty classes gives
\begin{align*}
 &\int_{D_n\cap K}E\,dp'\\
 &\quad=\sum_{L,S_0}
 \int_{D_n(L,S_0)}E\,dp'\\
 &\quad\leq C\kappa^{10-2k-\beta_k}
 \sum_{L,S_0}
 \sum_{p\in\mathcal P(L,S_0)}
 \int_{T_p^*}E\,dp'.
\end{align*}

On the other hand, by the finite overlap property of Lemma~\ref{six:cover},
there exists a constant $N_0$ independent of $\kappa,n$
such that for every $p'$ we have
\[
 \sum_{L,S_0}
 \sum_{p\in\mathcal P(L,S_0)}
 \mathbf 1_{T_p^*}(p')\leq N_0.
\]
Since also $T_p^*\subset K'$,
Tonelli's theorem lets us exchange summation and integration, yielding
\begin{align*}
 &\sum_{L,S_0}
 \sum_{p\in\mathcal P(L,S_0)}
 \int_{T_p^*}E(p')\,dp'\\
 &\quad=\int_{K'}E(p')
 \left(
 \sum_{L,S_0}
 \sum_{p\in\mathcal P(L,S_0)}
 \mathbf 1_{T_p^*}(p')
 \right)dp'\\
 &\quad\leq N_0\int_{K'}E(p')\,dp'.
\end{align*}
Thus
\[
 \int_{D_n\cap K}E\,dp'
 \leq C'\kappa^{10-2k-\beta_k}
 \int_{K'}E\,dp'.
\]

Finally, sum over all charts.
By the definition of the probability measure $\mu_n$,
\[
 d\mu_n=\frac{E\,dp'}{A(F_n)},
\]
hence
\[
 \mu_n(D_n)A(F_n)
 =\sum_{\rm charts}
 \int_{D_n\cap K}E\,dp'.
\]
Combining $\mu_n(D_n)\ge\delta$ and
\eqref{six:charts}, we obtain
\begin{align*}
 \delta A(F_n)
 &\leq\mu_n(D_n)A(F_n)\\
 &=\sum_{\rm charts}
 \int_{D_n\cap K}E\,dp'\\
 &\leq C'\kappa^{10-2k-\beta_k}
 \sum_{\rm charts}\int_{K'}E\,dp'\\
 &\leq C''\kappa^{10-2k-\beta_k}A(F_n).
\end{align*}
Since $A(F_n)>0$, dividing both sides by $A(F_n)$ gives
\[
 \delta\leq C''\kappa^{10-2k-\beta_k}.
\]

When $k=4$, $\beta_4=5$, hence
\[
 10-2k-\beta_k=10-8-5=-3.
\]
When $k=2$, $\beta_2=7$, hence
\[
 10-2k-\beta_k=10-4-7=-1.
\]
Therefore, since $\kappa\ge1$, in both cases
\[
 \delta\leq\frac{C''}{\kappa}.
\]

Note that throughout the summations over charts and classes above
the same magnification factor $\kappa$ is used,
and although the constant $C''$ may depend on the previously chosen $\eta$,
it is independent of $\kappa,n$.
Hence, first fix $\kappa$ sufficiently large so that
\[
 \frac{C''}{\kappa}<\frac{\delta}{2},
\]
and then take $n$ sufficiently large so that all the estimates above hold simultaneously.
We then obtain
\[
 \delta\leq\frac{C''}{\kappa}
 <\frac{\delta}{2},
\]
a contradiction. Thus the assumption is false, which proves
\eqref{six:goal}.
\end{proof}
\begin{lem}\label{six:inverse}
If $|F|\ge c>0$, then for $1\le j\le5$ we have
\[\|J_j(1/F)\|\le C c^{-2}\big(\|J_j F\|+s\lambda^j\big).\] Also, for any $p\in K$, since
$s(p)=|F(p)|\ge c>0$, we have
\[
 \left|\frac1{F(p)}\right|
 \leq c^{-2}s(p).
\]
Furthermore, for $E(p)=s(p)^2\lambda(p)^{10}$ we have
\begin{align*}
 \left|\frac1{F(p)}\right|^2
  \leq  c^{-4}E(p).
\end{align*}\end{lem}
\begin{proof}

Fix $p\in K$ and set
\[
 Z=F\circ T_p-F(p).
\]
By the definition of the weighted Taylor expansion,
\[
 F\circ T_p
 =F(p)+\sum_{i=1}^{\infty}J_iF(p),
\]
hence
\[
 Z=\sum_{i=1}^{\infty}J_iF(p).
\]
Since $F(p)\ne0$ and $Z(0,0)=0$,
in a sufficiently small neighborhood of the origin we have
$|Z/F(p)|<1$.
Using the geometric series expansion gives
\begin{align*}
 \left(\frac1F\right)\circ T_p
 &=\frac1{F(p)+Z}\\
 &=\frac1{F(p)}
 \left(1+\frac{Z}{F(p)}\right)^{-1}\\
 &=\sum_{l=0}^{\infty}
 \frac{(-1)^l}{F(p)^{l+1}}Z^l.
\end{align*}

Denote by $[Z^l]_j$ the homogeneous part of $Z^l$ of weighted degree $j$.
Since
\begin{align*}
 Z^l
 &=\left(\sum_{i=1}^{\infty}J_iF(p)\right)^l\\
 &=\sum_{i_1,\ldots,i_l\geq1}
 J_{i_1}F(p)\cdots J_{i_l}F(p),
\end{align*}
and $J_{i_\nu}F(p)$ is homogeneous of weighted degree $i_\nu$,
the product
\[
 J_{i_1}F(p)\cdots J_{i_l}F(p)
\]
is homogeneous of weighted degree $i_1+\cdots+i_l$.
Therefore
\[
 [Z^l]_j=
 \sum_{\substack{i_1+\cdots+i_l=j\\
 i_1,\ldots,i_l\geq1}}
 J_{i_1}F(p)\cdots J_{i_l}F(p).
\]
Here the sum runs over all ordered tuples of positive integers satisfying the conditions above.
Since $i_1+\cdots+i_l\ge l$,
we have $[Z^l]_j=0$ for $l>j$.
Thus, for $1\le j\le5$,
taking the weighted homogeneous part of degree $j$ on both sides of the geometric series expansion
gives
\begin{align*}
 J_j(1/F)(p)
 &=\sum_{l=1}^{j}
 \frac{(-1)^l}{F(p)^{l+1}}[Z^l]_j\\
 &=\sum_{l=1}^{j}
 \frac{(-1)^l}{F(p)^{l+1}}
 \sum_{\substack{i_1+\cdots+i_l=j\\
 i_1,\ldots,i_l\geq1}}
 \prod_{\nu=1}^{l}J_{i_\nu}F(p).
\end{align*}
Here $Z$ has no constant term and the lowest weighted degree of $Z^l$ is $l$, so only terms up to $l=j$ need be summed. When $l=1$, the resulting term is $-J_jF(p)/F(p)^2$, whose norm is at most $c^{-2}\|J_jF(p)\|$.
For terms with $l\ge2$ positive-order factors, each order is at most four and their sum is $j$, so $1\le i_\nu\le j-l+1\le4$. By definition of $\lambda$, $\|J_{i_\nu}F(p)\|\le s\lambda^{i_\nu}$.
Recall the definition of the polynomial norm: if
\[
 P(u,w)=\sum_{\alpha,m}a_{\alpha,m}u^\alpha w^m,
\]
then
\[
 \|P\|=\max_{\alpha,m}|a_{\alpha,m}|.
\]
Multiplying the polynomials
$J_{i_1}F(p),\ldots,J_{i_l}F(p)$
and collecting like terms, each coefficient of the resulting polynomial
is a sum of products of the corresponding coefficients of the factors.
Since the number of variables is fixed, and
\[
 i_1+\cdots+i_l=j\leq5,\qquad i_\nu\geq1,
\]
the number of summands in each coefficient has a uniform upper bound.
By the triangle inequality,
\[
 \|J_{i_1}F(p)\cdots J_{i_l}F(p)\|
 \leq C\prod_{\nu=1}^l\|J_{i_\nu}F(p)\|,
\]
where $C$ depends only on the dimension and the highest weighted degree.
Hence, by the definition of $\lambda$,
\begin{align*}
 \frac{\|J_{i_1}F(p)\cdots J_{i_l}F(p)\|}
 {s^{l+1}}
 &\leq C\frac{\prod_{\nu=1}^l
 \|J_{i_\nu}F(p)\|}{s^{l+1}}\\
 &\leq C\frac{s^l\lambda^{i_1+\cdots+i_l}}
 {s^{l+1}}\\
 &=C\frac{\lambda^j}{s}\\
 &\leq Cc^{-2}s\lambda^j.
\end{align*}
For fixed $j,l$, the number of ordered tuples of positive integers satisfying
\[
 i_1+\cdots+i_l=j,\qquad i_1,\ldots,i_l\geq1
\]
is
$\binom{j-1}{l-1}$.
Since $1\le j\le5$,
\[
 \sum_{l=2}^{j}\binom{j-1}{l-1}
 =2^{j-1}-1\leq15.
\]
Therefore, combining the estimates for $l=1$ and $l\ge2$,
the triangle inequality gives
\begin{align*}
 \|J_j(1/F)(p)\|
 &\leq\frac{\|J_jF(p)\|}{s^2}\\
 &\quad+\sum_{l=2}^{j}
 \sum_{\substack{i_1+\cdots+i_l=j\\
 i_1,\ldots,i_l\geq1}}
 \frac{\|J_{i_1}F(p)\cdots J_{i_l}F(p)\|}
 {s^{l+1}}\\
 &\leq c^{-2}\|J_jF(p)\|
 +C_0c^{-2}s\lambda^j
 \sum_{l=2}^{j}\binom{j-1}{l-1}\\
 &\leq c^{-2}\|J_jF(p)\|
 +15C_0c^{-2}s\lambda^j\\
 &\leq Cc^{-2}
 \bigl(\|J_jF(p)\|+s\lambda^j\bigr).
\end{align*}
Here $C$ is independent of $F$, $p$, and $c$.
\end{proof}
\begin{thm}\label{positive-six}
If $f\in H_6^2(\mathbb B_6)$ and $|f|\ge c>0$ for some $c>0$, then $1/f\in H_6^2(\mathbb B_6)$, and
\[\|1/f\|_{H_6^2}\le C c^{-2}\|f\|_{H_6^2}.\]
\end{thm}
\begin{proof}
Fix $0<a<1$ and set $F(z)=f(az)$. Then $F$ is holomorphic and zero-free in a neighborhood of the closed ball and $|F|\ge c$. First square the estimates of Lemma~\ref{six:inverse} for each order; using $(a_1+a_2)^2\le2a_1^2+2a_2^2$ and $\lambda^{2j}\le\lambda^{10}$, we get
\[
 \sum_{j=0}^5\|J_j(1/F)\|^2\le Cc^{-4}\left(\sum_{j=0}^5\|J_jF\|^2+s^2\lambda^{10}\right).
\]
Integrating over each $K$, summing over the charts, and applying Lemmas~\ref{six:normlem} and~\ref{six:energy}, we obtain
\[
 \|1/F\|_{H_6^2}^2\lesssim c^{-4}\big(\|F\|_{H_6^2}^2+A(F)\big)
 \lesssim c^{-4}\|f\|_{H_6^2}^2.
\]
Indeed, since $F(z)=f(az)$ and $f^{[m]}$ is homogeneous of degree $m$,
\[
 F^{[m]}(z)=f^{[m]}(az)=a^m f^{[m]}(z).
\]
By \eqref{norm} and $0<a<1$, termwise comparison gives
\begin{align*}
 \|F\|_{H_6^2}^2
 &=\sum_{m\ge0}\binom{m+5}{5}a^{2m}\|f^{[m]}\|_{L^2(\sigma_6)}^2\\
 &\leq\sum_{m\ge0}\binom{m+5}{5}\|f^{[m]}\|_{L^2(\sigma_6)}^2
 =\|f\|_{H_6^2}^2.
\end{align*}
Thus the estimate above for $\|1/F\|_{H_6^2}^2$ is independent of $a$.
Since $1/F(z)=(1/f)(az)$, letting $g=1/f$ and using \eqref{norm} gives
\[
 \sum_{m\ge0}\binom{m+5}{5}a^{2m}\|g^{[m]}\|_{L^2(\sigma_6)}^2\le Cc^{-4}\|f\|_{H_6^2}^2.
\]
As $a\to1$, the nonnegative terms on the left increase to their limits. Monotone convergence gives $g\in H_6^2$. Taking square roots completes the proof.
\end{proof}

\section{A counterexample in dimension seven}\label{sec:seven}

Aleman et al.\ used the quadratic form $Q(y)=\sum_{j=1}^{d-1}y_j^2$ in an embedding arising in their study of cyclicity \cite[Lemma~4.5]{APRSS}. Applied to monomials, their lemma gives the order of growth of $\|Q^k\|_{H_{d-1}^2}^2$. Our construction also involves a factor depending on the first coordinate $x$. We therefore compute the norm of $P_n(y)h(x)$ and derive an exact formula for the norm of $Q^k$.
\begin{lem}\label{lem:transverse}
Let $d\ge2$, $z=(x,y)\in\mathbb B_d$, where $x\in\mathbb D$, $y\in\mathbb C^{d-1}$. If $P_n(y)$ is a homogeneous polynomial of degree $n$, $n\ge1$, and $h$ is holomorphic on $\mathbb D$, then
\begin{equation}\label{eq:transverse}
 \|P_nh\|_{H_d^2}^2=n\|P_n\|_{H_{d-1}^2}^2\int_\D |h(x)|^2(1-|x|^2)^{n-1}\frac{dA(x)}{\pi}.
\end{equation}
In particular, let $Q(y)=\sum_{j=1}^{d-1}y_j^2$; then
\begin{equation}\label{eq:qpower}
 \|Q^k\|_{H_{d-1}^2}^2=\frac{((d-1)/2)_k}{(1/2)_k}\asymp k^{(d-2)/2}\qquad(k\ge1).
\end{equation}
\end{lem}
\begin{proof}
Write $h(x)=\sum_{m\ge0}b_mx^m$. By \eqref{norm}, when $|\alpha|=n$, the ratio of the squared monomial norms of $x^my^\alpha$ and $y^\alpha$ is $m!n!/(m+n)!$. Hence
\[
 \|P_nh\|_{H_d^2}^2=\|P_n\|_{H_{d-1}^2}^2\sum_{m\ge0}|b_m|^2\frac{m!n!}{(m+n)!}.
\]
Applying Parseval's identity to the power series of $h$ on each circle and using $n\int_0^1 t^m(1-t)^{n-1}dt=m!n!/(m+n)!$ yields \eqref{eq:transverse}. Since all terms in the resulting sum are nonnegative, the identity holds even when both sides are infinite. Expanding $Q^k$ gives
\[
 \|Q^k\|_{H_{d-1}^2}^2=\frac{(k!)^2}{(2k)!}\sum_{|\beta|=k}\prod_{j=1}^{d-1}\binom{2\beta_j}{\beta_j}.
\]
By the generating function identity $\sum_{m\ge0}\binom{2m}{m}t^m=(1-4t)^{-1/2}$, the sum is the coefficient of degree $k$ in $(1-4t)^{-(d-1)/2}$, namely $4^k((d-1)/2)_k/k!$. Now $(2k)!=4^kk!(1/2)_k$ and the asymptotics of ratios of gamma functions give \eqref{eq:qpower}.
\end{proof}
\begin{thm}\label{thm:seven}
There exists $f\in H_7^2$ such that $|f|\ge1/\sqrt2$ on $\mathbb B_7$ but $1/f\notin H_7^2$.
\end{thm}
\begin{proof}
Let $z=(x,y)\in\mathbb B_7$, where $x=z_1$ and $y=(z_2,\ldots,z_7)$. Set
\[
 w=1-x,\qquad Q(y)=\sum_{j=2}^7 z_j^2,\qquad
 L(w)=\log(C/w),\qquad u(w)=w^{1/2}L(w)^{3/5},
\]
where $C=2e^2$, and the logarithm and fractional powers take principal branches. Put
\[
 a_k=\frac{1}{k^2(\log k)^{3/5}}\quad(k\ge2),\qquad
 P(\zeta)=\sum_{k=2}^\infty a_k(1-\zeta^k)\quad(\zeta\in\D).
\]
Define
\begin{equation}\label{eq:seven-f}
 f(x,y)=1+\frac{1}{u(w)}P\!\left(\frac{Q(y)}{2w}\right)
\end{equation}
Then $f\in H_7^2$, $|f|\ge1/\sqrt2$, and $1/f\notin H_7^2$.
We begin with a norm formula that will also be used in the remark following the proof. Write $(b)_k=\Gamma(b+k)/\Gamma(b)$ and let $dA$ denote planar Lebesgue measure.

From $|Q(y)|\le|y|^2<1-|x|^2<2|w|$ we see that $Q(y)/(2w)\in\mathbb D$. The series $P$ converges absolutely and uniformly on the closed disc, and $\operatorname{Re}P>0$ on the open disc. Write
\[
 w=\rho e^{i\theta},\qquad \ell=\log(C/\rho),\qquad
 s=\cos\theta-\rho/2.
\]
Then $0<\rho<2$, $|\theta|<\pi/2$, $s>0$, $L(w)=\ell-i\theta$ and $\ell\ge2$. Since $|\arctan(\theta/\ell)|\le|\theta|/2$, we have
\[
 |\arg u(w)|=\left|\frac{\theta}{2}-\frac35\arctan(\theta/\ell)\right|
 \le\frac{|\theta|}{2}<\frac\pi4.
\]
Hence $f$ is holomorphic in the ball, and $|f|\ge\operatorname{Re}u/|u|\ge1/\sqrt2$.

Let $H(x,y)=\sum_{k\ge0}b_k(x)(Q(y)/(2w))^k$, where the $b_k$ are holomorphic and the series converges locally uniformly in the ball. Set $\Omega=\{(\rho,\theta):|\theta|<\pi/2,\ 0<\rho<2\cos\theta\}$. In Lemma~\ref{lem:transverse} take $d=7$, $n=2k$, $P_{2k}=Q^k$ and $h(x)=b_k(x)/(2w)^k$; then for $k\ge1$ we have
\begin{align*}
 \left\|b_k(x)\left(\frac{Q(y)}{2w}\right)^k\right\|_{H_7^2}^2
 &=\frac{2k}{\pi}\frac{(3)_k}{(1/2)_k}
 \int_\D |b_k(x)|^2\left(\frac{1-|x|^2}{2|w|}\right)^{2k}\frac{dA(x)}{1-|x|^2}\\
 &=\frac{k}{\pi}\frac{(3)_k}{(1/2)_k}
 \int_\Omega |b_k(1-w)|^2s^{2k-1}\,d\rho\,d\theta.
\end{align*}
Here $\|Q^k\|_{H_6^2}^2=(3)_k/(1/2)_k\asymp k^{5/2}$ and $1-|x|^2=2\rho s$. The monomial supports for distinct values of $k$ are disjoint. Hence Tonelli's theorem gives
\begin{equation}\label{eq:seven-norm}
 \|H\|_{H_7^2}^2\asymp\|b_0\|_{H^2(\D)}^2+
 \int_\Omega\sum_{k\ge1}k^{7/2}|b_k(1-w)|^2s^{2k-1}\,d\rho\,d\theta.
\end{equation}
This formula allows both sides to be infinite.

We first prove that $x\mapsto1/u(1-x)$ belongs to $H^2(\mathbb D)$. For $1/2\le r<1$ and $|t|\le\pi$, we have $|1-re^{it}|\gtrsim|t|$. The function $v\mapsto1/[v\log^{6/5}(C/v)]$ is decreasing on $(0,2]$. Hence, for a sufficiently small constant $c_0>0$,
\[
 \int_{-\pi}^{\pi}\frac{dt}{|u(1-re^{it})|^2}
 \lesssim\int_0^\pi\frac{dt}{t\log^{6/5}(C/(c_0t))}<\infty.
\]
The right-hand side is independent of $r$. For $r<1/2$ the claim follows by compactness. Thus the transverse constant term $1+P(0)/u(w)$ of $f$ belongs to $H^2(\mathbb D)$.

For $k\ge2$, we have $b_k(x)=-a_k/u(w)$. The bounds $s\le\cos\theta$ and $\cos\theta\le e^{-\theta^2/2}$ yield
\[
 \int_\Omega\frac{s^{2k-1}}{|u(w)|^2}\,d\rho\,d\theta
 \le\int_0^2\frac{d\rho}{\rho\ell^{6/5}}
 \int_{-\pi/2}^{\pi/2}(\cos\theta)^{2k-1}\,d\theta\lesssim k^{-1/2}.
\]
By \eqref{eq:seven-norm}, the squared norm of the nonconstant transverse part is at most a constant times
$\sum_{k\ge2}k^3a_k^2=\sum_{k\ge2}1/[k(\log k)^{6/5}]<\infty$.

Set
\[
 G_w(\zeta)=\frac{u(w)}{u(w)+P(\zeta)}=\sum_{k\ge0}c_k(w)\zeta^k.
\]
The joint holomorphy of $G_w$ in $w,\zeta$ implies that each coefficient $c_k(w)$ is holomorphic in $w$. After the substitution $\zeta=Q(y)/(2w)$, the series converges locally uniformly on the ball to $1/f$. Thus \eqref{eq:seven-norm} applies to $H=1/f$ with $b_k(x)=c_k(1-x)$. Since both sides may be infinite, this application does not presuppose that $1/f\in H_7^2$.

For $j=1,2,3$, as $h\downarrow0$,
\begin{equation}\label{eq:seven-asym}
 P(1-jh)\sim\frac52 jh\bigl(\log(1/h)\bigr)^{2/5}.
\end{equation}
To see this, set $K=\lfloor1/h\rfloor$. For $2\le k\le K$, Taylor's formula gives $1-(1-jh)^k=jkh+O(k^2h^2)$. The sum of the weighted remainders is bounded by a constant times $h^2\sum_{k\le K,\,k\ge2}k^2a_k=O(h)$, while the tail is bounded by $\sum_{k>K}a_k=O(h)$. Comparing the remaining sum with an integral gives
\[
 \sum_{k=2}^K ka_k=\frac52(\log K)^{2/5}+O(1),
\]
which yields \eqref{eq:seven-asym}.

Now take $h=\sqrt\rho\,\ell^{1/5}$ and restrict $|\theta|\le\sqrt h/2$. As $\rho\downarrow0$, $\log(1/h)\sim\ell/2$, and
\[
 \frac{u(w)}{\sqrt\rho\,\ell^{3/5}}=e^{i\theta/2}(1-i\theta/\ell)^{3/5}\longrightarrow1
\]
uniformly in the indicated angular range. With $b=(5/2)2^{-2/5}$, we have $G_w(1-jh)\to(1+bj)^{-1}$ uniformly there. Hence
\begin{align*}
 &G_w(1-h)-2G_w(1-2h)+G_w(1-3h)\\
 &\hspace{20mm}\longrightarrow
 \frac{2b^2}{(1+b)(1+2b)(1+3b)}>0.
\end{align*}
Thus the modulus of the second difference is bounded away from zero uniformly for all sufficiently small $\rho$.

Set $D_k=(1-h)^k-2(1-2h)^k+(1-3h)^k$. Clearly $D_0=D_1=0$. For $k\ge2$, integrating the second derivative of $t^k$ twice gives
\[
 |D_k|\le k(k-1)h^2(1-h)^{k-2}.
\]
Throughout this angular range, $s\ge1-\theta^2/2-\rho/2\ge1-h/2$ because $\rho=o(h)$. It follows that $(1-h)/s\le1-h/2$, and hence
\[
 \sum_{k\ge2}\frac{|D_k|^2}{k^{7/2}s^{2k}}
 \lesssim h^4\sum_{k\ge2}k^{1/2}e^{-kh}\lesssim h^{5/2}.
\]
By the proof above and the Cauchy--Schwarz inequality,
\[
 1\lesssim\left|\sum_{k\ge2}c_k(w)D_k\right|^2
 \lesssim h^{5/2}\sum_{k\ge2}k^{7/2}|c_k(w)|^2s^{2k}.
\]
Since $0<s\le1$, in \eqref{eq:seven-norm} we integrate only over $0<\rho<\rho_0$, $|\theta|\le\sqrt h/2$; taking $\rho_0$ sufficiently small gives
\[
 \|1/f\|_{H_7^2}^2\gtrsim
 \int_0^{\rho_0}h^{-5/2}\sqrt h\,d\rho
 =\int_0^{\rho_0}\frac{d\rho}{\rho\bigl(\log(C/\rho)\bigr)^{2/5}}=\infty.
\]
Thus $1/f\notin H_7^2$.
\end{proof}

Together with Theorem~\ref{positive-six} and the reduction in the introduction, this completes the proof of Theorem~\ref{thm:critical}.

\begin{remark}
For $d\ge8$, there is a simpler counterexample that is quadratic in the transverse variables. Specifically, let $x=z_1$, $y=(z_2,\ldots,z_d)$, $w=1-x$, $Q(y)=\sum_{j=2}^d z_j^2$; then
\[
 f_{2/5}(z)=1+\frac{1}{(1-z_1)^{2/5}}
 \left(1-\frac{z_2^2+\cdots+z_d^2}{2(1-z_1)}\right)
\]
belongs to $H_d^2$, satisfies $|f_{2/5}|\ge\cos(\pi/5)$, and $1/f_{2/5}\notin H_d^2$.
To see why this construction does not yield a counterexample in dimension seven, consider, for $d\ge7$ and $a>0$, the family
\[
 f=f_a=1+w^{-a}\left(1-\frac{Q(y)}{2w}\right),
\]
where the power is taken with the principal branch on the right half-plane.

By the binomial expansion, the $m$-th Taylor coefficients of $w^{-a}$ and $w^{-a-1}$ are, respectively,
\[
 \frac{(a)_m}{m!}\asymp(m+1)^{a-1},\qquad
 \frac{(a+1)_m}{m!}\asymp(m+1)^a.
\]
By \eqref{norm}, $\|x^m\|_{H_d^2}^2=1$, while $\|x^mz_j^2\|_{H_d^2}^2=2/((m+1)(m+2))$ for $2\le j\le d$. All these monomials are pairwise orthogonal, hence
\[
 \|f_a-1\|_{H_d^2}^2=\sum_{m\ge0}\left[\left(\frac{(a)_m}{m!}\right)^2+
 \frac{d-1}{2(m+1)(m+2)}\left(\frac{(a+1)_m}{m!}\right)^2\right]
 \asymp\sum_{m\ge0}(m+1)^{2a-2}.
\]
Therefore $f_a\in H_d^2$ if and only if $0<a<1/2$. Below we take $a$ in this range.

The inequality $|Q|\le|y|^2<1-|x|^2=2\operatorname{Re}w-|w|^2$ implies $|Q/(2w)|<1$. Thus
\[
 |f|=|w|^{-a}|1+w^a-Q/(2w)|\ge |w|^{-a}\operatorname{Re}w^a\ge\cos(a\pi/2).
\]
Setting $y=0$ and letting $x\uparrow1$ shows that the original function is unbounded.

Since $|1+w^a|>1$, the geometric series converges locally uniformly,
\[
 g=\frac1f=\sum_{k\ge0}Q(y)^k h_k(x),\qquad
 h_k(x)=\frac{w^a}{(2w)^k(1+w^a)^{k+1}}.
\]
The terms have distinct transverse degrees and hence disjoint monomial supports. Formula~\eqref{norm} therefore expresses the squared norm of $g$ as a sum of nonnegative terms, whether or not the sum is finite. Write $w=\rho e^{i\theta}$, $s=\cos\theta-\rho/2$, and $\Omega=\{(\rho,\theta):|\theta|<\pi/2,\ 0<\rho<2\cos\theta\}$. We have $1-|x|^2=2\rho s$ and $dA(x)=\rho\,d\rho\,d\theta$. Applying \eqref{eq:transverse} with $n=2k$ and $P_{2k}=Q^k$ and using \eqref{eq:qpower}, we obtain, for $k\ge1$,
\begin{equation}\label{block}
 \|Q^kh_k\|_{H_d^2}^2=\frac{k}{\pi}\frac{((d-1)/2)_k}{(1/2)_k}
 \int_\Omega s^{2k-1}\frac{\rho^{2a}}{|1+w^a|^{2k+2}}\,d\rho\,d\theta.
\end{equation}
The prefactor is comparable to $k^{d/2}$. The implicit constants below may depend on $a,d$ but are independent of $k$.

Write $w=\rho e^{i\theta}$ and restrict in \eqref{block} to
\[
 k^{-1/a}\le\rho\le2k^{-1/a},\qquad |\theta|\le k^{-1/2}.
\]
For sufficiently large $k$, $\cos\theta-\rho/2\ge1-2/k>0$, so the region lies inside $x\in\mathbb D$. Moreover
\[
 \left(\frac{1-|x|^2}{2|w|}\right)^{2k}=(\cos\theta-\rho/2)^{2k}\gtrsim1,
 \qquad |1+w^a|^{2k+2}\le(1+2^a/k)^{2k+2}\lesssim1.
\]
Here $\rho^{2a}\ge k^{-2}$ and $s^{2k-1}\ge s^{2k}$. Multiplying by the lengths of the radial and angular intervals gives
\[
 \|Q^kh_k\|_{H_d^2}^2\gtrsim k^{d/2}k^{-2}k^{-1/a}k^{-1/2}=k^{(d-5)/2-1/a}.
\]
For the upper bound, note that $\operatorname{Re}w^a\ge\rho^a\cos(a\pi/2)$ and $0<\rho<2$ imply the existence of a constant $c_a>0$, depending only on $a$, such that $\log|1+w^a|\ge c_a\rho^a$. Combining this estimate with $0<s\le\cos\theta\le e^{-\theta^2/2}$ and using \eqref{eq:transverse} and \eqref{eq:qpower}, we obtain
\begin{align*}
 \|Q^kh_k\|_{H_d^2}^2
 &\asymp k^{d/2}\int_\Omega s^{2k-1}\frac{\rho^{2a}}{|1+w^a|^{2k+2}}\,d\rho\,d\theta\\
 &\lesssim k^{d/2}\int_{\R}e^{-k\theta^2/2}\,d\theta
 \int_0^\infty \rho^{2a}e^{-2c_a k\rho^a}\,d\rho
 \asymp k^{(d-5)/2-1/a}.
\end{align*}
In the last step, setting $t=k\rho^a$ in the radial integral yields the factor $k^{-2-1/a}$. Since $h_0=w^a/(1+w^a)$ is bounded, orthogonal decomposition gives
\[
 1/f\notin H_d^2\quad\Longleftrightarrow\quad 1/a\le(d-3)/2
 \qquad(0<a<1/2).
\]

In dimension seven, the reciprocal can have infinite norm only if $a\ge1/2$. At the endpoint $a=1/2$, however, the original function already has infinite norm. Thus within this family of positive powers, $f_a\in H_7^2$ implies $1/f_a\in H_7^2$. This argument leaves open the possibility of other constructions that are quadratic in the transverse variables.

For $d\ge8$, the parameter interval $[2/(d-3),1/2)$ is nonempty and always contains $a=2/5$. Then
\[
 \|Q^kh_k\|_{H_d^2}^2\asymp k^{(d-10)/2}.
\]
In dimension eight the right-hand side is $1/k$. In higher dimensions the exponent exceeds $-1$. The sum of the squared norms therefore diverges in every dimension under consideration, as required.
\end{remark}

\appendix

\section{A direct proof in dimension four}\label{sec:four}

We use two-dimensional complex slices to estimate $J_R(f)$, the integral in the four-dimensional criterion in \cite[Theorem~4.3]{CHZ}. For background on spherical integration and homogeneous expansions, see \cite{Rudin,Zhu}.

Let $S^3=\partial\mathbb B_2$, and suppose that $F$ is holomorphic in a neighborhood of the closed ball; set $D=RF$. Let
\[
 L=\bar z_1\partial_{z_2}-\bar z_2\partial_{z_1},\qquad
 T=R-\bar R,\qquad Jp=(-\bar p_2,\bar p_1).
\]
The real orthogonal map $J$ satisfies $J^2=-I$. For $|\xi|=1$, the smooth real vector field $X_\xi=\xi L+\bar\xi\LB$ satisfies $X_\xi p=\xi Jp$. The curve
\begin{equation}\label{flow}
 \Phi_t^\xi p=p\cos t+\xi Jp\sin t
\end{equation}
is the flow of $X_\xi$. Indeed, $J(\xi Jp)=-\bar\xi p$, so $\Phi_t^\xi p$ satisfies the flow equation
\[
\begin{aligned}
X_\xi\bigl(\flow(p)\bigr)&=\xi J(p\cos t+\xi Jp\sin t)\\
&=\xi Jp\cos t+\xi J\xi J p\sin t\\
&=\xi Jp\cos t-p\sin t=\frac{d}{dt}\flow(p),
\end{aligned}
\]
and
\[
\Phi_0^\xi(p)=p\cos 0+\xi Jp\sin 0=p.
\]
Thus the curve solves the required initial value problem. In particular, differentiating at $t=0$ recovers its infinitesimal generator,
\[
X_\xi(p)=\left.\frac{d}{dt}\flow(p)\right|_{t=0}=\xi Jp.
\]
This flow consists of real orthogonal transformations and preserves spherical measure. Taking $\xi=1,i$ shows that $\int Lg=\int\LB g=0$, hence $L^*=-\LB$. Comparing coefficients gives
\[
 [\LB,L]=-T,\qquad [T,L]=-2L,\qquad \LB LF=-D.
\]
Let \[
U=U_1U_2\cdots U_k,
\qquad U_j\in\{L,\bar L\},
\]
and define
$
|U|=k.
$
We shall use the following estimate.
\begin{lem}\label{words}
Let $G=\sum_{1\le |U|\le3}|UF|$, where the sum ranges over all words of lengths one through three in $L,\LB$. Then
\[
 \|G\|_2^2+\|D\|_2^2\lesssim \|LD\|_2^2=\sum_{m\ge1}m^3\|F^{[m]}\|_2^2.
\]
\end{lem}
\begin{proof}
Write $P=F^{[m]}$. Then $\LB P=0$ and $TP=mP$. Expanding commutators gives
$\LB L^jP=-j(m-j+1)L^{j-1}P$, whence $\|L^jP\|_2^2=j(m-j+1)\|L^{j-1}P\|_2^2$. For $j>m$ we have $L^jP=0$. Apart from $L^2P$, the only second-order term to consider is $-mP$. At order three, besides $L^3P$, we need only consider $-2(m-1)LP$ and $-mLP$. Each of these terms has squared norm at most $Cm^3\|P\|_2^2$.

To establish orthogonality across degrees, consider the circle action
$p\mapsto e^{it}p$ on $S^3$. Its orbits are the Hopf fibers.
For a fixed word $U$, let $a$ and $b$ denote the numbers of occurrences of $L$ and $\bar L$, respectively. Since $P$ is homogeneous of degree $m$ and holomorphic, $P(e^{it}p)=e^{imt}P(p)$. Each application of $L$ lowers the exponent of $e^{it}$ by two, whereas each application of $\bar L$ raises it by two. Thus
\[
 (UP)(e^{it}p)=e^{i(m-2a+2b)t}(UP)(p).
\]
By the rotation invariance of $d\sigma_2$, for every $t\in\mathbb R$ we have
\[
 \langle UF^{[m]},UF^{[n]}\rangle
 =e^{i(m-n)t}\langle UF^{[m]},UF^{[n]}\rangle.
\]
Hence the inner product vanishes whenever $m\ne n$.

Since $\bar L LF^{[m]}=-mF^{[m]}$ and $L^*=-\bar L$ in $L^2(S^3,d\sigma_2)$,
integration by parts gives
\[
\begin{aligned}
\|LF^{[m]}\|_2^2
&=\langle LF^{[m]},LF^{[m]}\rangle\\
&=\langle F^{[m]},L^*LF^{[m]}\rangle\\
&=\langle F^{[m]},-\bar LLF^{[m]}\rangle\\
&=\langle F^{[m]},mF^{[m]}\rangle\\
&=m\|F^{[m]}\|_2^2.
\end{aligned}
\]
Since $D=RF$, orthogonality of the homogeneous components now gives
\[\|LD\|_2^2=\sum_{m\ge1}m^3\|F^{[m]}\|_2^2.
\]
This proves the lemma.
\end{proof}
Let $d\tau$ be the probability arc-length measure on $\mathbb T$. For $\xi\in\mathbb T$, define
\[
 M_\xi G(p)=\sup_{0<t\le1}\frac1t\int_0^t G(\Phi_s^\xi p)\,ds,
 \qquad \mathcal A G(p)=\int_\T M_\xi G(p)\,d\tau(\xi).
\]
\begin{lem}\label{max-bound}
Let $G$ be as in Lemma~\ref{words} and set $M=G+\mathcal A G$. Then
\[
 \|M\|_2\lesssim\|LD\|_2.
\]
\end{lem}
\begin{proof}
We first establish the one-sided $L^2$ maximal inequality on the real line. We then transfer it to each measure-preserving flow and average over the directions.
For $g\in L^1_{\mathrm{loc}}(\mathbb R)$, define the one-sided maximal function
\[
\mathcal H^+g(x)
=\sup_{h>0}\frac1h\int_0^h|g(x+t)|\,dt
\]
and the centered Hardy--Littlewood maximal function
\[
\mathcal H g(x)
=\sup_{h>0}\frac1{2h}
\int_{x-h}^{x+h}|g(t)|\,dt.
\]
Since
\[
[x,x+h]\subseteq[x-h,x+h],
\]
for every $h>0$ we have
\[
\begin{aligned}
\frac1h\int_0^h|g(x+t)|\,dt
&=\frac1h\int_x^{x+h}|g(t)|\,dt\\
&\leq\frac1h\int_{x-h}^{x+h}|g(t)|\,dt\\
&=2\frac1{2h}\int_{x-h}^{x+h}|g(t)|\,dt\\
&\leq 2\mathcal H g(x).
\end{aligned}
\]
Taking the supremum over $h>0$ gives
\[
\mathcal H^+g(x)\leq 2\mathcal H g(x).
\tag{1}
\]
Hence it suffices to prove that the centered maximal function $\mathcal H$ is bounded on $L^2(\mathbb R)$.

Suppose $g\in L^1(\mathbb R)$. For $\lambda>0$, define the level set
\[
E_\lambda
=\{x\in\mathbb R:\mathcal H g(x)>\lambda\}.
\]
We first prove
\[
|E_\lambda|
\leq\frac3\lambda\|g\|_{L^1(\mathbb R)}.
\tag{2}
\]
For each $x\in E_\lambda$, the definition of the maximal function provides $r_x>0$ such that the interval centered at $x$
\[
I_x=(x-r_x,x+r_x)
\]
satisfies
\[
\frac1{|I_x|}\int_{I_x}|g(t)|\,dt>\lambda.
\]
Thus
\[
|I_x|<\frac1\lambda\int_{I_x}|g(t)|\,dt.
\tag{3}
\]
Take any compact set $K\subset E_\lambda$. Since the family of intervals
\[
\{I_x:x\in K\}
\]
forms an open cover of $K$, compactness gives finitely many intervals
\[
I_1,I_2,\ldots,I_N
\]
such that
\[
K\subseteq\bigcup_{j=1}^NI_j.
\]
We may assume they are arranged in decreasing order of length:
\[
|I_1|\geq |I_2|\geq\cdots\geq|I_N|.
\]
Select $I_1$ and discard all other intervals that meet $I_1$. Among the remaining intervals, select one of maximal length and discard all others that meet it. Continue until no intervals remain.
This gives a family of pairwise disjoint intervals
\[
J_1,J_2,\ldots,J_\ell.
\]
For every interval $I_j$ that is not selected, there is a selected interval $J_k$ such that
\[
I_j\cap J_k\neq\varnothing,
\qquad |I_j|\leq|J_k|.
\]
Let $3J_k$ be the interval with the same center as $J_k$ and three times its length. The two conditions above imply
\[
I_j\subseteq 3J_k.
\]
Therefore
\[
K\subseteq\bigcup_{k=1}^{\ell}3J_k.
\]
Combining (3) with the disjointness of the selected intervals gives
\[
\begin{aligned}
|K|&\leq\sum_{k=1}^{\ell}|3J_k|=3\sum_{k=1}^{\ell}|J_k|
\leq\frac3\lambda\sum_{k=1}^{\ell}\int_{J_k}|g(t)|dt\\
&\leq\frac3\lambda\int_{\mathbb R}|g(t)|dt=\frac3\lambda\|g\|_1.
\end{aligned}
\]
Since the preceding estimate holds for every compact set
$K\subseteq E_\lambda$,
inner regularity of Lebesgue measure immediately yields
\[
|E_\lambda|
\leq \frac{3}{\lambda}\|g\|_1.
\]
This proves the weak $(1,1)$ estimate (2) for the centered maximal function.

Now assume $g\in L^2(\mathbb R)$. For each $\lambda>0$, split $g$ as
\[
g=g_1+g_2,
\]
where
\[
g_1=g\mathbf 1_{\{|g|>\lambda/2\}},
\qquad
g_2=g\mathbf 1_{\{|g|\leq\lambda/2\}}.
\]
Note that
\[
|g_2|\leq\frac{\lambda}{2},
\]
so for every $x\in\mathbb R$ and $h>0$ we have
\[
\frac1{2h}\int_{x-h}^{x+h}|g_2(t)|\,dt
\leq\frac{\lambda}{2}.
\]
Therefore
\[
\mathcal H g_2(x)\leq\frac{\lambda}{2}.
\]
On the other hand, by subadditivity of the maximal function,
\[
\mathcal H g(x)\leq \mathcal H g_1(x)+\mathcal H g_2(x)
\leq \mathcal H g_1(x)+\frac{\lambda}{2}.
\]
Thus, if $\mathcal H g(x)>\lambda$, then necessarily
\[
\mathcal H g_1(x)>\frac{\lambda}{2}.
\]
It follows that
\[
\{\mathcal H g>\lambda\}
\subseteq
\{\mathcal H g_1>\frac{\lambda}{2}\}.
\]
Moreover, since
\[
\begin{aligned}
\|g_1\|_1
&=\int_{\{|g|>\lambda/2\}}|g(x)|dx\\
&\leq\frac2\lambda
\int_{\{|g|>\lambda/2\}}|g(x)|^2dx\\
&\leq\frac2\lambda\|g\|_2^2<\infty,
\end{aligned}
\]
we may apply the weak $(1,1)$ estimate (2) to $g_1$ and obtain
\[
\begin{aligned}
|\{\mathcal H g>\lambda\}|
&\leq
\left|\{\mathcal H g_1>\frac{\lambda}{2}\}\right|\\
&\leq\frac6\lambda\|g_1\|_1\\
&=\frac6\lambda
\int_{\{|g|>\lambda/2\}}|g(x)|dx.
\end{aligned}
\tag{4}
\]
Using the distribution-function identity, we have
\[
\|\mathcal H g\|_2^2
=\int_0^\infty
2\lambda|\{\mathcal H g>\lambda\}|d\lambda.
\]
Substituting (4) gives
\[
\begin{aligned}
\|\mathcal H g\|_2^2
&\leq
\int_0^\infty
2\lambda\frac6\lambda
\left(
\int_{\{|g(x)|>\lambda/2\}}
|g(x)|dx
\right)d\lambda\\
&=12\int_0^\infty
\int_{\mathbb R}
|g(x)|\mathbf 1_{\{|g(x)|>\lambda/2\}}
dxd\lambda.
\end{aligned}
\]
Since the integrand is nonnegative, we may apply Tonelli's theorem to reverse the order of integration. This gives
\[
\begin{aligned}
\|\mathcal H g\|_2^2
&\leq12\int_{\mathbb R}
|g(x)|
\left(
\int_0^\infty
\mathbf 1_{\{\lambda<2|g(x)|\}}
d\lambda
\right)dx\\
&=12\int_{\mathbb R}
|g(x)|
\left(
\int_0^{2|g(x)|}d\lambda
\right)dx\\
&=24\int_{\mathbb R}|g(x)|^2dx\\
&=24\|g\|_2^2.
\end{aligned}
\]
Hence
\[
\|\mathcal H g\|_2^2\leq24\|g\|_2^2.
\tag{5}
\]
Combining this with (1) gives
\[
\|\mathcal H^+g\|_2^2
\leq4\|\mathcal H g\|_2^2
\leq96\|g\|_2^2.
\tag{6}
\]
This proves the strong $(2,2)$ estimate for the one-sided maximal function.

Now fix $\xi\in\mathbb T$. Since $\Phi_s^\xi$ preserves spherical measure, for any nonnegative measurable function $H$ we have
\[
 \int_{S^3 }H(\Phi_s^\xi p)\,d\sigma_2(p)=\int_{S^3} H(p)\,d\sigma_2(p).
 \tag{7}
\]
Take any $A>0$ and, for each $p\in S^3$, set
\[
 g_p(s)=\mathbf 1_{[0,A+1]}(s)G(\Phi_s^\xi p).
\]
By (7) and Tonelli's theorem, $\int_{S^3}\|g_p\|_{L^2(\mathbb R)}^2\,d\sigma_2(p)=(A+1)\|G\|_2^2$; hence $g_p\in L^2(\mathbb R)$ for almost every $p$. When $0\le u\le A$ and $0<t\le1$, we have $[u,u+t]\subseteq[0,A+1]$. By the group property of the flow,
\[
\begin{aligned}
 M_\xi G(\Phi_u^\xi p)
 &=\sup_{0<t\le1}\frac1t\int_0^t G(\Phi_{u+s}^\xi p)\,ds\\
 &=\sup_{0<t\le1}\frac1t\int_0^t |g_p(u+s)|\,ds
 \le \mathcal H^+g_p(u).
\end{aligned}
\]
Applying the one-dimensional estimate (6) and using (7), we obtain
\[
\begin{aligned}
 A\|M_\xi G\|_2^2
 &=\int_{S^3}\int_0^A |M_\xi G(\Phi_u^\xi p)|^2\,du\,d\sigma_2(p)\\
 &\le \int_{S^3}\|\mathcal H^+g_p\|_{L^2(\R)}^2\,d\sigma_2(p)\\
 &\le 96\int_{S^3}\|g_p\|_{L^2(\R)}^2\,d\sigma_2(p)\\
 &=96(A+1)\|G\|_2^2.
\end{aligned}\tag{8}
\]
Dividing both sides by $A$ and letting $A\to\infty$ yields the estimate uniform in all directions
\[
 \|M_\xi G\|_2^2\le96\|G\|_2^2,\qquad \xi\in\T.
 \tag{9}
\]
Since $\tau(\mathbb T)=1$, Jensen's inequality in the direction variable $\xi$ gives
\[
 |\mathcal A G(p)|^2\le\int_\T |M_\xi G(p)|^2\,d\tau(\xi).
\]
Integrating in $p$ and using Tonelli's theorem together with (9), we obtain
\[
\begin{aligned}
 \|\mathcal A G\|_2^2
 &\le\int_{S^3}\int_\T |M_\xi G(p)|^2\,d\tau(\xi)\,d\sigma_2(p)\\
 &=\int_\T\|M_\xi G\|_2^2\,d\tau(\xi)\\
 &\le96\int_\T\|G\|_2^2\,d\tau(\xi)=96\|G\|_2^2.
\end{aligned}\tag{10}\label{direction-average}
\]
Using $M=G+\mathcal A G$, the triangle inequality and \eqref{direction-average}, we have
\[
 \|M\|_2\le\|G\|_2+\|\mathcal A G\|_2
 \le (1+\sqrt{96})\|G\|_2.
\]
Lemma~\ref{words} gives $\|G\|_2^2+\|D\|_2^2\le C_1\|LD\|_2^2$. Discarding the nonnegative term $\|D\|_2^2$ on the left yields
\[
\begin{aligned}
 \|M\|_2^2
 &\le (1+\sqrt{96})^2 C_1\|LD\|_2^2\\
 &=(1+\sqrt{96})^2 C_1\sum_{m\ge1}m^3\|F^{[m]}\|_2^2.
\end{aligned}
\]
Taking square roots gives $\|M\|_2\lesssim\|LD\|_2$, where the implicit constant is independent of $F$.
\end{proof}
\begin{lem}\label{local}
If $F$ is zero-free on the closed ball, then pointwise
\begin{equation}\label{point}
 |LF|\lesssim |F|+|F|^{1/2}|D|^{1/2}+|F|^{2/3}M^{1/3}.
\end{equation}
\end{lem}
\begin{proof}
Fix $p\in S^3$. In the orthonormal basis $p,Jp$, write $z=vp+uJp$. The change of basis has determinant one, so $L=\bar v\partial_u-\bar u\partial_v$. Write $a=F(p)$, $b=LF(p)$, $q=L^2F(p)$, and $d_0=D(p)$, and set
\[
 P=a+bu+qu^2/2+d_0(v-1),\qquad E=F-P.
\]
At $p$ the quantities $E,LE,L^2E,RE$ all vanish. Since $\LB E=0$ and $\LB LE=-RE$, all horizontal derivatives of length at most two also vanish at $p$. Moreover $|b|+|q|+|d_0|\le G(p)$, so every third-order horizontal derivative $U$ satisfies $|UE(z)|\lesssim G(z)+G(p)$, with a constant independent of the choice of basis.

Fix $0<t\le1/2$ and write $z_\xi=\Phi_t^\xi p$. Let $U$ be a word of length $j=0,1,2$, with the empty word acting as the identity. Apply Taylor's formula with integral remainder to $UE$ along the flow. All derivatives through order $2-j$ vanish at the initial point, so
\[
 |UE(z_\xi)|\le\frac1{(2-j)!}\int_0^t(t-s)^{2-j}|X_\xi^{3-j}UE(\Phi_s^\xi p)|ds
 \lesssim t^{3-j}(G(p)+M_\xi G(p)).
\]
The coefficients $\xi,\bar\xi$ of $X_\xi$ remain constant along the flow. Set $\rho=\sin t$, $v=\cos t$, and $\xi=e^{i\theta}$. Along a flow line the holomorphic function $E(v,u)$ takes the form
\[
E(v,u)=E(\cos t,\sin t\,e^{i\theta}).
\]
For fixed $t$, both $v=\cos t$ and $\rho=\sin t$ are constants. Set
\[
H(\theta)=E(v,\rho e^{i\theta}).
\]
Since
\[
u=\rho e^{i\theta},\qquad
\bar u=\rho e^{-i\theta},
\]
we have
\[
\frac{du}{d\theta}=i\rho e^{i\theta}=iu,
\]
\[
\frac{d\bar u}{d\theta}=-i\rho e^{-i\theta}=-i\bar u.
\]
By the chain rule in complex variables,
\[
\begin{aligned}
\frac{d}{d\theta}E(v,\rho e^{i\theta})
&=\frac{\partial E}{\partial u}
\frac{du}{d\theta}
+\frac{\partial E}{\partial\bar u}
\frac{d\bar u}{d\theta}\\[4pt]
&=iu\frac{\partial E}{\partial u}
-i\bar u\frac{\partial E}{\partial\bar u}.
\end{aligned}
\]
Thus for a general smooth function,
\[
\partial_\theta
=iu\partial_u-i\bar u\partial_{\bar u}.
\]
Since
\[
E=F-P
\]
is holomorphic, we have
\[
\frac{\partial E}{\partial\bar u}=0.
\]
The preceding identity therefore reduces to
\[
\partial_\theta E(v,\rho\xi)
=iu\partial_u E(v,\rho\xi).
\]
In the coordinates $(v,u)$, the radial and complex tangential differential operators are
\[
R=v\partial_v+u\partial_u,
\]
\[
L=\bar v\partial_u-\bar u\partial_v.
\]
We compute $\bar uR+vL$ directly.
\[
\begin{aligned}
\bar uR+vL
&=\bar u(v\partial_v+u\partial_u)
+v(\bar v\partial_u-\bar u\partial_v)\\[4pt]
&=\bar uv\partial_v+|u|^2\partial_u
+|v|^2\partial_u-v\bar u\partial_v\\[4pt]
&=(\bar uv-v\bar u)\partial_v
+(|u|^2+|v|^2)\partial_u\\[4pt]
&=(|u|^2+|v|^2)\partial_u.
\end{aligned}
\]
Since $|u|^2+|v|^2=1$ on the unit sphere, we obtain
\[
\partial_u=\bar uR+vL.
\]
Applying this to $E$ gives
\[
\partial_uE=\bar uRE+vLE.
\]
On the sphere, acting on holomorphic functions,
\[
 \partial_\theta E(v,\rho\xi)=i|u|^2RE+iuvLE.
\]
Hence, using $RE=-\LB LE$, averaging the preceding estimates over the directions gives
\[
 \int_\T(|E(z_\xi)|+|\partial_\theta E(z_\xi)|)d\tau (\xi)\lesssim t^3 M(p).
\]
Choose a point on the circle where the modulus is at most its mean. Integrating the angular derivative from this point bounds the modulus on the entire circle. The maximum modulus principle then gives $\sup_{|u|\le\rho}|E(v,u)|\lesssim t^3M(p)$.

Among the two radii $r=\rho$ and $r=\rho/2$, at least one satisfies $\big||b|-|q|r/2\big|\ge |b|/3$. Otherwise $|q|\rho/2$ would be both less than $4|b|/3$ and greater than $4|b|/3$. On the chosen circle, $|bu+qu^2/2|\ge\rho|b|/6$. If this lower bound exceeds $|a|+|d_0|(1-v)+\sup|E|$, then by Rouch\'e's theorem $F(v,\cdot)$ has at least one zero in the disc, a contradiction. Therefore
\[
 |b|\lesssim |a|/t+t|d_0|+t^2M(p).
\]
Choose $t=\min\{1/2,(|a|/|d_0|)^{1/2},(|a|/M(p))^{1/3}\}$, interpreting a quotient with zero denominator as $+\infty$. This proves \eqref{point}.
\end{proof}

Viewing planar vectors as complex numbers, $\Div V=2\operatorname{Re}\partial_w V$. Let $\psi(w)=(1+|w|^2)^{-3}$; for $e\in\mathbb T$, set
\[
 K_e(w)=\int_0^\infty\psi(w-te)dt,\qquad K(w)=\int_\T K_e(w)d\tau(e).
\]
Differentiation along $e$ is the negative of differentiation in the integration variable, so $\Div(eK_e)=\psi$. On compact sets, uniform tail decay of the integrand and its first derivatives permits differentiation under the integral sign. Polar coordinates give (with $dA$ denoting ordinary area)
\begin{equation}\label{ker}
 K(w)=\frac{1}{2\pi}\int_\C\frac{\psi(y)}{|w-y|}dA(y)\lesssim(1+|w|)^{-1}.
\end{equation}
Indeed, for $s=|w|\ge2$, the part $|w-y|\ge s/2$ is controlled by $2\|\psi\|_1/s$; on the remaining part $\psi(y)\lesssim s^{-6}$ and the integral of the kernel is $O(s)$. For $s<2$, split according to $|w-y|=1$.

Take a real smooth function $\eta$ supported in $\{\operatorname{Re}\xi<-1/2\}\cap\mathbb T$ with $\int\eta^2d\tau=1$. For an independent complex variable $\delta\ne0$, set $\eta_\delta(e)=\eta(e\bar\delta/|\delta|)$, and write
\[
 A=\int_\T K_e\eta_\delta^2d\tau,\quad V=\int_\T eK_e\eta_\delta^2d\tau,\quad W=|\delta|^2V.
\]
Then $|V|\le A\le\|\eta\|_\infty^2K$. For fixed $\delta$ we have
\begin{equation}\label{sign}
 \Div_w W=|\delta|^2\psi,\qquad
 \operatorname{Re}(\bar W\delta)\le-\tfrac12 |\delta|^3A.
\end{equation}
By $|\nabla_\delta\eta_\delta|\lesssim|\delta|^{-1}$ and the Cauchy--Schwarz inequality, $|\nabla_\delta V|\lesssim|\delta|^{-1}\sqrt{AK}$; hence
\begin{equation}\label{err}
 |\nabla_\delta W|\lesssim |\delta|\sqrt{AK}.
\end{equation}
We verify that the vector field has a $C^1$ extension across $\delta=0$. The cutoff $\eta_\delta$ depends on the direction of $\delta$, which is undefined at $\delta=0$. We set
\[
W(w,0)=0.
\]
From $|V|\le A\le\|\eta\|_\infty^2K$ and local smoothness of the integral kernel in $w$, as $\delta\to0$ we have, locally uniformly in $w$,
\[
|W(w,\delta)|=O(|\delta|^2),\qquad
|\nabla_wW(w,\delta)|=O(|\delta|^2).
\]
On the other hand, by the derivative estimates above,
\[
|\nabla_\delta W(w,\delta)|
\lesssim |\delta|\sqrt{AK}
=O(|\delta|).
\]
In particular,
\[
\frac{|W(w,\delta)-W(w,0)|}{|\delta|}
=O(|\delta|)\longrightarrow0.
\]
Hence $W$ is differentiable with respect to $\delta$ at $\delta=0$ and $\nabla_\delta W(w,0)=0$. Since $W(w,0)\equiv0$, we also have $\nabla_wW(w,0)=0$. Together with the first-order derivative estimates above, this shows that the extended vector field $W$ belongs to $C^1$.

Although $A(w,\delta)$ need not have a limit as $\delta\to0$, its local uniform boundedness implies
\[
\lim_{\delta\to0}|\delta|^3A(w,\delta)=0,
\qquad
\lim_{\delta\to0}|\delta|\sqrt{A(w,\delta)K(w)}=0.
\]
We therefore extend both products continuously by setting them equal to zero at $\delta=0$. With this convention, the divergence identity and the two inequalities remain valid at $\delta=0$.
\begin{lem}\label{cr}
If $|F|\ge1$, then
\[
 \int_{S^3} |D|^2|LF|^2|F|^{-6}d\sigma_2\lesssim\|LD\|_2^2.
\]
\end{lem}
\begin{proof}
All vector fields are evaluated at $(F,D)$. Since $\LB F=\LB D=0$, the Wirtinger chain rule gives
\[
 0=\int_{S^3}\LB(\overline{W(F,D)}LF)d\sigma_2
 =\int_{S^3}\left(\overline{W_w}|LF|^2+\overline{W_\delta}\,\overline{LD}\,LF-\bar W D\right)d\sigma_2.
\]
Write $s=|F|$, $d=|D|$, and $Y=|LD|$. We suppress $d\sigma_2$ in spherical integrals whenever the measure is clear. The planar divergence is related to the Wirtinger derivative by
\[
2\operatorname{Re}(\overline{W_w})
=2\operatorname{Re}(W_w)
=\Div_w W.
\]
Taking real parts in the integral identity and multiplying by $2$ gives
\[
\begin{aligned}
&\int_{S^3} (\Div_w W)|LF|^2
-2\int_{S^3}\operatorname{Re}(\overline W\,D)\\
&=-2\int_{S^3}\operatorname{Re}\bigl(
\overline{W_\delta}\,\overline{LD}\,LF
\bigr).
\end{aligned}
\]
By \eqref{sign}, we have
\[
\Div_w W=d^2\psi(F),
\qquad
-2\operatorname{Re}(\overline W\,D)\geq Ad^3.
\]
On the other hand, by \eqref{err},
\[
|W_\delta|\lesssim |\nabla_\delta W|
\lesssim d\sqrt{AK}.
\]
Combining these estimates gives
\[
\begin{aligned}
&\int_{S^3}\psi(F)d^2|LF|^2+\int_{S^3}Ad^3\\
&\leq 2\int_{S^3}|W_\delta||LD||LF|\\
&\lesssim\int_{S^3}d\sqrt{AK}|LF|Y.
\end{aligned}
\]
Apply Lemma~\ref{local} to estimate $|LF|$. Since $A\lesssim K\lesssim s^{-1}$, we have
\[
\begin{gathered}
d\sqrt{AK}sY\lesssim dY,\qquad d^{3/2}\sqrt{AK}s^{1/2}Y=(Ad^3)^{1/2}(Ks)^{1/2}Y\lesssim(Ad^3)^{1/2}Y,\\
d\sqrt{AK}s^{2/3}M^{1/3}Y=(Ad^3)^{1/3}A^{1/6}K^{1/2}s^{2/3}M^{1/3}Y\lesssim(Ad^3)^{1/3}M^{1/3}Y.
\end{gathered}
\]
Here the last inequality uses
\[
A^{1/6}K^{1/2}s^{2/3}
\lesssim(Ks)^{2/3}\lesssim1.
\]
Applying Young's inequality to the first two terms gives
\[
\begin{aligned}
dY&\leq\tfrac12(d^2+Y^2),\\
(Ad^3)^{1/2}Y
&\leq\varepsilon Ad^3+C_\varepsilon Y^2.
\end{aligned}
\]
For the third term, note that
\[
\frac13+\frac16+\frac12=1.
\]
Thus, using exponents $3,6,2$ and the generalized Young inequality, we obtain
\[
(Ad^3)^{1/3}M^{1/3}Y
\leq\varepsilon Ad^3+C_\varepsilon(M^2+Y^2).
\]
Combining these bounds and rescaling $\varepsilon$ gives
\[
\begin{aligned}
&\int_{S^3}\psi(F)d^2|LF|^2+\int_{S^3}Ad^3\\
&\leq\varepsilon\int_{S^3}Ad^3
+C_\varepsilon\int_{S^3}(d^2+Y^2+M^2).
\end{aligned}
\]
For sufficiently small $\varepsilon>0$, we can absorb the cubic term on the right into the left-hand side. Dropping the remaining nonnegative cubic term gives
\[
\int_{S^3}\psi(F)d^2|LF|^2
\lesssim\int_{S^3}(d^2+Y^2+M^2).
\]
By Lemma~\ref{words} and Lemma~\ref{max-bound}, respectively,
\[
\|D\|_2^2\lesssim\|LD\|_2^2,
\qquad
\|M\|_2^2\lesssim\|LD\|_2^2.
\]
Using $Y=|LD|$ and $\psi(F)\ge s^{-6}/8$, we obtain
\[
\begin{aligned}
\frac18\int_{S^3}\frac{|D|^2|LF|^2}{|F|^6}d\sigma_2
&\leq\int_{S^3}\psi(F)d^2|LF|^2d\sigma_2\\
&\lesssim\|D\|_2^2+\|LD\|_2^2+\|M\|_2^2\\
&\lesssim\|LD\|_2^2.
\end{aligned}
\]
\end{proof}
\begin{thm}\label{positive}
If $f\in H_4^2$ and $|f|\ge c>0$, then there exists an absolute constant $C$ such that
\[
 \|1/f\|_{H_4^2}\le Cc^{-2}\|f\|_{H_4^2},\qquad J_R(f)\le Cc^{-4}\|f\|_{H_4^2}^2.
\]
\end{thm}
\begin{proof}
First assume $c=1$. The identity $LR(1/F)=-LD/F^2+2D LF/F^3$ and Lemma~\ref{cr} give $\|LR(1/F)\|_2^2\lesssim\|LRF\|_2^2$. Set $g=1/f$ and fix $0<r<1$. For each $U\in U(4)$, consider the restriction $F(\zeta)=f(rU(\zeta,0,0))$, where $\zeta\in\mathbb B_2$. The function $F$ is holomorphic in a neighborhood of the closed ball and bounded away from zero there, with a lower bound on the closed ball independent of $r,U$. Lemma~\ref{words} expresses the squared norms on both sides as weighted sums over homogeneous components. We average over $U$ with respect to normalized Haar measure. For every unit vector $\zeta$, the point $U(\zeta,0,0)$ is uniformly distributed on $\partial\mathbb B_4$. Tonelli's theorem therefore gives
\[
 \sum_{m\ge1}m^3r^{2m}\|g^{[m]}\|_{L^2(\sigma_4)}^2\lesssim
 \sum_{m\ge1}m^3r^{2m}\|f^{[m]}\|_{L^2(\sigma_4)}^2.
\]
Letting $r\to1$ and applying monotone convergence, we obtain the desired bound from $|g(0)|\le|f(0)|$ and \eqref{norm}. For arbitrary $c$, applying this bound to $f/c$ gives the factor $c^{-2}$. Finally, \eqref{radial} and the volume integral characterization of $H_4^2$ give
\[4J_R(f)\le 2\|R^2g\|_{L^2(\B_4,dV_4)}^2+2c^{-4}\|R^2f\|_{L^2(\B_4,dV_4)}^2.
\]
\end{proof}

\section{A nonlinear derivative estimate for zero-free functions}\label{sec:five}

Let $S^9=\partial\mathbb B_5$; all spherical integrals are taken with respect to the probability measure $d\sigma_5$, and $\|\cdot\|_2$ denotes the corresponding $L^2$ norm. Let $H^2(\mathbb B_5)$ be the classical Hardy space with norm $\sup_{0<r<1}\|h(r\cdot)\|_2$. For the relation between radial derivatives and Hardy--Sobolev norms, see \cite{CaoHeZhu}. By \eqref{norm} and $\binom{m+4}{4}\asymp m^4$ for $m\ge1$, we have
\begin{equation}\label{five:norm}
 \|h\|_{H_5^2}^2\asymp |h(0)|^2+\|R^2h\|_{H^2(\B_5)}^2.
\end{equation}
Let $F$ be holomorphic and zero-free in a neighborhood of the closed ball. Set $D=RF$ and introduce the following notation on $S^9$.
\[
 L_{ij}=\bar z_i\partial_{z_j}-\bar z_j\partial_{z_i},\quad
 s=|F|,\quad b=|D|,\quad X^2=\sum_{i<j}|L_{ij}F|^2,\quad Y^2=\sum_{i<j}|L_{ij}D|^2.
\]
Our goal is to control $\int_{S^9} b^4/s^2\,d\sigma_5$.

For each $p\in S^9$, let $S_p$ denote the unit sphere in the complex orthogonal complement $p^\perp$ and let $\nu_p$ be its unitary-invariant probability measure. For $v\in S_p$, define $\gamma_{p,v}(t)=p\cos t+v\sin t$ and set
\[
 M_4(p)=\int_{S_p}\sup_{0<h<1}\frac1h\int_0^h
 \left|\frac{d^4}{dt^4}F(\gamma_{p,v}(t))\right|dt\,d\nu_p(v).
\]
\begin{lem}\label{five:max}
We have $\|M_4\|_2^2\lesssim\|F\|_{H_5^2}^2$.
\end{lem}
\begin{proof}
On the space of unitary orthonormal two-frames take $d\mu=d\sigma_5(p)d\nu_p(v)$. The flow
\[
 T_t(p,v)=(p\cos t+v\sin t,-p\sin t+v\cos t)
\]
commutes with the action of the unitary group; by uniqueness of the invariant probability measure, it preserves $\mu$. Let
\[
G(p,v)=(F\circ\gamma_{p,v})^{(4)}(0).
\]
By the group property of the flow,
\[
G(T_t(p,v))=(F\circ\gamma_{p,v})^{(4)}(t).
\]
Define the local one-sided maximal function along the flow $T_t$ by
\[
G^*(p,v)
=\sup_{0<h<1}
\frac1h\int_0^h|G(T_t(p,v))|dt.
\]
The parameter $h$ is the length of the averaging interval. Since $\gamma_{p,v}$ traces a horizontal great circle at unit speed, $h$ also measures arc length.
By Jensen's inequality and measure preservation,
\[
 \|M_4\|_2^2\le\int |G^*|^2d\mu
 =\int\!\int_0^1 |G^*(T_u(p,v))|^2du\,d\mu=\int\!\int_0^1 (\sup_{0<h<1}\frac1h
\int_0^h|G(T_{t+u}(p,v))|dt)^2dud\mu.
\]
For each fixed frame, the one-sided maximal inequality established in the proof of Lemma~\ref{max-bound}, applied to $t\mapsto G(T_t(p,v))\mathbf 1_{[0,2]}(t)$, bounds the inner integral by $C\int_0^2|G(T_t(p,v))|^2dt$. Another application of measure invariance gives $\|M_4\|_2^2\lesssim\int|G|^2d\mu$.

Let $P$ be a homogeneous polynomial of degree $m$. By the group property of the flow and the invariance of $\mu$ under $T_u$, we may replace $(t,u)$ by $(t-u,0)$ in the integral below. We then fix $p$ and average over $v$. Since $v\mapsto e^{i\theta}v$ preserves $\nu_p$, all nonconstant terms involving $v$ in the expansion average to zero; hence
\[
 \int P(\gamma_{p,v}(t))\overline{P(\gamma_{p,v}(u))}\,d\mu
 =\cos^m(t-u)\|P\|_2^2.
\]
Differentiate this identity four times with respect to each of $t$ and $u$, then set $t=u=0$. Since
\[
\left.\partial_t^4\partial_u^4\cos^m(t-u)\right|_{t=u=0}
=\left.\frac{d^8}{dx^8}\cos^m x\right|_{x=0},
\]
we have
\[
\begin{aligned}
&\int |(P\circ\gamma_{p,v})^{(4)}(0)|^2d\mu\\
&=\left.\frac{d^8}{dx^8}\cos^m x\right|_{x=0}\|P\|_2^2.
\end{aligned}
\]
We next estimate the eighth-order derivative on the right. By Euler's formula,
\[
\begin{aligned}
\cos^m x
&=2^{-m}(e^{ix}+e^{-ix})^m\\
&=2^{-m}\sum_{\varepsilon\in\{-1,1\}^m}
\exp\left(ix\sum_{j=1}^m\varepsilon_j\right).
\end{aligned}
\]
Differentiating term by term eight times and setting $x=0$, using $i^8=1$, we obtain
\[
\begin{aligned}
\left.\frac{d^8}{dx^8}\cos^m x\right|_{x=0}
&=2^{-m}\sum_{\varepsilon}
\left(\sum_{j=1}^m\varepsilon_j\right)^8\\
&=\sum_{j_1,\ldots,j_8=1}^m
2^{-m}\sum_{\varepsilon}
\varepsilon_{j_1}\cdots\varepsilon_{j_8}.
\end{aligned}
\]
For a fixed index tuple $(j_1,\ldots,j_8)$, let $n_k$ be the number of occurrences of the index
$k$ in it. Since the signs can be chosen independently
as $\pm1$, we have
\[
2^{-m}\sum_{\varepsilon\in\{-1,1\}^m}
\varepsilon_{j_1}\cdots\varepsilon_{j_8}
=\prod_{k=1}^m\frac{1+(-1)^{n_k}}{2}.
\]
Clearly, the right-hand side above equals $1$ when all $n_k$ are even,
and equals $0$ as soon as some $n_k$ is odd.
Hence only terms in which every index occurs an even number of times are nonzero.
Since
\[
 n_1+\cdots+n_m=8,
\]
each occurring index appears at least twice, so at most four distinct indices are involved.
If exactly $r$ distinct indices occur, there are
$\binom{m}{r}$ ways to choose them, and at most
$r^8$ arrangements once they are chosen. Therefore
\[
\left.\frac{d^8}{dx^8}\cos^m x\right|_{x=0}
\leq\sum_{r=1}^4\binom{m}{r}r^8
\lesssim m^4.
\]
Consequently,
\[
\int |(P\circ\gamma_{p,v})^{(4)}(0)|^2\,d\mu
\lesssim m^4\|P\|_2^2.
\]
Multiplying $p$ and $v$ by the same unimodular scalar shows that the fourth derivatives of distinct homogeneous components are orthogonal. Since $F$ is holomorphic in a neighborhood of the closed ball, its homogeneous expansion and the differentiated series converge uniformly on the closed ball. Summing over the homogeneous components and applying \eqref{norm} completes the proof.
\end{proof}
\begin{lem}\label{five:local}
For every $\varepsilon>0$ there is a constant $C_\varepsilon$, independent of $F$ and $p$, such that at least one of the following two estimates holds at each $p\in S^9=\partial\mathbb B_5$.
\begin{align}
 &X^2\le(4+\varepsilon)sb,\qquad Y\le\varepsilon b^{3/2}s^{-1/2},\label{five:good}\\
 &\frac{b^4}{s^2}+\frac{b^3X^2}{s^3}+\frac{b^2XY}{s^2}
 \le C_\varepsilon(s^2+M_4^2).\label{five:rest}
\end{align}
\end{lem}
\begin{proof}
Fix $p\in S^9$ and, in a neighborhood of $p$, write
\[
 z=(1+\tau)p+u,\qquad
 \tau\in\C,\quad u\in p^\perp.
\]
Note that along the horizontal great circle $\gamma_{p,v}(t)$ we have
\[
 \tau=\cos t-1=O(t^2),\qquad
 u=v\sin t=O(t).
\]
Thus, in the Taylor expansion, give the complex normal variable $\tau$ weight two
and each component of the complex tangential variable $u$ weight one; that is, prescribe for the monomial
$\tau^ku^\alpha$ the weighted degree
\[
 \operatorname{wt}(\tau^ku^\alpha)=2k+|\alpha|.
\]
This weighting corresponds to the anisotropic dilation
\[
 (\tau,u)\mapsto(r^2\tau,ru).
\]
Along this horizontal great circle, every monomial of weighted degree
$j$ is $O(t^j)$.
The terms of weighted degree at most three in the Taylor expansion of $F(z)/F(p)$ at $(\tau,u)=(0,0)$ form the polynomial
\[
 H(\tau,u)=1+B(u)+C(u)+E(u)+\tau(a+J(u)),\qquad a=D(p)/F(p),
\]
where $B,J$ are linear forms and $C,E$ are homogeneous polynomials of degree two and three, respectively. Denote by $\|\cdot\|_\infty$ the supremum on the unit sphere, and set
\[
 \Lambda=\max\{1,\|B\|_\infty,\|C\|_\infty^{1/2},\|E\|_\infty^{1/3},|a|^{1/2},\|J\|_\infty^{1/3}\}.
\]
For a holomorphic function $h$, direct expansion gives $\sum_{i<j}|L_{ij}h(p)|^2=\sum_j|\partial_{z_j}h(p)|^2-|Rh(p)|^2$, which is the square of the norm of the tangential gradient. Also $R=(1+\tau)\partial_\tau+\sum u_j\partial_{u_j}$, hence
\[
 b=s|a|\le s\Lambda^2,\quad X=s\|B\|_\infty\le s\Lambda,\quad
 Y=s\|B+J\|_\infty\le 2s\Lambda^3.
\]
If the lemma were false, then for some fixed $\varepsilon$ there would exist a sequence of functions and points for which \eqref{five:good} fails and the left-hand side of \eqref{five:rest} divided by $s^2+M_4^2$ tends to infinity. For simplicity we drop the sequence index below. Since the left-hand side is at most $4s^2\Lambda^8$, we must have
\[
 \Lambda\longrightarrow\infty,\qquad M_4/(s\Lambda^4)\longrightarrow0.
\]
By finite-dimensional compactness, pass to a subsequence so that
\[
 (B/\Lambda,C/\Lambda^2,E/\Lambda^3,a/\Lambda^2,J/\Lambda^3)
 \longrightarrow(B_0,C_0,E_0,a_0,J_0).
\]
By the definition of the maximum, at least one term in the limit has norm or modulus one.

Fix any $T>0$ and set
\[
 t_\Lambda=\arccos(1-T/\Lambda^2),\qquad
 r_\Lambda=\Lambda\sin t_\Lambda=\sqrt{2T-T^2/\Lambda^2}.
\]
When $\Lambda$ is sufficiently large, the function
\[
 U_\Lambda(\zeta)=F((1-T/\Lambda^2)p+\zeta/\Lambda)/F(p)
\]
is zero-free on $|\zeta|\le r_\Lambda$. We show below that it converges locally uniformly on $|\zeta|<\sqrt{2T}$ to
\[
 P_T(\zeta)=1+B_0(\zeta)+C_0(\zeta)+E_0(\zeta)-T(a_0+J_0(\zeta)).
\]
Indeed, expand $F(\gamma_{p,v}(t))/F(p)$ along a great circle; its third-order Taylor polynomial is
\[
 A_v(t)=1+tB(v)+t^2(C(v)-a/2)+t^3(E(v)-B(v)/6-J(v)/2).
\]
By Taylor's formula with integral remainder, the mean over $v$ of the absolute difference between $U_\Lambda(r_\Lambda v)$ and $A_v(t_\Lambda)$ is at most $t_\Lambda^4M_4(p)/(6s)=o(1)$. Substituting $\cos t-1$ and $v\sin t$ into $H$ and using the coefficient bounds, we obtain
\[
 |H(\cos t-1,v\sin t)-A_v(t)|\lesssim
 \Lambda t^5+\Lambda^2t^4+\Lambda^3t^5\qquad(0<t<1).
\]
Since $t_\Lambda=O_T(\Lambda^{-1})$, the error tends to zero uniformly. Together with coefficientwise convergence, this shows that the normalized $L^1$ norm of $U_\Lambda-P_T$ on the sphere of radius $r_\Lambda$ tends to zero. To pass to the interior, fix $r<\sqrt{2T}$. The Poisson kernels for points in $|\zeta|\le r$ are uniformly bounded for all sufficiently large $\Lambda$. The Poisson integral estimate therefore gives local uniform convergence.

Hurwitz's theorem implies that $P_T$ is either zero-free on $|\zeta|<\sqrt{2T}$ or identically zero. Indeed, if a nonzero polynomial vanished at an interior point, we could apply the one-variable theorem on a complex line through that point on which the polynomial does not vanish identically. The conclusion holds for every $T>0$ because the subsequence chosen for coefficientwise convergence is independent of $T$.

Fix a unit vector $v$. If $J_0(v)\ne0$, then as $T\to\infty$, $T^{-1}P_T(\lambda v)$ converges uniformly on bounded sets to $-a_0-\lambda J_0(v)$. On a fixed small circle around its unique zero, Rouch\'e's theorem shows that for large $T$ there is a zero inside the circle, which lies in $|\lambda|<\sqrt{2T}$. But $P_T(0)=1-Ta_0\ne0$, a contradiction. Hence $J_0=0$.

If $E_0(v)\ne0$, the product of the moduli of the three roots of $P_T(\lambda v)$ is $|1-Ta_0|/|E_0(v)|=O(T)$, while each root has modulus at least $\sqrt{2T}$; this is a contradiction. Hence $E_0=0$. Similarly, if $C_0(v)\ne0$, the two roots give $2T|C_0(v)|\le|1-Ta_0|$. Letting $T\to\infty$ yields $|C_0(v)|\le|a_0|/2$. If $a_0=0$, then $C_0=0$, and $1+\lambda B_0(v)$ has no zeros in arbitrarily large discs, so $B_0=0$, contradicting the normalization.

Take $T=1/(2|a_0|)$, so that $|1-Ta_0|\ge1/2$. On $|\lambda|=1/\sqrt{|a_0|}$, if the modulus of the linear term is strictly larger than the sum of the moduli of the constant and quadratic terms, Rouch\'e's theorem forces a zero in the disc. Therefore
\[
 \frac{|B_0(v)|}{\sqrt{|a_0|}}\le |1-Ta_0|+\frac{|C_0(v)|}{|a_0|}\le 2.
\]
Since $a_0\ne0$, we have $b>0$, and
\[
 \frac{X^2}{sb}\longrightarrow\frac{\|B_0\|_\infty^2}{|a_0|}\le4,
 \qquad \frac{Ys^{1/2}}{b^{3/2}}=\frac{\|(B+J)/\Lambda^3\|_\infty}{|a/\Lambda^2|^{3/2}}\longrightarrow0.
\]
Thus the sequence satisfies \eqref{five:good}, a contradiction.
\end{proof}

\begin{thm}\label{positive-five}
If $f\in H_5^2$ is zero-free in $\mathbb B_5$, then
\begin{equation}\label{five:strong}
 \left\|\frac{(Rf)^2}{f}\right\|_{H^2(\B_5)}\le C\|f\|_{H_5^2}.
\end{equation}
\end{thm}
\begin{proof}
For independent complex variables $w\ne0$ and $\delta\ne0$, set $e=\delta/|\delta|$, $x+iy=w\bar e$, and $\rho=|w|$. Identifying planar vectors with complex numbers, define
\[
 W(w,\delta)=|\delta|^3e\left(-\rho^{-2}+\frac{i}{4}y\rho^{-3}\right),\qquad W(w,0)=0.
\]
As a function of $\delta$, the vector field is smooth away from the origin and positively homogeneous of degree three. Its extension at $\delta=0$ is therefore $C^1$, and
\[
 \operatorname{Re}(\overline W\delta)=-|\delta|^4/\rho^2,\qquad
 |\nabla_\delta W|\lesssim |\delta|^2/\rho^2.
\]
For fixed $\delta\ne0$, compute the divergence in the orthogonal coordinates $(x,y)$. Let $t=x/\rho$; then
\[
 \Div_w W=|\delta|^3\left(\frac{2x}{\rho^4}+\frac{1}{4\rho^3}-\frac{3y^2}{4\rho^5}\right)
 =\frac{|\delta|^3}{\rho^3}\left(2t+\frac34t^2-\frac12\right)
 \ge-\frac74\frac{|\delta|^3}{\rho^3}.
\]

Since the real and imaginary parts of $L_{ij}$ are infinitesimal generators of rotations of the sphere, $\int_{S^9}\bar L_{ij}h\,d\sigma_5=0$ for every $C^1$ function $h$. Direct differentiation gives
\[
 \bar L_{ij}L_{ij}F=-z_i\partial_{z_i}F-z_j\partial_{z_j}F,\qquad
 \sum_{i<j}\bar L_{ij}L_{ij}F=-4D.
\]
Substitute $h=\overline{W(F,D)}L_{ij}F$. Since $F,D$ are holomorphic, the Wirtinger chain rule gives
\[
 \bar L_{ij}\overline{W(F,D)}=\overline{W_w(F,D)}\,\overline{L_{ij}F}
 +\overline{W_\delta(F,D)}\,\overline{L_{ij}D}.
\]
Note that for fixed $\delta$, if we write
$w=x+iy$, $W=W_1+iW_2$, then by the definition of the Wirtinger
differential operators,
\[
\begin{aligned}
W_w
&=\frac12(\partial_x-i\partial_y)(W_1+iW_2)\\
&=\frac12(\partial_xW_1+\partial_yW_2)
+\frac i2(\partial_xW_2-\partial_yW_1).
\end{aligned}
\]
Therefore
\[
2\operatorname{Re}(\overline{W_w})
=2\operatorname{Re}W_w
=\partial_xW_1+\partial_yW_2
=\Div_w W.
\]

For each fixed pair of indices $1\le i<j\le5$,
spherical integration by parts and the Wirtinger chain rule give
\[
\begin{aligned}
0
&=\int_{S^9}\bar L_{ij}
\bigl(\overline{W(F,D)}L_{ij}F\bigr)\\
&=\int_{S^9}\overline{W_w(F,D)}|L_{ij}F|^2\\
&\quad+\int_{S^9}\overline{W_\delta(F,D)}
\,\overline{L_{ij}D}\,L_{ij}F\\
&\quad+\int_{S^9}\overline{W(F,D)}
\,\bar L_{ij}L_{ij}F.
\end{aligned}
\]
Since $F$ is holomorphic, direct differentiation gives
\[
\bar L_{ij}L_{ij}F
=-z_iF_{z_i}-z_jF_{z_j}.
\]
Summing over all $i<j$, we obtain
\[
\sum_{i<j}\bar L_{ij}L_{ij}F
=-4RF=-4D.
\]
Summing the preceding integration-by-parts identity over all $i<j$,
we obtain
\[
\begin{aligned}
0={}&\int_{S^9}\overline{W_w(F,D)}X^2\\
&+\int_{S^9}\overline{W_\delta(F,D)}
\sum_{i<j}\overline{L_{ij}D}\,L_{ij}F\\
&-4\int_{S^9}\overline{W(F,D)}D.
\end{aligned}
\]
Taking real parts and using
\[
2\operatorname{Re}W_w=\Div_w W,\qquad
\operatorname{Re}(\overline{W(F,D)}D)
=-\frac{b^4}{s^2},
\]
we obtain
\[
 4\int_{S^9}\frac{b^4}{s^2}=-\frac12\int_{S^9}(\Div_w W)(F,D)X^2
 -\operatorname{Re}\int_{S^9}\overline{W_\delta(F,D)}\sum_{i<j}\overline{L_{ij}D}L_{ij}F.
\]
From the lower bound on the divergence and the Cauchy--Schwarz inequality, there is an absolute constant $C_0$ such that
\begin{equation}\label{five:absorb}
 4\int_{S^9}\frac{b^4}{s^2}\le\frac78\int_{S^9}\frac{b^3X^2}{s^3}
 +C_0\int_{S^9}\frac{b^2XY}{s^2}.
\end{equation}
At each point where \eqref{five:good} holds, the two integrands on the right, including their prefactors, sum to at most $\kappa b^4/s^2$, where
\[
 \kappa=\tfrac78(4+\varepsilon)+C_0\varepsilon\sqrt{4+\varepsilon}.
\]
As $\varepsilon\to0$, we have $\kappa\to7/2<4$. We can therefore fix $\varepsilon$ so that $\kappa<4$. On the complementary set we use \eqref{five:rest} in Lemma~\ref{five:local}. Absorbing the contribution from the first set and applying Lemma~\ref{five:max}, we obtain
\[
 (4-\kappa)\int_{S^9}\frac{b^4}{s^2}\lesssim\int_{S^9}(s^2+M_4^2)\lesssim\|F\|_{H_5^2}^2.
\]
For any $0<r<1$, take $F(z)=f(rz)$. By \eqref{norm}, $\|F\|_{H_5^2}\le\|f\|_{H_5^2}$, and $RF(z)=(Rf)(rz)$. Taking the supremum over $r$ gives \eqref{five:strong}.
\end{proof}

\begin{cor}\label{cor:five}
If $f\in H_5^2$ and $|f|\ge c>0$ on $\mathbb B_5$, then $1/f\in H_5^2$ and
\[
 \|1/f\|_{H_5^2}\le Cc^{-2}\|f\|_{H_5^2}.
\]
\end{cor}

\begin{proof}
If $|f|\ge c>0$, then by \eqref{radial} and \eqref{five:strong} we have
\[
 \|R^2(1/f)\|_{H^2(\B_5)}\le c^{-2}\left(\|R^2 f\|_{H^2(\B_5)}+2\left\|\frac{(Rf)^2}{f}\right\|_{H^2(\B_5)}\right)
 \lesssim c^{-2}\|f\|_{H_5^2}.
\]
Then $|1/f(0)|\le c^{-2}|f(0)|$ and \eqref{five:norm} yield the norm estimate for the reciprocal.
\end{proof}

\begin{remark}\label{rem:five-general}
Theorem~\ref{positive-five} requires only that $f$ be zero-free for \eqref{five:strong} to hold. The conclusion about the reciprocal requires more. For example, let $f(z)=1-z_1$. Then $f\in H_5^2$ has no zeros in $\mathbb B_5$, yet $\inf_{z\in\mathbb B_5}|f(z)|=0$. Since the monomials are orthogonal and $\|z_1^m\|_{H_5^2}=1$, we have
\[
 \frac{1}{f(z)}=\sum_{m=0}^{\infty}z_1^m,\qquad
 \sum_{m=0}^{\infty}\|z_1^m\|_{H_5^2}^2=\infty.
\]
Hence $1/f\notin H_5^2$, while \eqref{five:strong} still gives $(Rf)^2/f\in H^2(\mathbb B_5)$.

Estimate~\eqref{five:strong} in Theorem~\ref{positive-five} extends to every dimension $d\ge5$. More precisely, if $f$ is holomorphic and zero-free in $\mathbb B_d$ and $R^2f\in H^2(\mathbb B_d)$, then
\begin{equation}\label{five:general}
 \left\|\frac{(Rf)^2}{f}\right\|_{H^2(\B_d)}^2
 \leq C\left(|f(0)|^2+\|R^2f\|_{H^2(\B_d)}^2\right),
\end{equation}
where $C$ is independent of $d$ and $f$.

Indeed, fix $0<r<1$ and, for each $U\in U(d)$, set
\[
 F_{r,U}(\zeta)=f\bigl(rU(\zeta,0)\bigr),\qquad \zeta\in\B_5.
\]
Then $F_{r,U}$ is holomorphic and zero-free in a neighborhood of $\overline{\mathbb B_5}$. Since the radial derivative commutes with pullback by linear maps, for $j=1,2$ we have
\[
 R^j F_{r,U}(\zeta)=(R^jf)\bigl(rU(\zeta,0)\bigr).
\]
Apply \eqref{five:strong} and \eqref{five:norm} to $F_{r,U}$ and average over $U(d)$ with respect to normalized Haar measure. For each $\zeta\in\partial\mathbb B_5$, the random vector $U(\zeta,0)$ on $\partial\mathbb B_d$ has distribution $d\sigma_d$. Tonelli's theorem gives
\[
 \int_{\partial\B_d}\frac{|Rf(r\xi)|^4}{|f(r\xi)|^2}\,d\sigma_d(\xi)
 \leq C\left(|f(0)|^2+\int_{\partial\B_d}|R^2f(r\xi)|^2\,d\sigma_d(\xi)\right).
\]
Taking the supremum over $0<r<1$ yields \eqref{five:general}.

If also $|f|\ge c>0$, then \eqref{radial} and \eqref{five:general} give $R^2(1/f)\in H^2(\mathbb B_d)$. To see why the dimension matters, compare the following identities and estimates for a holomorphic function $h$, which follow from orthogonality and \eqref{norm}.
\[
 \begin{aligned}
 \|R^2h\|_{H^2(\B_d)}^2
 &=\sum_{m\geq1}m^4\|h^{[m]}\|_{L^2(\sigma_d)}^2,\\
 \|h\|_{H_d^2}^2
 &\asymp |h(0)|^2+\sum_{m\geq1}m^{d-1}\|h^{[m]}\|_{L^2(\sigma_d)}^2.
 \end{aligned}
\]
The weights agree for every positive degree precisely when $d=5$. For $d=6$, passing from $m^4$ to $m^5$ requires an additional half derivative in the radial direction. Section~\ref{sec:six} supplies this additional regularity by means of fifth-order horizontal derivatives.
\end{remark}

\section*{Data availability statement}
No datasets were generated or analyzed during the current study.

\section*{Conflicts of interest}
The authors declare that they have no conflicts of interest.

\section*{AI declaration} The authors used Deepseek  Flash for language polishing and readability improvement of this manuscript. All research content, data analysis, and final edits were verified and approved by the authors, who take full responsibility for the integrity of the work.

\medskip
\textbf{Acknowledgments.}
G.~F. Cao was supported by the National Natural Science Foundation of China (Grant No.~12071155).
L. He was supported by the National Natural Science Foundation of China (Grant No.~12371127).\\

Cao: \texttt{guangfucao@163.com}  ORCID iD: https://orcid.org/0000-0003-0605-9524.

He: \texttt{helichangsha1986@163.com}

Zhang: \texttt{zsq0225@163.com}
\end{document}